\documentclass[11pt]{amsart}
\pdfoutput=1

\usepackage[usenames,dvipsnames]{xcolor}   %

\usepackage[utf8]{inputenc}
\usepackage[T1]{fontenc}

\usepackage[letterpaper,margin=1in]{geometry}

\usepackage{lmodern}
\usepackage{microtype}
\usepackage{etoolbox}                 %
\usepackage{lettrine}

\usepackage{mathtools}
\usepackage{amsmath,amssymb,amsfonts,amsxtra,bm}
\usepackage{amsthm}
\usepackage{mathrsfs}
\usepackage{latexsym}
\usepackage{nicefrac}       %

\usepackage{booktabs}
\usepackage{makecell,multirow}       %
\usepackage{colortbl}
\usepackage{graphicx}
\usepackage{epstopdf}
\usepackage{float}
\floatstyle{plaintop}
\restylefloat{table}
\usepackage{footnote, tablefootnote}

\usepackage{enumitem}
\usepackage{algorithm}
\usepackage{algorithmic}
\usepackage{comment}
\usepackage{xspace}
\usepackage{url}
\usepackage[most]{tcolorbox}

\usepackage[round]{natbib}

\usepackage{hyperref}

\numberwithin{equation}{section}

\makeatletter

\definecolor{darkblue}{rgb}{0.0,0.0,0.65}
\definecolor{darkred}{rgb}{0.68,0.05,0.0}
\definecolor{darkgreen}{rgb}{0.0,0.29,0.29}
\definecolor{darkpurple}{rgb}{0.47,0.09,0.29}

\patchcmd{\section}{\scshape}{\fontfamily{ppl}\bfseries\scshape\selectfont}{}{%
  \PackageWarning{aiproofs}{Could not bold the section font; amsart may have changed}}

\newcommand{\aiauthor}{%
  \author[Suvrit Sra]{Suvrit Sra\textsuperscript{\normalfont*}}%
  \thanks{*\,TU Munich, Dept.~of Mathematics, School of CIT; Garching, Germany.
    Email: \texttt{s.sra@tum.de}.}}

\newcommand{\arxivlink}[1]{%
  \thanks{Also on arXiv: \url{https://arxiv.org/abs/#1}.}}
\newcommand{\preprintsfooter}[2]{%
  \def\ps@firstpage{\ps@plain
    \def\@oddfoot{\hfil\parbox[t]{\textwidth}{\centering\normalfont\scriptsize
      First public release: #2, as v1 in the author's preprint repository,
      \url{https://github.com/suvrit/preprints/tree/main/preprints/#1};
      every version is kept there with its timestamp.\\[3pt]\thepage}\hfil
      \global\topskip\normaltopskip}%
    \let\@evenfoot\@oddfoot
    \def\@oddhead{\@serieslogo\hss}%
    \let\@evenhead\@oddhead}}

\makeatother

\hypersetup{colorlinks=true,linkcolor=red!60!black,citecolor=green!48!black,urlcolor=blue!60!black}
\setlist{nosep,leftmargin=*}

\newcommand{\contriblabel}[1]{{\color{darkblue}\bfseries(#1)}}
\newlist{contributions}{enumerate}{1}
\setlist[contributions]{label=\contriblabel{\arabic*},ref=(\arabic*),
  leftmargin=2.4em,labelsep=0.5em,itemsep=1pt,topsep=2pt}

\newenvironment{aiusage}{\section*{AI usage}}{}

\newcommand{\aiacknowledgements}[1][]{%
  \section*{Acknowledgements}
  \if\relax\detokenize{#1}\relax\else #1\ \fi
  The author (SS) thanks the Alexander von Humboldt (AvH) Foundation for
  their generous support via a Humboldt Professorship in AI.%
}

\newcommand{\E}{\mathbb{E}}
\newcommand{\C}{\mathbb{C}}
\DeclareMathOperator{\diag}{diag}
\DeclareMathOperator{\real}{Re}
\DeclareMathOperator{\per}{per}
\DeclareMathOperator{\Imm}{Imm}
\newtheorem{theorem}{Theorem}[section]
\newtheorem{lemma}[theorem]{Lemma}
\newtheorem{proposition}[theorem]{Proposition}
\theoremstyle{definition}
\newtheorem{example}[theorem]{Example}
\DeclareMathOperator{\tr}{tr}
\DeclareMathOperator{\Sym}{Sym}
\DeclareMathOperator{\rank}{rank}
\newcommand{\code}[1]{\nolinkurl{#1}}
\allowdisplaybreaks[2]
\makeatletter
\def\paragraph{\@startsection{paragraph}{4}%
  \z@{.4\linespacing\@plus.5\linespacing}{-.5em}%
  {\normalfont\bfseries\itshape}}
\makeatother
\tcbset{dashedrounded/.style={no borderline,borderline={0.5pt}{0pt}{dashed},arc=4pt}}
\tcbset{supporting/.style={colback=gray!8!white}}
\newtcolorbox{dashedbox}[1][]{
  before={\par\medskip\noindent},
  after={\par\medskip},
  colback=yellow!6!white,
  boxrule=0pt,
  enhanced jigsaw,
  top=2pt,
  left=2pt,
  right=2pt,
  bottom=0pt,
  dashedrounded,
  #1
}

\hypersetup{linktoc=page,pdftitle={Lieb's permanental dominance conjecture for ordinary immanants},pdfauthor={Suvrit Sra}}
\begin{document}
\title[Permanental dominance for ordinary immanants]{Lieb's permanental dominance conjecture\\for ordinary immanants}
\aiauthor

\begin{abstract}
  We prove Lieb's permanental dominance conjecture for ordinary immanants. For every Hermitian positive semidefinite matrix \(A\) of order \(n\) and every partition \(\lambda\vdash n\), we show that \(\Imm_\lambda(A)\le\chi^\lambda(1)\per A\), where \(\chi^\lambda(1)\) is the degree of the corresponding irreducible character of \(S_n\). The proof compares two normalized immanants whose Young diagrams differ by a merger of the first two rows. We express both as linear combinations of the same nonnegative quantities. In the resulting extremal comparison, only even exchange degrees \(k>18p/25\) can favor the original immanant, where \(p\) is the length of its first row. We use deletion estimates and Gaussian integrals over flags to bound these contributions and compare them with the gap between the merged immanant and the permanent. The proof combines independently replayable integer and rational certificates through order \(13456\) with a uniform analytic argument for all larger orders.
  \vskip6pt
  \centerline{\textcolor{darkred}{Early release; verified by AI, human verification and polishing pending}}
\end{abstract}
\maketitle
\setcounter{tocdepth}{1}
\hypersetup{bookmarksdepth=2}
{\hypersetup{linkcolor=darkblue}
\tableofcontents
}
\clearpage

\section{Introduction}\label{sec:intro}

Let \(\chi^\lambda\) be the irreducible character of the symmetric group \(S_n\) indexed by a partition \(\lambda\vdash n\), and let \(f^\lambda=\chi^\lambda(1)\) be its degree. For \(A=(a_{ij})\in\C^{n\times n}\), the corresponding normalized immanant is
\[
 d_\lambda(A):=\frac{\Imm_\lambda(A)}{f^\lambda}
 =\frac{1}{f^\lambda}\sum_{\pi\in S_n}\chi^\lambda(\pi)\prod_{i=1}^n a_{i,\pi(i)} .
\]
The sign and trivial characters give \(d_{(1^n)}=\det\) and \(d_{(n)}=\per\), respectively. Schur's inequality \citep{schur1918} places the determinant below every \(d_\lambda\) on the positive semidefinite cone. \citet{lieb1966} asked whether the permanent lies above them all.

\begin{dashedbox}
\begin{theorem}[Permanental dominance]\label{thm:main}
For every \(n\ge1\), every Hermitian \(A\succeq0\) of order \(n\), and every \(\lambda\vdash n\),
\[
  0\le d_\lambda(A)\le\per A .
\]
\end{theorem}
\end{dashedbox}

Theorem~\ref{thm:main} settles the ordinary immanant case of Lieb's question. We will treat the more general question for characters of arbitrary subgroups of \(S_n\) in a companion paper. Earlier comparisons between Young diagrams include those of \citet{JamesLiebeck} and \citet{Pate1992}. For background and related conjectures, see \citet{Wanless}.

\subsection{The comparison}
Merging the first two rows of a Young diagram replaces them by a single row of their combined length. Iterating this operation leads to the one-row diagram, whose immanant is the permanent. Thus it would suffice to show that no merge decreases the normalized immanant. Our proof needs a weaker statement. At a suitably chosen extremum, we show that any decrease at the first merge is at most the gap between the merged immanant and the permanent.

To see where a decrease could arise, we express both immanants in terms of the \emph{same} nonnegative masses, indexed by subsets of the columns below the first row. The original immanant has alternating coefficients, whereas the merged immanant has positive coefficients. Let \(p\) be the length of the first row. At the extremum, averaging over columns of equal height shows that only subsets of even size \(k>18p/25\) can favor the original immanant. We bound their contributions using moments that measure the effect of exchanging tensor slots between the first row and the rest of the diagram.

Through order \(210\), relations among these moments suffice to rule out a decrease at the extremum. For larger orders we also use the geometry of the Gram vectors of \(A\). We bound each high moment by distinguishing a set of labels and exposing the first-row labels one at a time. Deleting a label removes the associated row and column of \(A\). When deletion changes the permanent very little on average, the first marked step already gives a small factor in the moment bound. When the change is larger, we obtain a quantitative lower bound on the gap by splitting off rows of the diagram and estimating the resulting products of principal permanents.

Both estimates must hold for the same matrix. A Gaussian integral over flags gives a trace bound on the full list of Gram vectors under the hypothesis that the original immanant exceeds the permanent. We track how this bound changes as labels are removed. We also retain the area constraint on the unmerged rows, which can sharply restrict the next row length.

Sections~\ref{sec:exchange}--\ref{sec:small} develop the diagram comparisons and settle the small orders. Sections~\ref{sec:tags}--\ref{sec:flag} establish the moment and gap estimates. We apply them directly at orders \(211\)--\(2401\) in Section~\ref{sec:middle} and on eight successive ranges through \(13456\) in Section~\ref{sec:bands}. Section~\ref{sec:tail} gives a uniform argument for \(n\ge13457\). Appendix~\ref{sec:certificates} describes how to replay the finite checks, including the scalar inequalities used in the uniform argument.

\subsection{Conventions and choice of extremum}
Write \([n]=\{1,\ldots,n\}\), \(P_I=\per A[I]\) for a principal permanent, and \(P=P_{[n]}\). Empty products, the empty permanent and the empty normalized immanant equal one. We set \((x)_j=\prod_{i=0}^{j-1}(x-i)\) and \(x^{\overline j}=\prod_{i=0}^{j-1}(x+i)\). Decimals in inequalities represent exact rationals. Averages over sets of a given size are uniform unless weights are specified. All Gram representations are over finite-dimensional complex Hilbert spaces. We use \(^*\) for the adjoint, \(I\) also for the identity operator, and \(\preceq\) for the positive semidefinite order.

If a diagonal entry of \(A\succeq0\) vanishes, its row and column vanish, so every immanant is zero. Otherwise a positive diagonal congruence reduces \(A\) to a correlation matrix, since it multiplies all permutation products by the same positive factor. We may therefore write \(a_{ij}=v_i^*v_j\) with \(\|v_i\|=1\). Labels remain distinct even when the vectors coincide. The projection identities in Section~\ref{sec:exchange} give \(d_\lambda\ge0\) and \(P_I P_{I^c}\le P\). Iterating the latter inequality gives \(P\ge1\).

Suppose, for a contradiction, that the upper bound in Theorem~\ref{thm:main} fails. Let \(n\) be the least order of failure. At this order maximize \(d_\lambda(A)/P\) jointly over all correlation matrices and all partitions of \(n\). The maximum exists by compactness and positivity of the denominator. Among the maximizing pairs choose one for which the height \(H\) of \(\lambda\), the number of its rows, is least.

We may take the maximizing matrix to be singular. Indeed, suppose it is positive definite. It differs from the identity, where every normalized immanant equals one. Choose a diagonal entry with nonzero off-diagonal column \(w\), fix the complementary principal block \(B\), and vary the entry to \(x\). By the Schur complement the admissible interval is \([w^*B^{-1}w,\infty)\), with strictly positive left endpoint. Both \(d_\lambda\) and \(P\) are affine in \(x\), and rescaling to unit diagonal preserves their ratio. This fractional linear function has positive denominator throughout the interval and attains its maximum at the interior point \(x=1\). It is therefore constant. Taking the left endpoint and rescaling gives a singular maximizer for the same partition.

Since the maximum exceeds one, \(\lambda\) has at least two rows. Put
\[
 p=\lambda_1,\quad \beta=(\lambda_2,\ldots,\lambda_H),\quad L=\lambda_2,\quad m=n-p,
 \qquad
 S=\frac{d_\lambda(A)}{P},\qquad R=\frac{d_+(A)}{P},
\]
where \(+\) denotes the merged partition \((p+L,\lambda_3,\ldots,\lambda_H)\). The assumed failure gives \(S>1\). The choice of least height gives \(S>R\), since equality would give another maximizer with one fewer row. Thus either \(S\le1\) or \(S\le R\) suffices for a contradiction. Minimality of \(n\) allows us to use Theorem~\ref{thm:main} on every smaller list of labels arising from a split. A merge preserves \(n\), so it requires a separate comparison.

\paragraph{The numerical criterion.}
We must rule out \(S-R>1-R\). Proposition~\ref{ex:bottom} will give \(\lambda_H\ge H\), and Section~\ref{sec:exchange} will show that every merge after the first weakly increases the normalized immanant. Hence \(R\le1\). For a weight \(d\ge1\), the exchange estimates give \(S\le dR+F\), where \(F\ge0\) bounds a weighted sum of high exchange moments. The estimates for cuts give \(1-R\ge s\ge0\). Since \(S\le d(1-s)+F\), it suffices to certify
\begin{equation}
\label{main:criterion}
 d-1+F\le ds .
\end{equation}
For \(d=1\) this compares an upper bound on the decrease at the first merge with a lower bound on the remaining gap. Increasing \(d\) can eliminate several terms from \(F\), at the cost of the additive term \(d-1\). On intervals that include zero deletion cost we take \(d=1\). We bound \(F\) from above and \(s\) from below by linear functions of the same cost, both vanishing at zero, and compare their slopes.

\section{Projections, exchanges and the geometry of a first failure}
\label{sec:exchange}
We first realize each normalized immanant as a scaled squared norm of an orthogonal projection. We then use two operations to constrain the shape of the maximizing diagram in the contradiction argument. Redistributing the boxes of a short bottom row among distinct higher rows bounds the height of the diagram (Proposition~\ref{ex:bottom}). Comparing the diagram with the one obtained by merging its first two rows gives a common expansion for \(d_\lambda\) and \(d_+\). This expansion confines any excess of \(d_\lambda\) over \(d_+\) to high even exchange degrees and yields the shape constraints of Proposition~\ref{ex:shape}.

\subsection{Tensor representations and dimensions}
To keep the proof self-contained, we record the symmetric-group and Schur-module constructions underlying our projection and exchange identities. For a partition \(\nu\) we use English Young diagrams, in which box \((i,j)\) has content \(j-i\), and we write \(\nu'\) for the transpose. A standard tableau numbers the boxes from \(1\) to \(|\nu|\) so that entries increase to the right and down; we write \(f^{\nu/\tau}\) for the number of standard tableaux on the skew diagram \(\nu/\tau\) (zero unless \(\tau\subseteq\nu\)). A horizontal (respectively vertical) strip is a skew diagram with at most one box in each column (respectively row).

\paragraph{Finite-group preliminaries.}
Our projection formulas rest on the standard representation theory of finite groups. Averaging any inner product over a finite group \(G\) makes it \(G\)-invariant, which gives orthogonal decompositions into irreducibles. Between irreducibles, any \(G\)-equivariant map vanishes on inequivalent types and acts as a scalar on a single type, by examining kernels and eigenspaces. Taking the trace of the averaging projection on \(\operatorname{Hom}(V,W)\) therefore yields character orthogonality: the space of intertwiners has dimension \(|G|^{-1}\sum_{g\in G}\overline{\chi_V(g)}\chi_W(g)\). Applied to the regular representation, that orthogonality shows that each irreducible occurs with multiplicity equal to its degree and has central isotypic projector equal to the degree divided by \(|G|\) times the sum of the character evaluated at the group inverse, as verified by taking traces on each type. Because central elements act as scalars on irreducibles and the regular representation is faithful, these projectors span the center, equating the number of irreducible types with the number of conjugacy classes.

\paragraph{The path basis and Specht modules.}
We realize the irreducibles of \(S_n\) explicitly on standard tableaux. For a fixed shape, assign an orthonormal basis vector to each standard tableau. Let the adjacent transposition \(s_i\) swapping \(i\) and \(i+1\) act with diagonal entry \(A=1/(c_{i+1}-c_i)\), where \(c_j\) is the column minus the row of the box containing \(j\), and off-diagonal entry \(a=\sqrt{1-A^2}\) linking the tableau to the one with \(i\) and \(i+1\) exchanged. A forbidden move (consecutive labels adjacent in a row or column) has \(A=\pm1\) and hence zero off-diagonal entry; every allowed move has content gap at least two. These matrices are involutions that commute whenever their indices differ by at least two.

To check the braid relation, let \(x,y,z\) be the contents of three consecutive boxes (no two can coincide, since two intervening boxes would be required), and set \(A=1/(y-x)\), \(B=1/(z-y)\), \(C=1/(z-x)\) with square-root factors \(a,b,c\). Across the six orderings \(xyz,yxz,xzy,zxy,yzx,zyx\), the braid product starting at the first pair has entries \(A^2B+a^2C,\ aA(B-C),\ AbC,\ Abc,\ acB,\ acb\). The identity \(AB=C(A+B)\) makes the opposite braid product agree, including forbidden moves via zero factors. These Coxeter relations present \(S_n\): the subgroup on \(n-1\) letters has at most \(n\) right cosets with representatives \(1,s_{n-1},s_{n-1}s_{n-2},\ldots,s_{n-1}\cdots s_1\), because right multiplication by any generator preserves that list. Induction on \(n\) and the surjection onto permutations therefore show that these matrices define unitary representations of \(S_n\).

These unitary representations are irreducible and exhaust all irreducibles of \(S_n\). Indeed, the Jucys--Murphy elements \(J_j=\sum_{i<j}(i,j)\) satisfy \(J_{i+1}=s_iJ_i s_i+s_i\) with \(J_1=0\), so the two-by-two action of \(s_i\) makes each basis vector a joint eigenvector of the \(J_j\) whose eigenvalues are the box contents along the tableau. Because addable boxes at any stage have distinct contents, those joint eigenvalues recover the tableau uniquely. Moreover, adjacent swaps of incomparable elements connect all linear extensions of a shape (by moving each desired next element forward in turn). Any commuting operator on a fixed shape is therefore scalar, distinct shapes are inequivalent, and these modules exhaust the dual of \(S_n\) because conjugacy classes correspond to cycle types, i.e., partitions.

These modules are the Specht modules in Young's orthogonal realization, with \(f^\nu=f^{\nu/\varnothing}\). Transposing the shape negates all diagonal entries, and rescaling the basis by the parity of the reading permutation negates all off-diagonal entries, producing the sign twist. Under restriction to a prefix subgroup, the suffix path remains fixed, so the multiplicity of a prefix \(\tau\) equals \(f^{\nu/\tau}\) and the paths in the skew shape \(\nu/\tau\) span its \emph{suffix multiplicity space}.

\paragraph{The Pieri rules.}
Restricting to a prefix reduces the Pieri rules to finding simultaneous \(\epsilon\)-eigenlines (\(\epsilon=\pm1\)) for all adjacent suffix swaps on the suffix multiplicity space. Across any allowed swap, such an eigenline has coefficient ratio \((\epsilon-A)/a\). Because allowed moves connect all paths, one nonzero coordinate forces every coordinate to be nonzero; along any closed route these ratios cancel pairwise, since each depends only on the ordered pair of boxes being exchanged and the reverse ratio is its reciprocal. A forbidden swap, by contrast, forces \(\epsilon\) to equal its diagonal entry. If a skew shape contains two boxes in the same column, some vertically adjacent pair forms a cover and can appear consecutively in a linear extension (by placing all other predecessors of the lower box first), and the same holds for a row. Thus \(\epsilon=+1\) occurs precisely on horizontal strips and \(\epsilon=-1\) precisely on vertical strips, each with multiplicity one, proving both Pieri rules and the nonvanishing of every allowed coordinate on the sign line.

\paragraph{Schur--Weyl duality and highest weights.}
For the tensor constructions in this subsection, let \(H\) denote a finite-dimensional complex Hilbert space, enlarged by unused directions whenever convenient. Inside \(H^{\otimes m}\), the commutant of the slot permutations consists of symmetric tensors in \(\operatorname{End}(H)^{\otimes m}\). Polarizing \(g^{\otimes m}\) spans this commutant, even for invertible \(g\) by density. The finite-group isotypic decomposition of \(H^{\otimes m}\) therefore has pairwise inequivalent irreducible multiplicity spaces for \(\mathrm{GL}(H)\), denoted \(\mathbb S_\nu H\); they remain irreducible for \(U(H)\) because the complex span of the skew-Hermitian Lie algebra is the full matrix algebra and \(\mathrm{GL}(H)\) is generated by exponentials.

Taking invariants of the diagonal permutation action on two tensor powers pairs equal types once by self-duality, giving the Cauchy decomposition of the symmetric tensor power. Under the diagonal torus, a weight \(\mu\) on \(\mathbb S_\nu H\) has multiplicity equal to that of the trivial character on blocks of lengths \(\mu_i\) in the Specht module, by permuting words with prescribed letter counts. Iterating the horizontal Pieri rule shows that the first \(j\) blocks can fill at most the first \(j\) rows of \(\nu\), and that weight \(\nu\) occurs uniquely when \(\nu\) fits in \(\dim H\) rows. Every weight of \(\mathbb S_\nu H\) is therefore dominated by \(\nu\) in prefix sums, and only shapes with at most \(\dim H\) rows appear.

In particular, the unique weight-\(\nu\) line lies in the common kernel of the raising matrices \(E_{ij}\) (\(i<j\)). Conversely, any weight vector killed by all \(E_{ij}\) generates its irreducible module through lowering operators alone: commuting raising matrices to the right in products of matrix units leaves shorter commutator terms (handled inductively) and diagonals acting on the weight vector, so every generated weight is dominated by the starting weight. Every highest-weight vector therefore has weight \(\nu\), yielding the joint-kernel realization of \(\mathbb S_\nu H\) used in the bottom-row proof below.

\paragraph{Column wedges, twisted duals, and restrictions.}
Three further Schur-module tools enter the proofs below. First, for a shape \(\beta\) and an orthonormal basis \((e_i)\), the \emph{nested column wedges} form the tensor product of \(e_1\wedge\cdots\wedge e_s\) over the columns of \(\beta\) of height \(s\); repeated exterior Pieri shows that this product is a nonzero highest-weight vector of weight \(\beta\) generating a copy of \(\mathbb S_\beta H\). Second, for a type \(\sigma\) of width at most \(t\) in dimension \(q\), reversing the basis on a lowest-weight vector shows that the dual twisted by \(\det^t\) has highest weight \((t-\sigma_q,\ldots,t-\sigma_1)\); equivalently, the perfect pairing of complementary exterior powers embeds this twisted dual inside another tensor power. Third, restricting a Schur space to a codimension-one summand removes a horizontal strip, as seen by decomposing the tensor power by the number and positions of letters from the one-dimensional complement and applying the trivial suffix rule (which also justifies successive restrictions with spectator factors). Consequently, adjoining \(\Sym^j H\) or \(\bigwedge^j H\) to a Schur space yields one summand per corresponding strip fitting in \(\dim H\) rows, by applying the suffix projections inside the tensor power; we call these summands \emph{children}.

\paragraph{Skew tableaux and dimension formulas.}
To compute multiplicities and hook ratios below, we record the determinantal formula for skew tableaux and the resulting dimension formulas. For a diagram \(\beta\) of size \(m\) with at most \(r\) rows, put \(x_i=\beta_i+r-i\) and set \(1/a!=0\) for negative integers. Then for \(\tau\subseteq\beta\),
\begin{equation}
\label{ex:det}
 f^{\beta/\tau}=(m-|\tau|)!\det\left[\frac1{(x_i-y_j)!}\right]_{i,j=1}^r,\qquad y_j=\tau_j+r-j .
\end{equation}
Lowering \(x_i\) by one multiplies each permutation term of \(\det[1/(x_i-y_j)!]\) by \(x_i-y_{\pi(i)}\), so summing over \(i\) produces \((m-|\tau|)\) times the original determinant. Any forbidden lowering creates repeated rows or leaves the last \(r-i+1\) rows zero on the first \(i\) columns (including an attempted negative last row). At \(\tau=\beta\) the matrix is triangular with unit diagonal, so recursion yields \(f^{\beta/\tau}/(m-|\tau|)!\).

From the Jucys--Murphy eigenvalues and the determinant~\eqref{ex:det}, we obtain both the Schur-module dimension \(D_r(\nu):=\dim\mathbb S_\nu\mathbb C^r\) and the hook-length formula:
\[
 D_r(\nu)=\frac{f^\nu}{n!}\prod_{b\in\nu}(r+\operatorname{cont} b),
 \qquad
 f^\nu=\frac{n!}{\prod_{b\in\nu}\operatorname{hook}(b)} .
\]
For the first identity, a permutation on \((\mathbb C^r)^{\otimes n}\) has trace \(r^{\#\mathrm{cycles}}\), and inserting successive labels into cycles gives \(\sum_\pi r^{\#\mathrm{cycles}(\pi)}\pi=\prod_{i=1}^n(r+J_i)\); taking the type trace and using character orthogonality gives \(D_r(\nu)\). For the second identity, factoring \(1/x_i!\) from each row of the determinant~\eqref{ex:det} with \(\tau=\varnothing\) (where \(x_i=\nu_i+r-i\)) and evaluating the Vandermonde determinant of the remaining monic falling factorials gives \(n!/f^\nu=\prod_i x_i!/\prod_{i<j}(x_i-x_j)\). In row \(i\), the hook in column \(u\) equals \(\nu_i-u+1+\nu'_u-i\), so the values skipped between columns \(u\) and \(u+1\) correspond exactly to lower rows of length \(u\) (including right-end gaps for equal rows), while zero-padded rows account for any omitted upper-end values; the hooks in row \(i\) are therefore \(1,\ldots,x_i\) with \(x_i-x_j\) (\(j>i\)) omitted, proving the hook-length formula.

\subsection{Orthogonal projections and cuts}
Expressing normalized immanants as squared norms of projections in \(H^{\otimes m}\) yields nonnegativity, monotonicity in the Gram metric, and an elementary permanent cut bound driven by label deletion. Call the tensor positions \emph{slots}. For a list \(I\) of length \(m\), put \(v_I=\bigotimes_{i\in I}v_i\) in a fixed order, and let \(E_\beta\) be the orthogonal central projection onto the isotypic component of \(\beta\vdash m\) in \(H^{\otimes m}\) under slot permutations. Expanding \(E_\beta=(f^\beta/m!)\sum_{\pi\in S_m}\chi^\beta(\pi)\pi\) gives
\begin{equation}
\label{ex:central}
 \|E_\beta v_I\|^2=\frac{(f^\beta)^2}{m!}d_\beta(A[I]),\qquad
 X_\beta(I)=\frac{\sqrt{m!}}{f^\beta}E_\beta v_I ,
\end{equation}
so that \(\|X_\beta(I)\|^2=d_\beta(A[I])\). Replacing the inner product on \(H\) by a positive semidefinite metric \(G\) turns \(d_\beta\) into the quadratic form of \(G^{\otimes m}\) on \(X_\beta(I)\), which proves monotonicity in \(G\) by telescoping the tensor powers. For the single row we write \(Y_I=\operatorname{Sym}v_I\), so \(\|\sqrt{m!}Y_I\|^2=P_I\); replacing \(\operatorname{Sym}\) by the alternating projection gives \(\det A[I]\).

The same symmetric-tensor view expands a permanent across a cut into nonnegative traces of partial densities. Let \(\rho_s(I)\) denote the partial trace on \(s\) slots of the rank-one operator of \(\sqrt{m!}Y_I\); it is supported on \(\operatorname{Sym}^sH\) and has trace \(P_I\). For disjoint \(I\) and \(J\), let \(A_t\) be the principal submatrix on \(I\cup J\) with its cross entries scaled by \(t\in\mathbb R\). Then
\begin{equation}
\label{ex:block}
 \per A_t=\sum_{s=0}^{\min(|I|,|J|)}
  \binom{|I|}{s}\binom{|J|}{s}t^{2s}
  \tr\big(\rho_s(I)\rho_s(J)\big).
\end{equation}
Indeed, permutations sending \(s\) letters each way between \(I\) and \(J\) form a single double coset of the two slot groups, of size \(|I|!|J|!\binom{|I|}{s}\binom{|J|}{s}\) by counting the two image sets. Averaging over both slot groups leaves the matrix element of \(s\) disjoint swaps between symmetric tensors. For any tensors \(x\) and \(y\), expanding in an orthonormal basis on the exchanged slots writes the inner product of \(x\otimes y\) with its swapped image as \(\sum_{u,v}\rho_x(u,v)\rho_y(v,u)\), where \(\rho_x,\rho_y\) are the reduced densities. Because the trace of a product of positive semidefinite operators is nonnegative, setting \(t=1\) in the expansion~\eqref{ex:block} gives \(P_{I\cup J}\ge P_I P_J\) (and hence \(P\ge1\) for unit labels).

Averaging the expansion~\eqref{ex:block} over uniform cuts links cut losses directly to single-label deletions. Write \(P_{-i}=P_{[n]\setminus\{i\}}\) and define the deletion deficit \(\Delta=n-\sum_i P_{-i}/P\). Set \(H_0=P\) and, for \(1\le q<n\), put \(H_q=\E_{|S|=q}P_SP_{S^c}\). Averaging~\eqref{ex:block} over \(S\) and dividing by \(P\) produces a probability generating polynomial \(\E t^{2K'}\), where probabilities are assigned to crossing counts after grouping permanent terms (since individual monomials can be complex). Because each nonloop arrow of a permutation crosses from \(S\) to \(S^c\) with probability \(q(n-q)/[n(n-1)]\), and the nonloop counts weighted by permanent monomials sum to \(nP-\sum_i P_{-i}=P\Delta\) for unit labels, \(K'\) has mean \(q(n-q)\Delta/[n(n-1)]\). Combining this mean with \(K'\le q\) yields
\[
 1-\frac{H_q}{P}=\Pr(K'>0)\ge\frac{n-q}{n(n-1)}\Delta
 =\frac{n-q}{n-1}\left(1-\frac{H_1}{P}\right).
\]

\subsection{Pieri projections on a split}
To compare diagrams that differ by one row or column, we split the labels into an old set and a fresh set. Averaging a fixed split over all label partitions restores the full central projection, which fixes the normalization of \(E_\nu\) below and allows both row and column calculations to begin from a single split.

Take a uniform \(p\)-set \(S\) of fresh labels, with old complement \(T\) of size \(m\). Let \(\beta\vdash m\) and let \(\tau\) be a row or column of size \(p\). For each allowed Pieri child \(\nu\), define
\[
 B_\nu=\binom{m+p}{p}\frac{f^\beta}{f^\nu}E_\nu
 \quad\text{on old type \(\beta\) and fresh type \(\tau\)}.
\]
Averaged over splits, the matrix element of \(B_\nu\) on \(X_\beta(T)\otimes X_\tau(S)\) equals \(d_\nu(A)\). Indeed, on the Specht module for \(\nu\), the product of the old and fresh projections has rank \(f^\beta\) by the Pieri rule, so its average over conjugates is \((f^\beta/f^\nu)I\). Because the squared scaling factor on the two tensors is \(m!p!/(f^\beta)^2\), combining these factors with the norm identity~\eqref{ex:central} gives the claim.

To compute the split projections \(B_\nu\) explicitly, we expand them in slot exchanges. For a fresh row and \(0\le s\le\min(m,p)\), let \(\mathsf M_s\) be the uniform average of permutations swapping \(s\) old slots with \(s\) fresh ones (over choices of slots and bijections), compressed to the indicated types, and set \(\mathcal B_s=\binom ms \mathsf M_s\). Then
\begin{equation}
\label{ex:contents}
 \sum_s(p)_s(z+s)^{\overline{p-s}}\mathcal B_s
 =\sum_{\nu:\,\nu/\beta\ {\rm horizontal}}
    \prod_{b\in\nu/\beta}(z+\operatorname{cont}(b))\,E_\nu ,
\end{equation}
where \(\operatorname{cont}(i,j)=j-i\) and the horizontal strips have size \(p\).

The identity~\eqref{ex:contents} comes from evaluating \(\prod_{j=m+1}^{m+p}(z+J_j)\), with \(J_j=\sum_{i<j}(i,j)\), in two ways. On each extension, this product acts by the product of the new content factors. In the permutation expansion, each successive fresh letter either starts a cycle of weight \(z\) or inserts after an existing letter, so for a fixed set of \(s\) touched old letters, each receives a nonempty ordered list of fresh letters while the remaining fresh letters form cycles. After fresh symmetrization, every such permutation acts as the same compressed exchange on those old slots (fixing untouched old slots and sending each touched old slot to a fresh one), with total weighted multiplicity
\[
 p!\,[x^p]\left(\frac{x}{1-x}\right)^s(1-x)^{-z}
 =(p)_s(z+s)^{\overline{p-s}}.
\]

Specializing the identity~\eqref{ex:contents} at \(z=-p\) when \(p\ge\beta_1\) isolates the diagram \((p,\beta)\): every extension reaching column \(p+1\) acquires a zero factor, so the only surviving extension of width at most \(p\) adds one box in each of the \(p\) columns. Dividing by \((-1)^p p!\) gives \(B_{(p,\beta)}=\sum_s(-1)^s\mathcal B_s\), since hook lengths below the new first row are unchanged while those in the new first row are \(p-j+1+\beta'_j\). For a fresh column, tensoring the group-algebra identity~\eqref{ex:contents} with the sign character transposes both diagrams and multiplies each \(s\)-exchange by \((-1)^s\), giving the analogous vertical-strip identity with \((-1)^s\mathcal B_s\) and negated contents before any restriction on the number of rows.

\subsection{Differentiation at the bottom row}
Our first structural inequality eliminates diagrams whose bottom row is shorter than the number of rows above it. By stripping off that bottom row and redistributing its boxes as a vertical strip in the upper rows, we show that \(d_\lambda(A)\) is dominated by a convex combination of strictly shorter diagrams, which immediately forces the height condition \(H\le L\le p\) at a minimal-height counterexample.

\begin{proposition}[Height reduction]
\label{ex:bottom}
Let \(\beta\) have \(r\) rows, let \(1\le k\le\min(r,\beta_r)\), and put \(\lambda=(\beta,k)\) and \(n=|\lambda|\). For \(\ell(\nu)\le r\) write \(D_r(\nu)=\dim\mathbb S_\nu\mathbb C^r\). Then
\begin{equation}
\label{ex:bottomineq}
 d_\lambda(A)\le
 \frac{1}{\binom rk D_r(\beta)}
 \sum_{\substack{\nu/\beta\ {\rm vertical}\ k\text{-strip}\\
                  \ell(\nu)\le r}}
 D_r(\nu)d_\nu(A).
\end{equation}
\end{proposition}
\begin{proof}
By the exterior Pieri rule, the weights on the right side of~\eqref{ex:bottomineq} sum to one. To compare \(d_\lambda(A)\) with this average, we build a chain of maps that differentiate in the last row of a polynomial realization and place each removed variable into an alternating tensor, constructing the comparison operators directly from determinants of initial submatrices of a flag.

\paragraph{Row spaces and kernels.}
Work in \(H=\mathbb C^d\) with \(d\ge n\), and set \(h=r+1\), \(p=k-t\), \(\gamma_t=(\beta,p)\) for \(0\le t\le k\), and
\[
 \mathcal V_t=\mathbb S_{\gamma_t}H\otimes\bigwedge^t H .
\]
Here \(p,h,H,P\) are local to the proof of this proposition. We realize \(\mathbb S_{\gamma_t}H\) in the symmetric row model, using variables given by the rows \(z_i\) of an \(h\times d\) matrix \(Z\) under the Fischer inner product (in which squared monomial norms are multi-index factorials); in each exterior power, increasing wedges of an orthonormal basis are orthonormal. By the Cauchy decomposition, the Schur space at multidegree \(\gamma\) is the common kernel of the raising operators \(z_i\cdot\partial_{z_j}\) (\(i<j\)).

To represent operators by kernels, let the columns \(y_i\) of a \(d\times h\) matrix \(Y\) carry the conjugate input variables, so that \(uv^*\) has kernel \(u(Z)\overline{v(Y^*)}\). Writing \(Z_s\) for the first \(s\) rows of \(Z\) and \(Y_s\) for the first \(s\) columns of \(Y\), define
\[
 K_\gamma=\prod_{s=1}^h\det(Z_sY_s)^{\gamma_s-\gamma_{s+1}},
 \qquad
 P_s=Y_s(Z_sY_s)^{-1}Z_s,\quad P=P_r,\quad y=y_h,
 \qquad \gamma_{h+1}=0 .
\]
We compute on nonsingular initial submatrices and extend polynomial identities by continuity. Because \(K_\gamma\) has the required row and column invariances, commutes with the unitary action, and equals one on the coordinate flag on both sides, it represents \(b_\gamma I\) on \(\mathbb S_\gamma H\) for some \(b_\gamma>0\); equivalently, \(K_\gamma\) is the Gram kernel of the tensors formed by wedging the first \(s\) flag vectors once for each column of height \(s\).

For \(t<k\), define the differentiation-and-wedging map
\[
 D_t=\sum_{a=1}^d\partial_{z_{h,a}}\otimes(e_a\wedge\,\cdot\,)
     \quad\text{from }\mathcal V_t\text{ to }\mathcal V_{t+1}.
\]
Derivatives in the last row commute with all raising operators, so \(D_t\) preserves the raising equations; meanwhile, the Schur complement factors the kernel as \(K_{\gamma_t}=K_\beta(z_h(I-P)y)^p\).

\paragraph{Positivity on products.}
To carry positivity across the chain of spaces \(\mathcal V_t\), we construct equivariant operators \(B_t\) on \(\mathcal V_t\) whose expectations are nonnegative on product tensors. For a vector \(m=(m_1,\ldots,m_r)\) of nonnegative integers with sum \(t\), let \(T_m\) be the compression of \(\bigotimes_s P_s^{\otimes m_s}\) to \(\bigwedge^t H\) under the usual isometric alternating embedding (independent of factor order), with \(T_0=1\) when \(t=0\). Set
\[
 \alpha_s=\beta_s-\beta_{s+1}\quad(s<r),\qquad
 \alpha_r=\beta_r+r-k+1,\qquad
 c_m=\prod_{s=1}^r\binom{\alpha_s+m_s-1}{m_s},
\]
taking the coefficient of \(x^{m_s}\) in \((1-x)^{-\alpha_s}\) also when \(\alpha_s=0\), and let \(B_t\) be the operator on \(\mathcal V_t\) with kernel
\[
                 K_{\gamma_t}\sum_{|m|=t}c_m T_m .
\]
In particular, \(B_0=b_\lambda I\). Each \(B_t\) is equivariant and, by the Pieri rule, acts as a scalar \(b_t(\nu)\) on each constituent \(\nu\).

Each summand \(K_{\gamma_t}T_m\) is polynomial and flag-invariant. Whenever \(m_s>0\) and \(c_m>0\), the diagram \(\gamma_t\) contains a column of height \(s\) (at height \(r\), there are \(\beta_r-p\ge t\) such columns when \(t>0\)), and we may take \(m_s\le s\) since otherwise \(T_m=0\). Under the pairing \(\bigwedge^j\mathbb C^s\otimes\bigwedge^{s-j}\mathbb C^s\to\bigwedge^s\mathbb C^s\), the adjoint of the \(j\)-th exterior power of an inverse matrix equals the complementary exterior power divided by the determinant, so taking the \(m_s\)-th exterior power of \(P_s\) introduces at most one determinant denominator. Hence \(K_{\gamma_t}T_m\) is polynomial, and it has the required row and column invariances because every \(P_s\) is invariant under flag operations.

Positivity on product vectors follows from realizing each \(K_{\gamma_t}T_m\) as a slot exchange. In the column-wedge model, mark \(m_s\) slots in one chosen column of height \(s\) for each \(s\), exchange all marked slots with the \(t\) exterior slots, and compress to the two Schur factors. This exchange operator has kernel
\[
 \frac{K_{\gamma_t}}{b_{\gamma_t}}\,
 T_m\prod_{s:m_s>0}\binom{s}{m_s}^{-1}.
\]
On an orthonormal flag, \(P_s\) is the orthogonal projection onto the first \(s\) directions. Grouping the alternating expansion by the subset of vectors in the marked slots shows that the \(m_s\)-slot marginal of the unit \(s\)-wedge is the exterior projection of order \(m_s\) on that subspace divided by \(\binom{s}{m_s}\), and the full alternating compression absorbs the separate alternating projections. Because the flag tensor inner product is \(K_{\gamma_t}\) while the polynomial evaluation vectors have Gram kernel \(K_{\gamma_t}/b_{\gamma_t}\), the isometry identifies a unit wedge product with the evaluation vector scaled by \(\sqrt{b_{\gamma_t}}\), establishing the diagonal kernel on orthonormal flags.

Triangular orthogonalization extends that diagonal identity to all full flags (leaving every \(P_s\) unchanged while transforming both kernels by the same determinant factors), polynomial continuity includes singular flags, and separating entries from conjugate entries recovers the full kernel identity. Because an exchange on a product of two states has expectation equal to the trace of the product of their marked marginals, its expectation is nonnegative. Consequently, \(B_t\) has nonnegative expectation on every product vector, and for \(t>0\) that expectation vanishes whenever the two factors lie in orthogonal subspaces of \(H\).

\paragraph{The differential identity.}
To cancel all intermediate constituents between consecutive stages, we show that for \(0\le t<k\),
\begin{equation}
\label{ex:intertwine}
 \frac{r-t}{k-t}D_t B_t+(t+1)B_{t+1}D_t=0 .
\end{equation}
Write \(K=K_{\gamma_{t+1}}\), and let \(\mathcal P\) denote orthogonal projection in the input variables \(Y\) onto the row type \(\gamma_t\). Differentiating in \(z_h\) gives \(D_t B_t\) the kernel
\[
 pK\sum_{|m|=t}c_m\,((I-P)y)\wedge T_m .
\]
Because the Fischer adjoint of differentiation is multiplication, \(B_{t+1}D_t\) has kernel
\[
 \mathcal P\left[K\sum_{|n'|=t+1} c_{n'} T_{n'}(y\wedge\,\cdot\,)\right],
\]
where \(v\wedge T\) denotes postcomposition by exterior multiplication. In the alternating compression, the distinguished argument sits with equal probability in every slot, and moving that slot to the front in both domain and range cancels the two signs, giving
\[
 (t+1)T_{n'}(y\wedge\,\cdot\,)
   =\sum_{s:n'_s>0}n'_s(P_s y)\wedge T_{n'-e_s}.
\]

To bridge these two kernels, define \(\partial_i=y\cdot\partial_{y_i}\) for \(1\le i\le r\). Because its adjoint is the raising operator \(y_i\cdot\partial_y\), the projection \(\mathcal P\) kills its image, so
\[
 0=\mathcal P\sum_{i=1}^r\partial_i(K y_i\wedge T_m),
\]
where \(K T_m\) is polynomial whenever \(c_m>0\) by the same column count as before. Logarithmic differentiation gives
\[
 \sum_i y_i\partial_i K
   = K\sum_{s=1}^r
       (\gamma_{t+1,s}-\gamma_{t+1,s+1})P_s y ,
\]
since the full determinant already contains \(y\) and has zero derivative. For the projection factors, \(\partial_i P_s=(I-P_s)y\, e_i^\top(Z_sY_s)^{-1}Z_s\) when \(i\le s\) and \(\partial_i P_s=0\) when \(i>s\). On decomposable arguments (and hence by linearity), in each differentiated slot the sum replaces the leading \(y_i\) by \(P_s\) applied to that slot's argument, and swapping it past \((I-P_s)y\) produces a minus sign:
\[
 \sum_i y_i\wedge\partial_i T_m
   =-\sum_s m_s ((I-P_s)y)\wedge T_m.
\]

Combining the three derivative terms and writing \(y=(I-P)y+P y\) gives
\[
 0=\mathcal P K
 \left[(r-t)((I-P)y)\wedge T_m+
       \sum_s(\alpha_s+m_s)(P_s y)\wedge T_m\right],
\]
using \((r-t)+\beta_r-(p-1)=\alpha_r\) in the last coordinate. Multiplying by \(c_m\), summing over \(|m|=t\), and substituting \((\alpha_s+m_s)c_m=(m_s+1)c_{m+e_s}\) collects in the second sum exactly the alternating formula for \((t+1)T_{n'}\); when \(m_s=s\), any putative extra term vanishes by alternation on \(s+1\) vectors in an \(s\)-space. Because the first sum is already a derivative on the output side, it lies in the input Schur space, so the two kernel formulas imply the intertwining identity~\eqref{ex:intertwine}.

\paragraph{Nonvanishing on shared constituents.}
For the intertwining identity~\eqref{ex:intertwine} to force the scalar eigenvalues \(b_t(\nu)\) and \(b_{t+1}(\nu)\) to cancel, \(D_t\) must act nonzeroly on every constituent \(\nu\) shared by \(\mathcal V_t\) and \(\mathcal V_{t+1}\). For \(t<k\), a vertical-\(t\)-strip child \(\nu\) of \(\gamma_t\) also occurs at stage \(t+1\) precisely when no box is added to row \(h\) at stage \(t\), so the strip at stage \(t+1\) contains the corner removed from row \(h\). The gradient on the last row is equivariant and scales squared norms by \(p\), so it gives the unique embedding (by Pieri) of \(\mathbb S_{\gamma_t}H\) into \(\mathbb S_{\gamma_{t+1}}H\otimes H\) up to scale; the remaining factor of \(D_t\) alternates that distinguished slot with the other \(t\) slots.

On every shared constituent \(\nu\), that alternation is nonzero. Indeed, the multiplicity space for adjoining \(t+1\) single slots carries Young's orthogonal basis of standard paths on \(\nu/\gamma_{t+1}\), in which the vertical-Pieri sign line has every coordinate nonzero (by the Pieri analysis above). In particular, the sign line projects nonzeroly onto the paths beginning at the removed corner; because that projection alternates the last \(t\) slots, it coincides with the line furnished by the gradient embedding, proving nonvanishing.

\paragraph{Final scalars.}
It remains to evaluate \(b_k(\nu)\) on the surviving children \(\nu\) of height at most \(r\) at stage \(t=k\). Because the flag kernels restrict to subspaces, we may compute \(b_k(\nu)\) in \(H=\mathbb C^r\); the constant \(b_\beta\) is unchanged (the unit highest-weight tensor in the first \(r\) coordinates has the same Fischer norm in any ambient dimension), and now \(P_r=I\). Writing \(\mathcal B_j\) for the \(j\)-pair exchange average multiplied by \(\binom{|\beta|}{j}\) on old type \(\beta\) and fresh sign, we obtain
\[
 B_k/b_\beta=\sum_{j=0}^k\binom{r-j}{k-j}\mathcal B_j .
\]
Indeed, on the old flag tensor, marking \(q\) slots in a column of height \(s\) contributes the alternating compression of \(P_s^{\otimes q}\), because the \(\binom{s}{q}\) choices cancel the marginal denominator. Assigning \(m_s\) marks across the \(d_s=\beta_s-\beta_{s+1}\) columns of height \(s\) (\(\beta_{r+1}=0\)) therefore carries the coefficient \(\binom{d_s+m_s-1}{m_s}\), while \(m_s>s\) kills the compression. The remaining \(k-j\) fresh slots contribute identities weighted by the coefficients of \((1-x)^{-(r-k+1)}\) in degree \(k-j\), which combine with the height-\(r\) columns to recover \(\alpha_r\); polarization lifts this diagonal identity to the operator identity.

Twisting the content identity~\eqref{ex:contents} by sign and setting \(z=-r\) then yields
\[
 b_k(\nu)=\frac{b_\beta}{k!}
                 \prod_{b\in\nu/\beta}(r+\operatorname{cont}(b)),
\]
since dividing by \((-1)^k k!\) produces the coefficient \((k)_j(r-j)_{k-j}/k!=\binom{r-j}{k-j}\) at level \(j\). Every scalar \(b_k(\nu)\) is strictly positive whenever \(\ell(\nu)\le r\).

\paragraph{Cancellation and normalization.}
We now assemble the inequality~\eqref{ex:bottomineq}. Let \(L_t\) be the mean expectation of \(B_t\) on \(X_{\gamma_t}(T)\otimes X_{(1^t)}(S)\) for a uniform \(t\)-set \(S\) with complement \(T=S^c\), extending \(B_t\) by the identity on the old Specht multiplicity space. Tracing out that multiplicity space leaves a positive combination of product states, so positivity of \(B_t\) gives \(L_t\ge0\), with \(L_t(I_n)=0\) for every \(t>0\). By the split normalization of the preceding subsection, the average squared projection onto a child \(\nu\) equals \(f^\nu d_\nu(A)/(\binom nt f^{\gamma_t})\), and hence
\[
 \binom nt f^{\gamma_t} L_t
 =\sum_{\nu/\gamma_t\ {\rm vertical}\ t\text{-strip}}
      f^\nu b_t(\nu)d_\nu(A).
\]

Multiplying this identity by \(w_t=(k)_t t!/(r)_t\) and summing over \(0\le t\le k\) telescopes all intermediate children. Because \(w_{t+1}/w_t=(k-t)(t+1)/(r-t)\), the intertwining relation~\eqref{ex:intertwine} and nonvanishing cancel every child shared by stages \(t\) and \(t+1\). Conversely, any child whose row \(h\) has positive length \(u\) appears at the two stages \(p=u\) and \(p=u-1\) (both base shapes are valid since \(u\le k\le\beta_r\), and the strip toggles precisely the box \((h,u)\)), and cannot appear at a third stage because row \(h\) already has length \(p\) at the earlier stage. Only the \(t=0\) term \(f^\lambda b_\lambda d_\lambda\) survives on the left (together with nonnegative terms for \(t>0\)), and only the final children \(\nu\) of height at most \(r\) survive at \(t=k\) on the right.

For each surviving child \(\nu\), the hook-content dimension formula writes its \(\nu\)-dependent weight as
\[
 f^\nu\prod_{b\in\nu/\beta}(r+\operatorname{cont}(b))
 =\frac{n!\,D_r(\nu)}{\prod_{b\in\beta}(r+\operatorname{cont}(b))}.
\]
Because \(L_t(I_n)=0\) for all \(t>0\), dropping the nonnegative \(t>0\) terms gives equality at \(A=I_n\), so normalizing the surviving weights proves the height-reduction bound~\eqref{ex:bottomineq}.
\end{proof}

At a maximizing diagram of minimum height \(H\ge2\), Proposition~\ref{ex:bottom} forces the last row to have length at least \(H\); otherwise it would produce a maximizing diagram of strictly smaller height. Writing \(\lambda=(p,\beta)\) and \(h=H-1\), we obtain
\[
 H\le L\le p,\qquad Hh\le m\le p h,\qquad n\le p^2,\qquad \beta'_1=\cdots=\beta'_H=h.
\]
We refer to these inequalities collectively as the \emph{height condition}.

\subsection{One family of nonnegative masses for both rows}
To compare the maximizing immanant \(S=d_\lambda/P\) with the merged immanant \(R=d_+/P\) without losing control to alternating signs, we expand both quantities as linear combinations of a single family of nonnegative masses \(u_U\) indexed by column subsets of \(\beta\).

For a fresh row of length \(p\ge L\), we compare the Pieri children \((p,\beta)\) and \(\nu_+=(p+L,\beta_2,\ldots)\). Throughout this subsection, all split expectations (including squared norms) are averaged over splits and divided by \(P\) unless stated to be on a single input, where homogeneity makes the normalization immaterial. Write \(b_j\) for the resulting expectation of \(\mathcal B_j\). The alternating identity of the previous subsection gives \(S=\sum_j(-1)^j b_j\), while \(R\) is the expectation of \(B_+=B_{\nu_+}\).

\paragraph{Column contractions.}
For this calculation, number the \(L\) columns of \(\beta\) in weakly increasing order of height \(a_j\), and set \(d_j=a_j+j-1\). Because the sum of exchanges commutes with old slot permutations, its value on the old isotypic component can be computed in a chosen exterior-column copy after taking the partial trace over the old Specht multiplicity space. Under compression to the fresh symmetric row, two swaps using the same exterior column vanish, since they would carry antisymmetry into fresh symmetry. Moreover, for a fixed set \(J\) of columns, the assignment of fresh slots is immaterial.

Transposing all old slots converts disjoint swaps into tensor products of \(|\Omega\rangle\langle\Omega|\), where \(\Omega=\sum_i\bar e_i\otimes e_i\), with the transpose acting in the conjugate representation (no general positivity of partial transpose is used). Decomposing the resulting old density into pure states and taking one old vector \(X\) alongside the fresh symmetrized product \(Y\), each product expectation becomes a squared contraction norm on \(\bar X\otimes Y\), with the choice of slot in column \(j\) contributing multiplicity \(a_j\).

Accordingly, we define the exterior contraction on column \(j\) to be \(\sqrt{a_j}\) times contraction of the first slot in the isometrically embedded wedge of degree \(a_j\). For a subset \(J\) of columns, take one such contraction in each column of \(J\) against distinct fresh slots. Let \(M_J\) denote the sum of the corresponding exchanges over choices of old slots, and let \(m_J\) denote its expectation (equivalently, the squared norm after these contractions), so that \(b_j=\sum_{|J|=j}m_J\). The same convention applies to products of arbitrary exterior powers with spectators, with contraction on an empty column equal to zero.

Subset inversion now expresses all exchange moments \(m_J\) and \(b_j\), and hence the alternating sum \(S\), in terms of nonnegative column-subset masses \(u_U\).

\begin{lemma}[Subset inversion]
\label{ex:mass}
There are \(u_U\ge0\) indexed by subsets of the \(L\) columns. With \(u_k=\sum_{|U|=k}u_U\) and \(W_k=2p+L-k-1\) they satisfy
\begin{align*}
 m_J&=\sum_{U\supseteq J}\omega_{|J|,|U|}u_U,\qquad
 \omega_{j,k}=\frac{(W_k)_j}{(p)_j},\\
 b_j&=\sum_{k\ge j}B_{jk}u_k,\qquad B_{jk}=\binom kj\omega_{j,k},\qquad
 S=\sum_k(-1)^k E_k u_k,\qquad E_k=\frac{(p+L-2)_k}{(p)_k}.
\end{align*}
\end{lemma}
\begin{proof}
We first establish a nonnegative alternating combination of the residual moments after contracting a subset \(S\) of \(s\) columns. Set \(t=L-s\) and \(r=p-s\), and embed the fresh span into a space of dimension \(q=p\) by adjoining unused directions. When \(r,t>0\), put \(D'=t+r+q-2\). Upon restriction to the fresh space, each exterior column decomposes as a direct sum of exterior powers inside that space paired with complementary exterior powers as spectators, so every old type \(\sigma\) on the untouched columns has width at most \(t\). Its twisted dual therefore has shape \(\eta_j=t-\sigma_{q+1-j}\).

Call the operator obtained by taking a partial matrix element on a unit fresh power \(y^{\otimes r}\) its \emph{symbol}. Letting \(N_y\) denote the differential at \(s=0\) of scaling the unit direction \(y\) by \(e^s\), the exchange sum on \(y^{\otimes r}\) before transposition equals the \(i\)-th elementary symmetric polynomial in commuting one-position projections onto \(y\). Because these projections are idempotent and their sum preserves each type, that sum equals \(\binom{N_y^\sigma}{i}\) on type \(\sigma\). Differentiating the dual action gives \(N_y^\eta=tI-(N_y^\sigma)^\top\), so the symbol of the transposed operator \((r)_i\mathcal B_i\) is \(\binom ri(tI-N_y^\eta)_i\), tensored with the identity on spectators and multiplicity spaces.

For \(u=tI-N_y^\eta\), differencing \((z+u)^{\overline r}\) at \(u=0\) yields the finite-difference identity
\[
\sum_{i=0}^r\binom ri(u)_i(z+i)^{\overline{r-i}}=(z+u)^{\overline r}
=(-1)^r(1-r-z-t+N_y^\eta)^{\overline r} .
\]
Applying the untwisted content identity~\eqref{ex:contents} to \(\eta\) with parameter \(1-r-z-t\) on the right, via the same number-operator relation, equates the symbols of both sides on every unit fresh power \(y^{\otimes r}\). Separating \(y\) and \(\bar y\) in this homogeneous polynomial lifts symbol equality to equality of the full operators on the symmetric fresh space, an essential step because the residual input can be entangled.

On any Pieri child \(\gamma\) of \(\eta\), the resulting eigenvalue is \(\prod_{b\in\gamma/\eta}(z+t+r-1-\operatorname{cont} b)\). Evaluating at \(z=-D'\) and dividing by \((-D')^{\overline r}\) produces coefficients \((-1)^i(r)_i/(D')_i\) on the old-transposed exchanges \(\mathcal B_i\), with eigenvalues \(\prod_{b\in\gamma/\eta}(q-1+\operatorname{cont} b)/(D')_r\ge0\), since every child has at most \(q\) rows and \(D'\ge r\). When \(t=0\) or \(r=0\), the residual operator is simply the identity.

Applying this residual positivity with the unused portions of contracted columns as spectators, and summing over the first choices of slots, we obtain
\[
G_S=\sum_{J\subseteq S^c}(-1)^{|J|}\frac{(p-s)_{|J|}}{(2p+L-2s-2)_{|J|}}m_{S\cup J}\ge0 ,
\]
where each \(m_{S\cup J}\) appears once with its own multiplicities because the fresh assignments can be fixed in any order. We invert this triangular system explicitly: the candidate inverse coefficient from \(S\) to \(U\supseteq S\) (with \(k=|U|\)) is \((p-s)_{k-s}/(2p+L-2k)^{\overline{k-s}}\). For \(b=k-s>0\) and \(a=2p+L-2s-2\), the composition divided by \((p-s)_b\) equals
\[
\frac{(a-2b+1)!}{a!}\sum_{j=0}^b(-1)^j\binom bj(a-j)_{b-1}=0
\]
because \((a-j)_{b-1}\) has degree \(b-1\) in \(j\) (with \(a-2b+1\ge0\) even when \(p=L=k=1\)), while the diagonal entry at \(b=0\) is one.

Defining \(u_U=(p)_kG_U/(2p+L-2k)^{\overline k}\ge0\) therefore yields \(m_S=\sum_{U\supseteq S}(W_k)_s u_U/(p)_s\) with \(W_k=2p+L-k-1\). Summing over \(|S|=s\) gives \(B_{sk}=\binom ks(W_k)_s/(p)_s\), and forming the alternating sum over \(s\) gives \((p-W_k)_k/(p)_k=(-1)^k E_k\). Indeed, for integral \(0\le W_k\le p\), that alternating sum is the inclusion-exclusion probability of avoiding \(W_k\) distinguished objects in a sample of \(k\) out of \(p\); because both sides are polynomials of degree at most \(k\le p\) in \(W_k\), those values determine the identity everywhere, including \(E_1=0\) when \(p=L=1\).
\end{proof}

We now expand the merged immanant \(R\) in the same nonnegative masses \(u_U\), obtaining strictly positive coefficients \(Z_U\).

\begin{lemma}[The merged projection]
\label{ex:merged}
With the ascending column order used above,
\begin{align*}
 R&=\sum_U Z_U u_U,\qquad Z_U=\sum_{J\subseteq U}(W_{|U|})_{|J|}w(J),\\
 w(J)&=\prod_{j\in J}d_j^{-1}\prod_{j\notin J}(1+|J\cap[j-1]|/d_j),\qquad d_j=a_j+j-1 .
\end{align*}
\end{lemma}
\begin{proof}
Let \(E_i\) be the subspace spanned by the first \(i\) vectors of an orthonormal flag. On the unit nested-wedge tensor and a unit fresh power \(y^{\otimes p}\), put \(x_j=\|\Pi_{E_{a_j}}y\|^2\). By the one-slot wedge marginals, the symbol of \(M_J\) is \(\prod_{j\in J}x_j\). Just as in the bottom-row proof, triangular extension, polynomial polarization, and spanning determine equivariant operators uniquely from these symbols. Row symmetrization maps the old highest-weight vector to a nonzero multiple of \(F(Z)=\prod_j\det Z_{[a_j],[a_j]}\), so it is proportional to an isometry on this irreducible.

Compressing the symmetrizer on the first old row and the \(p\) fresh slots isolates the single Pieri child \(\nu_+\), making it a scalar multiple of \(B_+\). Indeed, any child supporting \(p+L\) symmetric slots must have width at least \(p+L\) by horizontal Pieri, and \(\nu_+\) is the sole child of that width (adding every box to the first row); multiplicity one then gives proportionality to the projection onto \(\nu_+\).

To evaluate the proportionality constant, choose \(y\) orthogonal to the old flag (enlarging the ambient space if needed). On that input, the row symmetrizer has expectation \(1/\binom{p+L}p\). By contrast, the normalized merged projection \(B_+\) has expectation one: the \(\binom{m+p}p\) placements of the fresh labels produce orthogonal copies of an old Specht module forming its induction with the fresh trivial module, and by equivariance the central projection (whose trace on the induction is \(f^{\nu_+}\)) compresses to the same scalar on each old copy. Because an intertwiner from the sum of translates is freely determined on one old copy subject to its stabilizer action, the multiplicity of \(\nu_+\) equals the intertwiner dimension on one copy, which is one by Pieri. Hence \(B_+\) equals \(\binom{p+L}p\) times the compressed row symmetrizer.

In the Fischer model, contracting a homogeneous symmetric row against \(k\) copies of the fresh direction \(y\) produces the directional derivative divided by \((L)_k\) in polynomial coordinates, while squared Fischer norms differ from tensor norms by the factorial of the degree. A fixed exchange of \(k\) slots of the first row therefore has expectation
\[
 \frac{\|\partial_{1,y}^k F\|^2}{(L)_k\|F\|^2} .
\]
Multiplying by its relative multiplicity \(\binom Lk\binom pk\) gives the total coefficient \(\binom pk/k!\) on this derivative norm ratio.

To evaluate the ratio, integrate \(|F|^2\) against independent standard complex Gaussian rows starting from the bottom row. Orthogonalizing the rows of each minor in order shows that at row \(i\), each column of height \(a_j\ge i\) contributes the squared projection onto \(E_{a_j}\) intersected with the orthogonal complement of earlier rows, a subspace of dimension \(a_j-i+1\) almost surely. Because the subspaces at each fixed step are nested, their joint Gaussian moment depends only on these dimensions, and the same remains true when the first row is translated by \(ty\). Iterating upward leaves a common constant times a single Gaussian moment \(Q(t)\), so Taylor expansion and orthogonality of distinct degrees express the symbol of \(B_+\) as
\[
 \sum_k(p)_k[|t|^{2k}]Q(t)/Q(0),\qquad Q(t)=\mathbb E\prod_j\|\Pi_{E_{a_j}}(g+ty)\|^2 .
\]

Expanding \(Q(t)\) by the complex Gaussian moment formula turns this expectation into a sum over directed cycles and paths. Because a single standard complex Gaussian satisfies \(\mathbb E g^a\bar g^b=\mathbf1_{a=b}a!\) by polar integration, we match each Gaussian coordinate to a conjugate occurrence over all bijections. Each vertex \(j\) supplies one source and one target, each either Gaussian or translated, so each matching decomposes into directed cycles and directed paths (allowing singleton cycles and singleton paths). Because the projections \(\Pi_{E_{a_j}}\) are nested, a cycle contributes the trace of the product of its projections, namely \(a_j\) at its minimum index \(j\), while a path contributes \(|t|^2 x_j\) at its minimum index \(j\).

Inserting the largest label \(j\) inductively sums these cycle-and-path weights in closed form (a bijection whose inverse deletes the largest label). If \(j\) is prescribed to be a path minimum, it starts a new path of weight \(|t|^2 x_j\); otherwise, \(j\) either starts a new cycle of weight \(a_j\), inserts after any of the \(j-1\) existing vertices, or attaches at the start of any existing path. For a prescribed set \(J\) of path minima, each non-minimum \(j\notin J\) therefore contributes total weight \(a_j+(j-1)+|J\cap[j-1]|=d_j+|J\cap[j-1]|\). Consequently \(Q(0)=\prod_jd_j\) and
\[
B_+=\sum_J(p)_{|J|}w(J)M_J,\qquad
w(J)=\prod_{j\in J}d_j^{-1}\prod_{j\notin J}(1+|J\cap[j-1]|/d_j).
\]
Substituting the subset-inversion formula of Lemma~\ref{ex:mass} completes the proof.
\end{proof}

\paragraph{Evaluating the coefficient.}
For \(k=|U|\), the mass \(u_U\) carries the coefficient \(Z_U=\sum_{J\subseteq U}(W_k)_{|J|}w(J)\) in \(R\). Call the columns in \(U\) \emph{eligible}, and scan all columns in increasing order of height \(a_j\). When \(a\) positions have already been selected, an eligible column carries omission weight \(1+a/d_j\) and selection weight \((W_k-a)/d_j\), both nonnegative. Lowering every ineligible omission weight to one and summing backward yields \(Z_U\ge\prod_{j\in U}(1+W_k/d_j)\ge Z_k^{\rm prod}\), where \(Z_k^{\rm prod}\) uses the \(k\) largest denominators because \(d_j\) is increasing.

The orbit symmetry of equal-height columns will sharpen this lower bound in the next subsection. Permuting equal-height wedge factors fixes the generating nested wedge and commutes with the common linear action, so it fixes the entire highest-weight copy pointwise. Consequently, \(m_J\), \(G_U\), and \(u_U\) are constant on the corresponding column-permutation orbits, even though the ordered coefficients \(w(J)\) need not be.

\subsection{Bounds from the shape of the diagram}
With both \(S\) and \(R\) expressed in the same nonnegative masses \(u_U\), we can test when \(R\) dominates \(S\) purely from the shape of the diagram. We first show that if \(H\le2p\), every merge after the first weakly increases the normalized immanant, giving \(R\le1\). We then average over equal-height columns to confine any excess at a maximizing diagram of minimum height to even degrees \(k/p>18/25\).

Relabel the column heights of \(\beta\) in the usual decreasing order as \(c_i=\beta'_i\), so that
\[
 Z_k^{\rm prod}=\prod_{i=1}^k\left(1+\frac{W_k}{c_i+L-i}\right).
\]
Call an even level \(k>0\) \emph{unfavorable} if \(E_k>Z_k^{\rm prod}\). Because odd levels enter \(S\) with negative sign, the absence of unfavorable levels immediately forces \(S\le R\).

In fact, for any diagram of height \(H\le2p\), every merge after the first has no unfavorable levels. At any such later merge, the new first row has length \(p'\ge p+L\) and the new second row has length \(L'\le L\). For every \(k\le L'\), each factor of \(E_k\) is below two (since \(p'-k+1\ge p+1\)), whereas every factor of \(Z_k^{\rm prod}\) is at least two (since \(W'_k\ge2p'-1\) exceeds every denominator). Iterating merges down to a single row therefore gives \(R\le1\); in particular, every violating diagram with \(H\le2p\) must have at least one unfavorable level.

The same product bound yields a clean two-row inequality that we use later. For a two-row partition \((p,q)\) with \(p=n-q\ge2q\), every tail column has height one, so \(W_k\ge 2p-1\ge3q\) while each denominator is at most \(q\). Thus \(Z_k^{\rm prod}\ge4^k\) and \(E_k\le2^k\), giving \((-1)^k E_k\le(1+Z_k^{\rm prod})/2\) at every level \(k\). Since \(b_0=H_q/P\) and the merge is the single row \((n)\), it follows that
\[
 d_{(n-q,q)}(A)\le(P+H_q)/2\qquad (n\ge3q).
\]

\paragraph{Equal columns.}
To sharpen \(Z_k^{\rm prod}\) at a minimal-height extremum, we exploit the orbit constancy of \(u_U\) on blocks of equal-height columns. Assume the height condition. In the increasing column order used for \(Z_U\), the last \(H\) columns have denominators \(c,\ldots,c+H-1\) with \(c=L-1\). More generally, consider any final equal-height block of length \(g\) with denominators starting at \(c>0\), and put \(W=W_k\). When \(a\) positions have been selected earlier and \(\ell\) positions in this block are eligible, the average continuation factor over all \(\binom g\ell\) placements of the eligible positions is
\begin{equation}
\label{ex:blockavg}
 \frac{(c+W)^{\overline\ell}}{c^{\overline\ell}}
 \frac{(c+a+\ell)^{\overline{g-\ell}}}{(c+\ell)^{\overline{g-\ell}}}.
\end{equation}
To verify the formula~\eqref{ex:blockavg}, factor out the all-omission weight \((c+a)^{\overline g}/c^{\overline g}\). When all positions are eligible, induction on \(i\) shows that after \(i\) positions the normalized coefficient of \((W-a)_j\) is \(\binom ij/(c+a)^{\overline j}\): passing from \(i\) to \(i+1\) multiplies this coefficient by \(1+j/(c+a+i)\) and adds the preceding coefficient divided by \(c+a+i\). Over a uniform \(\ell\)-subset of eligible positions, each \(j\)-set is eligible with probability \(\binom\ell j/\binom gj\). Differencing the numerator as a polynomial in \(W-a\) establishes the identity
\[
 \sum_{j=0}^\ell \binom\ell j\frac{(W-a)_j}{(c+a)^{\overline j}}
 =\frac{(c+W)^{\overline\ell}}{(c+a)^{\overline\ell}},
\]
and restoring the all-omission factor proves~\eqref{ex:blockavg}.

Applying the block average~\eqref{ex:blockavg} with \(g=H\), the second factor is at least one, each earlier eligible column contributes joint weight at least \(1+W/c\), and every other omission contributes at least one. Backward summation therefore bounds the orbit average of \(Z_U\) from below by
\[
 Z^{\rm eq}_k=\prod_{i=0}^{k-1}(1+W_k/(L-1+i)).
\]
Under the height condition we set \(Z_k=\max(Z_k^{\rm eq},Z_k^{\rm prod})\), since both lower bounds hold on the same orbit. In particular, because \(L\le p\) and the same finite-difference identity expresses the right side below in the masses \(u_k\) with denominators \(p-1+i\), we obtain
\[
 R\ge\sum_k Z_k u_k\ge M:=\sum_j \frac{(p)_j}{(p-1)^{\overline j}}b_j ,
\]
where the \(j=1\) term is included.

\paragraph{Monotonicity.}
For any decreasing column-height list \(c_i\), replacing the first \(k\) heights by their mean weakens the product bound \(Z_k^{\rm prod}\): the original denominators majorize the averaged ones in prefix sums, and \(\log(1+W_k/x)\) is convex. Here and throughout the paper, such convex-sum inequalities follow by applying supporting lines at the smaller list in majorization order and summing by parts against the decreasing slopes. Raising the mean further weakens the bound as well. For any upper bound \(r\) on the mean of the first \(k\) heights, we therefore have
\[
 \frac{E_k}{Z_k^{\rm prod}}\le
 D(p,L,k,r):=\frac{(p+L-2)_k(r+L-1)_k}
 {(p)_k(r+2p+2L-k-2)_k}.
\]
Note that \(E_k/Z_k^{\rm eq}=D(p,L,k,k-1)\). For \(2\le k\le L\), the ratio \(D\) increases with both \(L\) and \(r\): in its logarithmic derivative with respect to \(L\), each summand takes the form \(1/A+1/B-2/C\ge0\), where \(A=p+L-2-i\), \(B=r+L-1-i\), and \(C=B+W_k\ge\max(A,B)\). We abbreviate \(D_{p,k}(r)=D(p,p,k,r)\).

\paragraph{Location of the excess.}
At a maximizing diagram of minimum height, the orbit-averaged coefficient \(Z_k^{\rm eq}\) can fall short of \(E_k\) only when \(D_{p,k}(k-1)>1\), and that inequality forces \(c=k/p>18/25\). Indeed, reversing the order of factors in one numerator yields
\[
 D_{p,k}(k-1)
 =\prod_{i=0}^{k-1}\frac{(2p-2-i)(p-1+i)}{(4p-3-i)(p-i)}
 \le \exp\left(p\int_0^c
        \log\frac{(2-t)(1+t)}{(4-t)(1-t)}\,dt\right),
\]
using \((2p-2-i)/(4p-3-i)\le(2p-i)/(4p-i)\) and \(p-1+i\le p+i\), together with the fact that the integrand is increasing so its left Riemann sum bounds the integral from below (including at the integrable endpoint \(c=1\)). The resulting integral is convex in \(c\), vanishes at \(c=0\), and is strictly negative at \(c=18/25\); the last sign is equivalent to the exact integer inequality \(50^{50}7^7\cdot43^{43}82^{82}<32^{32}100^{100}25^{50}\).

\subsection{A joint constraint on the first two rows and the columns}
\label{ex:geometry}
The \(18/25\) threshold used only the crude worst-case bound \(L\le p\). By retaining both the actual second-row length \(L\) and the average height of the first \(k\) columns, we next derive joint geometric inequalities that rule out diagrams that are too tall or too sparse, yielding the area bound \(n>p+.24p^2\) and the linear height constraint used throughout the remainder of the proof.

Introduce the rescaled shape parameters
\[
 e=L/p,\qquad c=k/p,\qquad y=\frac{1}{kp}\sum_{i=1}^k\beta'_i,
 \qquad x=m/p^2 ,
\]
so that \(y\le (H-1)/p\) and \(cy\le x\). For \(0<c\le e\le1\), define the integral envelope
\[
 \mathcal F(e,y,c)=\int_0^c
 \log\frac{(1+e-t)(y+e-t)}
               {(1-t)(y+2+2e-c-t)}\,dt ,
\]
taking the limiting value at any endpoint singularity.

\begin{proposition}[Necessary shape conditions]
\label{ex:shape}
Every unfavorable level satisfies
\[
 0<\log(E_k/Z_k^{\rm prod})\le p\mathcal F(e,y,c),\qquad
 L+.28(H-1)>1.06p\quad\text{if } H\le2p .
\]
If \(H\le p\), then \(c>.542\) and \(cy>.24\). The stronger \(c>.72\) concerns the terms left after the equal-column average. In particular every \(\lambda\) with \(d_\lambda>P\), without a minimum-height assumption, satisfies
\begin{equation}
\label{ex:allshapes}
 n>p+.24p^2,\qquad H\le 2p\ \Longrightarrow\ L+.28(H-1)>1.06p .
\end{equation}
\end{proposition}
\begin{proof}
Replacing the first \(k\) column heights by their mean \(py\) gives the integral upper bound on \(\log(E_k/Z_k^{\rm prod})\). Because the original decreasing heights majorize this constant vector, adding the decreasing offsets \(L-i\) preserves majorization, and convexity of \(\log(1+W_k/u)\) lowers \(Z_k^{\rm prod}\). To pass from the resulting discrete product to the integral, put \(s=pt\in[j,j+1]\) for \(0\le j<k\) and compare factors via
\[
 \frac{p+L-2-j}{py+2p+2L-k-2-j}\le
 \frac{p+L-s}{py+2p+2L-k-s},\qquad
 \frac{py+L-1-j}{p-j}\le\frac{py+L-s}{p-s}.
\]
The first inequality subtracts the same positive shift \(2+j-s\) from numerator and denominator of a fraction less than one, while in the second the numerator increases and the denominator decreases from left to right. Integrating over \(t\in[0,c]\) yields \(\log(E_k/Z_k^{\rm prod})\le p\mathcal F(e,y,c)\).

Differentiating the integrand shows directly that this integral envelope \(\mathcal F(e,y,c)\) increases in both \(y\) and \(e\); moreover, \(\mathcal F\) is convex in \(c\) whenever \(y+e\ge1\). Indeed, its first derivative in \(c\) is
\[
 \log\frac{(1+e-c)(y+e-c)(y+2+2e-c)}
               {(1-c)(y+2+2e-2c)^2},
\]
and setting \(a=1+e-c\ge1\) gives a second derivative bounded below by
\[
 \frac1{1-c}-\frac1{y+e-c}+\frac3{y+2a}-\frac1a .
\]
When \(y\le1\), both differences are nonnegative. When \(y>1\), the first difference is at least \((y-1)/y\), while the negative of the second is \((y-a)/(a(y+2a))\le(y-1)/y\), so their sum remains nonnegative.

Combining monotonicity with convexity in \(c\) excludes every disallowed region through finite endpoint checks. Suppose \(H\le2p\) and the linear inequality \(L+.28(H-1)>1.06p\) fails. Cover \([0,2]\) by subintervals \([l,l+.005]\) of step \(.005\), take the subinterval containing \(y\), and set \(b=\min(1,1.06-.28l)\). Then \(e\le b\) and \(b+l+.005\ge1\), so on \([0,b]\) the upper bound \(\mathcal F(b,l+.005,c)\) is convex, vanishes at \(c=0\), and is strictly negative at \(c=b\) across all \(400\) intervals; this negativity excludes the level. When \(H\le p\), the same test at \((e,y,c)=(1,1,.542)\) forces \(c>.542\). If in addition \(cy\le.24\), partition \([.542,1]\) by consecutive pairs \((l,b)\) from
\[
 .542,\ .70,\ .80,\ .90,\ .95,\ .98,\ 1 ;
\]
on each subinterval \(l\le c\le b\), the bound \(\mathcal F(1,.24/l,c)\) is convex and strictly negative at \(b\).

All of these endpoint signs are certified by exact integer arithmetic in \code{Verification/Paper_I/Manuscript/checks/shape.py}. Explicitly, putting \(J(t)=t\log t\) with \(J(0)=0\), the integral \(\mathcal F(e,y,c)\) equals the sum of \(J\) over the first list below minus its sum over the second list:
\[
 (1+e,1-c,y+e,y+2+2e-2c),\qquad
 (1,1+e-c,y+e-c,y+2+2e-c).
\]
Because the two lists have equal sum, clearing denominators and comparing products of \(j^j\) (with \(0^0=1\)) determines the sign exactly.

To remove the minimum-height assumption and obtain the bounds~\eqref{ex:allshapes}, start from any violating diagram \(\lambda\). Whenever its last row is shorter than its height, Proposition~\ref{ex:bottom} produces a violating child with fewer rows and a first row at least as long. At termination the resulting violating child has height at most its width, so it must possess an unfavorable level by the later-merge argument above; its area inequality then yields \(n>p+.24p^2\) for the original width as well. For the second implication in~\eqref{ex:allshapes}, when \(H\le2p\) every merge after the first satisfies the same product bounds (including at \(H=2p\)), so the original diagram itself has an unfavorable level and the linear constraint applies directly.
\end{proof}

\section{Reversing contractions and comparing signed moments}
\label{sec:signed}
The product bound of Section~\ref{sec:exchange} tests each exchange level in isolation and therefore misses cancellations between levels. To couple distinct levels on a single split, we develop three complementary tools in this section: convex hulls enclosing ordinary and dual exchange moments, a contraction-reversal inequality (Lemma~\ref{ex:revlemma}) that bounds high-degree contractions by lower-degree ones on a shared output, and signed moment inequalities that control partial transposes through a positive auxiliary operator (together with a column-shortening refinement when the tallest column dominates the error).

Throughout this section, let \(W\) be a \(p\)-dimensional space containing the fresh labels. After taking the fresh matrix element of an exchange, every exchanged old slot is supported in \(W\), so old tensor slots orthogonal to \(W\) act only as spectators (carrying identity operators). We therefore decompose each exterior power according to its degree in \(W\), treating the complementary degree as a spectator.

\subsection{Two convex hulls}
To extract inequalities linking different exchange degrees on a single split, we enclose both the ordinary exchange moments and their twisted-dual reflections inside explicit polytopes generated by content strips.

On an old polynomial representation of width at most \(e\) and a fresh \(\operatorname{Sym}^k W\), take unit states separately, allowing spectators on the old side, and let \(c_j\) denote the expectation of \(\mathcal B_j\) from~\eqref{ex:contents} at fresh size \(k\). On unit fresh powers \(x^{\otimes k}\), each exchange inserts a directional projection, so the old operator is \(\binom{N_x}j\), where \(N_x\) counts the old slots in direction \(x\). For a content list \(\gamma=(\gamma_1,\ldots,\gamma_k)\), define the vector \(v(\gamma)\) via the polynomial identity
\[
 P_{v(\gamma)}(z):=\prod_{i=1}^k(z+\gamma_i)
 =\sum_{j=0}^k(k)_j v_j(\gamma)(z+j)^{\overline{k-j}} .
\]
For any increasing sequence \(a=(a_0,\ldots,a_{q-1})\) of lower bounds strictly below \(e\), define the convex hull
\[
 \mathcal V(e,k;a)=\operatorname{conv}
 \left\{v(a_0,\ldots,a_{s-1},e,\ldots,e+k-s-1):
   0\le s\le\min(q,k)\right\},
\]
where the trailing new-content list has length \(k-s\), and abbreviate \(\mathcal V_b(e,k)\) for \(q=e\) with \(a_i=i-b\).

By the content expansion~\eqref{ex:contents}, the moment vector \(c\) is a convex combination of strip vectors \(v(\gamma)\) over horizontal \(k\)-strips. Treat the first \(e\) columns (including empty ones) as old: when \(s\) old columns are selected, the new contents are \(e,\ldots,e+k-s-1\). Whenever \(s\le q\) and the selected old contents in increasing order satisfy \(\gamma_i\ge a_i\) (\(0\le i<s\)), we claim that \(c\in\mathcal V(e,k;a)\). Indeed, at the first strict inequality \(\gamma_i>a_i\), every old content lies below \(e\), so we may interpolate the linear factor \(z+\gamma_i\) between \(z+a_i\) and the next new factor \(z+e+k-s\). One resulting term fixes an additional initial lower bound, while the other drops one old selection and preserves all remaining lower bounds after reindexing; induction then places \(c\) inside \(\mathcal V(e,k;a)\).

Duality supplies a second convex hull constraining the same vector \(c\). Define the lower-triangular involution \((T_e)_{ij}=(-1)^j\binom{e-j}{i-j}\) for \(0\le j\le i\le k\) (zero otherwise). The twisted dual \(\det^e\otimes\sigma^*\) of an old type \(\sigma\) has padded row lengths \(e-\sigma_{p+1-i}\) and directional occupation \(eI-N_x^\top\). Because
\[
 \binom{e-N}i=\sum_{j=0}^i(-1)^j\binom{e-j}{i-j}\binom Nj
\]
on unit powers, homogenizing to bidegree \((k,k)\) with powers of \(\|x\|^2\) and polarizing shows that pairing the conjugate old state with the same fresh state gives the moment vector \(T_e c\). Taking the complement twice recovers the original type, so \(T_e^2=I\). When every old type has height at most \(b\le p-1\), no dual column of height \(p\) can be selected, yielding the simultaneous enclosures
\begin{equation}
\label{ex:hull}
 c\in\mathcal V_b(e,k),\qquad T_ec\in\mathcal V_{p-1}(e,k).
\end{equation}
For \(1\le k<e\le p\) and \(\ell_j=(-1)^j\binom kj/\binom ej\), every real multiplier vector \(z\) then produces the linear-programming upper bound
\[
 \ell\cdot c\ \le\
 Q(z):=\max_{v\in\mathcal V_b(e,k)}(\ell-T_e^\top z)\cdot v
               +\max_{v\in\mathcal V_{p-1}(e,k)}z\cdot v ,
\]
which also applies whenever \(\mathcal V_b(e,k)\) and \(\mathcal V_{p-1}(e,k)\) are replaced by tighter enclosing hulls.

Extending this duality to entangled states requires working directly with the exchange operators. Write \(P_c(z)=\sum_{j=0}^k(k)_jc_j(z+j)^{\overline{k-j}}\) for any vector \(c\); when \(k>e\), use only indices \(j\le e\) in \(T_e\) and pad symbols of degree \(k\) by zeros, since exterior occupation cannot exceed \(e\) and all higher moments vanish. On the conjugate old space, the same binomial calculation shows that the exchange \emph{operators} with all old slots transposed have spectral vectors \(T_ev\), where \(v\) ranges over vertex vectors of the actual dual strips. Consequently, their expectations in any positive state (even an entangled one) lie in the cone over the reflected hull, with coefficients summing to one on a unit-trace state. Comparing the coefficient of \(c_i\) on both sides via the finite-difference identity (where both equal \((-1)^i(k)_i(z+e)^{\overline{k-i}}\)) establishes the underlying polynomial reflection
\begin{equation}
\label{ex:reflect}
 P_{T_e c}(z)=(-1)^k P_c(1-k-e-z).
\end{equation}

Tighter hulls arise whenever column heights satisfy known bounds. For a type with decreasing heights \(t_i\) padded to length \(e\), the ordinary content lower bounds are \(i-t_{i+1}\) and the dual lower bounds are \(i-p+\max(1,t_{e-i})\) for \(0\le i<e\) (clamping zero height to one because a full dual column cannot be selected; any guaranteed initial run of full dual columns may also be dropped while retaining the original offsets on the rest). Thus upper height bounds control the ordinary hull \(\mathcal V_1\) and lower height bounds control the dual hull \(\mathcal V_2\). Whenever the ordinary list has at least \(k\) entries, its \(k+1\) vertex vectors form a basis: evaluating \(P_v(z)\) at \(z=-e-j\) (\(0\le j\le k\)) vanishes on indices \(s<k-j\) and leaves a nonzero diagonal. Writing \(\xi(c)\) for the coordinates of \(c\) in that vertex basis, and noting that \(\ell\cdot c=(T_e c)_k/\binom ek\) for \(1\le k<e\), any nonnegative penalty vector \(z\) gives the alternative bound
\[
 Q=\max_{v\in\mathcal V_2}\left(v_k/\binom ek+\sum_i z_i\,\xi_i(T_e v)\right),
\]
because the penalty sum is nonnegative at \(v=T_e c\) (though it may have either sign at individual vertices). Every maximum in this section optimizes a linear functional over a polytope and is therefore attained on the displayed generators.

\subsection{Reversal with a common output}
To bound a high-degree contraction moment \(m_I\) in terms of lower-degree contractions \(m_{I\setminus K}\), we take adjoints of the final \(k\) contractions against the \emph{same} contracted output vector \(w\), then average over \(k\)-subsets \(K\subseteq D\) so that the dual-hull bound \(Q\) applies directly.

\begin{lemma}
\label{ex:revlemma}
On an old vector and a fresh symmetrized product of \(p\) labels take a set \(I\) of \(d\) exterior columns, and \(D\subseteq I\) of size \(e\). Suppose \(Q\ge0\) bounds \(\ell\cdot c\) on the ordinary product inputs with residual old types on \(D\) after contracting \(I\). Then
\begin{equation}
\label{ex:reverse}
 m_I\le \frac{Q R_{d,k}}{\binom ek}\sum_{\substack{K\subseteq D\\ |K|=k}}m_{I\setminus K},\qquad
 R_{d,k}=\min\left\{\binom pk,\binom p{d-k}\right\}\qquad(1\le k<e).
\end{equation}
If the original old height is at most \(h\), the residual height is at most \(h-1\) on every nonzero output.
\end{lemma}
\begin{proof}
Work on a single split with pure tensors, extending the fresh span to a \(p\)-dimensional space \(W\), and resolve the old exterior degrees in \(W\) while treating the complementary factors as spectators. For each fixed contraction set, distinct degree sectors map to orthogonal images. In any sector with \(m_I>0\), let \(w\) denote the unit output vector after contracting all columns of \(I\), written in the conjugate-old convention of Lemma~\ref{ex:mass}.

We first verify the height drop on the residual columns in \(D\). Upon restriction to \(W\), branching keeps every old type inside \(\beta\), and degree projections commute with the action on \(W\). Splitting off the exterior factors outside \(D\), vertical Pieri keeps each type on \(D\) contained in a total old type. Now contract the columns in \(I\setminus D\) first; the remaining contraction on \(D\) pairs against a symmetric \(e\)-tensor, so before evaluating those fresh arguments its conjugate is an equivariant map from the old type to the residual representation tensored with \(\Sym^e W\). By horizontal Pieri, this map removes a horizontal \(e\)-strip from a type of width at most \(e\), forcing every column to lose a box. Hence every type on \(D\) occurring in the conjugate of \(w\) has height at most \(h-1\), even with unused fresh slots kept as spectators.

To establish the first rank bound in~\eqref{ex:reverse}, pick any \(k\)-subset \(K\subseteq D\) and perform the contractions in \(I\setminus K\) first. Expanding the symmetric product of the \(p\) fresh labels shows that the \(k\) remaining fresh slots lie in a common subspace \(V\subseteq\operatorname{Sym}^k W\) (spanned by symmetrized products of \(k\) distinct labels) independent of \(K\), with \(\dim V\le\binom pk\) while the \(p-d\) unused fresh slots remain spectators. Identify outputs in fixed column order with the same unused fresh slots, and let \(C_{K,y}\) denote contraction in the columns of \(K\) against \(y\in\operatorname{Sym}^k W\). Resolving the \(k\) fresh slots in an orthonormal basis \(\mathcal B\) of \(V\) and testing against \(w\) gives
\[
 \sqrt{m_I}\le\sqrt{m_{I\setminus K}}\sqrt{B_K},
 \qquad B_K=\sum_{y\in\mathcal B}\|C_{K,y}^*w\|^2 .
\]

The key step is averaging \(B_K\) over \(K\subseteq D\) with the \emph{same} output \(w\). The adjoint of contracting one column against a unit vector \(x\) is exterior multiplication by \(\bar x\); in an orthonormal wedge basis beginning with \(\bar x\), exterior multiplication acts isometrically on wedges omitting \(\bar x\) and annihilates the rest. On unit powers \(y=x^{\otimes k}\), exterior creation therefore yields
\[
 \binom ek^{-1}\sum_{|K|=k}\|C_{K,y}^*w\|^2
 =\binom ek^{-1}\sum_{|K|=k}
    \left\langle w,\prod_{i\in K}(I-N_{i,\bar x})w\right\rangle
 =\sum_{j=0}^k\ell_j c_j ,
\]
where the old state is the conjugate of \(w\) on the \(e\) residual columns of \(D\). Indeed, each \(j\)-set enters the average with probability \(\binom kj/\binom ej\), and summing products of \(j\) directional projections gives the corresponding binomial occupation. Homogenizing and polarizing extend the identity to every unit \(y\in\mathcal B\) with its own moment vector \(c\), so the mean of \(B_K\) over \(K\subseteq D\) is at most \(\dim(V) Q\). Averaging the square-root bound and applying Cauchy--Schwarz yields the \(\binom pk\) branch of~\eqref{ex:reverse}; summing across orthogonal degree sectors and averaging over splits completes the first bound.

For the second rank bound \(\binom p{d-k}\), keep all \(p-d+k\) remaining fresh slots grouped together after the first \(d-k\) contractions. Their support lies in the span of symmetrized products of \(p-d+k\) distinct indexed labels, which has dimension at most \(\binom p{d-k}\) independent of \(K\). Separating the \(p-d\) unused fresh slots in a common orthonormal basis \((f_i)\), expand a unit basis vector as \(Y=\sum_i y_i\otimes f_i\) and the shared output as \(w=\sum_i w_i\otimes f_i\). In the Hilbert direct sum over \(k\)-sets \(K\subseteq D\) with uniform weights, the triangle inequality and Cauchy--Schwarz give
\[
\left(\mathbb E_K\|\sum_i C_{K,y_i}^*w_i\|^2\right)^{1/2}
 \le\sqrt Q\sum_i\|y_i\|\|w_i\|\le\sqrt Q ,
\]
because the old types of every spectator slice still lie among the allowed residual types. Running the same adjoint argument in this basis proves the second rank bound. Both rank estimates refer back to the original fresh product, and in applications with fixed contractions we include all fixed columns in \(I\).
\end{proof}

\paragraph{An explicit reciprocal bound.}
To compute a clean closed-form value of \(Q\) without solving a linear program at every node, we evaluate \(P_c(z)\) at negative integers beyond \(-e\). For a length-\(k\) residual moment vector \(c\), recall \(P_c(z)=\sum_i(k)_ic_i(z+i)^{\overline{k-i}}\) and the reflection identity~\eqref{ex:reflect}, and set \(L_j=(-1)^kP_c(-e-j)/(e+j)_k\) so that \(L_0=(T_ec)_k/\binom ek=\ell\cdot c\). On an ordinary vertex \(s\) with content bounds \(a_i<e\), we have \(L_j=(j)_{k-s}\prod_{i<s}(e+j-a_i)/(e+j)_k\ge0\) for integer \(j\ge0\), with \(L_0=0\) for \(s<k\) and \(L_j=R_jL_0\) at the top vertex \(s=k\), where
\[
 R_j=\frac{(e)_k}{(e+j)_k}\prod_{i<k}\left(1+\frac j{e-a_i}\right).
\]

On a reflected vertex with dual list \(i-\beta\) (\(\beta\) a positive integer), the reflection~\eqref{ex:reflect} evaluates \(L_j\) to \((-1)^s(\beta+k-1-j)_s/(e+j)_s\). When \(\beta+k-1-e\le0\), we have \(L_0\le1\); when \(\beta+k-1-e=2m\) is positive and even, \(L_m\le1\). When the difference is positive and odd, say \(2m-1\), the two evaluations at \(m-1\) and \(m\) equal \((-1)^sx\) and \((-1)^s/x\) for \(x=(e+m)/(e+m-s)\). Putting weight \((e+m-s_*)/(2(e+m)-s_*)\) on \(L_{m-1}\) (with \(s_*=2\lfloor k/2\rfloor\)) and the complementary weight on \(L_m\) yields a convex combination that is at most one at even \(s\) (by convexity between the extreme even indices) and negative at odd \(s\). Comparing the ordinary lower bound \(R_j L_0\) against the reflected upper bound \(1\) gives \(Q\) directly as the reciprocal of the corresponding combination of the \(R_j\).

\subsection{Signed moment inequalities}
For moderate and large widths we frequently need a direct linear comparison between \(S\), the averaged lower bound \(M\), and a small number of high-degree moments \(b_j\):
\begin{equation}
\label{ex:signed}
 S\le dM+\sum_{j=1}^p a_j\Omega_j b_j,\qquad
 \Omega_j=\frac{(2p-2)_j}{(3p-j-1)_j},\qquad d\ge1,\quad a_j\ge0 .
\end{equation}
Writing \(f^0\) for the coefficient vector of the right side minus the left in the \(b_j\) basis, our goal is to certify \(f^0\cdot b\ge0\) by adding linear functionals \(g\cdot b\le0\) that are nonpositive on all realizable moment vectors. At widths \(15\) and \(16\), the same certification yields \(d=1\) with every \(a_j=0\), closing those widths completely.

To generate these nonpositive functionals, resolve the old space on \(W\) into irreducible copies while keeping the entire fresh product intact. By polarizing the binomial occupation formula, the total exchange operators act identically across multiplicities and vanish between distinct copies, so we may work on a single irreducible copy of type \(\alpha\) realized in its own exterior columns. Write \(t_i=\alpha'_i\) padded to length \(p\), and assume decreasing integer bounds \(\ell_i\le\max(1,t_i)\le U_i\) (where the original width \(L\) may be less than \(p\), and restriction enforces \(t_1\le h\)).

\paragraph{Signed coordinates.}
After \(j\) initial contractions, set \(r=p-j\) and \(R_*=\binom pj\). Each fixed \(j\)-set \(I\) produces a contracted vector \(v_I\) of squared norm \(m_I\) carrying the untouched and residual old factors alongside the unused fresh slots, whose fresh support has dimension at most \(R_*\) by the indexed-label expansion. Because translating the product of nested wedges keeps every sublist nested and those translates span the entire old copy, the untouched columns lie in the irreducible copy generated by the nested wedges for their height sublist (and likewise for contractions in complementary factors and slices of the fresh side). The \(i\)-th remaining column height is therefore bounded above by \(U_i\) and its clamped height below by \(\ell_{j+i}\); that step is where the actual exterior realization after each restriction is used.

Let \(V\) be the ordinary vertex matrix whose rows have symbols
\[
P_{V_s}(z)=\prod_{i=1}^s(z+i-1-U_i)(z+r)^{\overline{r-s}} .
\]
For any Hermitian operator \(H\) on the ordinary old and symmetric fresh factors, taking traces against joint spectral projections assigns signed weights of total absolute value at most \(\operatorname{tr}|H|\), and content interpolation places each eigenvalue vector in the convex hull of the rows of \(V\); hence its exchange-expectation vector \(c(H)\) satisfies \(\|V^{-\mathsf T}c(H)\|_1\le\operatorname{tr}|H|\), with all coordinates of \(V^{-\mathsf T}c(H)\) nonnegative when \(H\succeq0\). Letting \(\Gamma\) denote transposition on the entire old side (including spectators), we have
\[
c_i=\sum_{|I|=j} c_i((|v_I\rangle\langle v_I|)^\Gamma)
 =\binom{i+j}{j} b_{i+j},
\]
because transposing the swaps converts each continuation into a squared contraction and each \((i+j)\)-set arises from \(\binom{i+j}{j}\) initial \(j\)-sets (with no fresh factorial). For a vector \(v_I\) with Schmidt coefficients \(s_a\), the partial transpose has trace norm \((\sum_a s_a)^2\le R_*\|v_I\|^2\), so summing over \(I\) gives \(\|V^{-\mathsf T}c\|_1\le R_* b_j\). Every multiplier vector \(u\) with \(\|u\|_\infty\le1\) therefore supplies a nonpositive row \(u^\top V^{-\mathsf T}c/R_*-b_j\le0\). At \(j=0\) the input remains a product state, so every ordinary coordinate of \(V^{-\mathsf T}b\) is individually nonnegative and its negative can be added directly (these signs apply to the product before any strip projection).

\paragraph{A positive auxiliary operator.}
When \(0<j<p\), we sharpen the trace-norm bound by replacing \((|v\rangle\langle v|)^\Gamma\) with a positive auxiliary operator whose partial transpose dominates both \(\pm(|v\rangle\langle v|)^\Gamma\). For an output \(v\) with Schmidt decomposition \(v=\sum_a s_a e_a\otimes f_a\) (the singular value decomposition of its coefficient matrix, with \(s_a>0\) and orthonormal factors), define
\[
 X=|v\rangle\langle v|,\qquad
 D=\sum_{a,b}s_as_b|e_a\otimes f_b\rangle\langle e_a\otimes f_b|,\qquad
 G=\frac{D-X/R_*}{R_*-1/R_*},
\]
where \(R_*>1\). Cauchy--Schwarz on the diagonal Schmidt span gives \(X\preceq R_*D\), and \(\operatorname{tr}D=(\sum s_a)^2\le R_*\|v\|^2\) gives \(\operatorname{tr}G\le\operatorname{tr}X\). Because \(X^\Gamma\) exchanges \(\bar e_a\otimes f_b\) with \(\bar e_b\otimes f_a\) at weight \(s_a s_b\), we obtain both the trace-norm formula above and \(D^\Gamma=|X^\Gamma|\). On the \(\lambda\)-eigenspace of \(X^\Gamma\), the operator \(G^\Gamma\) therefore has eigenvalue \(\lambda/(R_*+1)\) when \(\lambda\ge0\) and \(-\lambda/(R_*-1)\) when \(\lambda<0\), yielding \(G^\Gamma\succeq X^\Gamma/(R_*+1)\) and \(G^\Gamma\succeq-X^\Gamma/(R_*-1)\).

Summing the ordinary exchange expectations of \(G^\Gamma\) over all \(j\)-sets \(I\) produces a vector \(d'\) whose ordinary coordinates \(V^{-\mathsf T}d'\) dominate both \(V^{-\mathsf T}c/(R_*+1)\) and \(-V^{-\mathsf T}c/(R_*-1)\) entrywise. At the same time, \(G\) is positive semidefinite on the conjugate-old space, so the reflected operator spectrum confines \(d'\) to the cone generated by the reflected vertices \(B'_s\) with symbols
\[
(z+s)^{\overline{r-s}}\prod_{i=1}^s(z+2r+p-i-\ell_{p+1-i}),
\]
where the ambient dimension remains \(p\) while degree and width equal \(r\), and total conic mass satisfies \(d'_0\le b_j\). Every pair of nonnegative vectors \(a^+,a^-\) therefore yields a further nonpositive functional:
\[
\left(\frac{a^+}{R_*+1}-\frac{a^-}{R_*-1}\right)^\top V^{-\mathsf T}c-Kb_j\le0,\qquad
K=\max\{0,\max_s(a^++a^-)^\top V^{-\mathsf T}B'_s\},
\]
because the two coordinate bounds dominate the first term by \((a^++a^-)^\top V^{-\mathsf T}d'\), which the cone bound caps at \(Kb_j\).

\paragraph{Reversal and the test at a leaf.}
Full contraction supplies one final family of nonpositive rows. Because a nonzero full contraction removes a box from every column, the residual upper bounds drop to \(U_i-1\). We apply the explicit reciprocal bound above with \(e=p\), ordinary bounds \(i+1-U_{i+1}\), and dual offset \(\max(1,p-1-\#\{i:U_i=1\})\), since each unit upper bound forces an empty residual column and eliminates the corresponding full dual column (adjoining extra selections only enlarges the hull). In~\eqref{ex:reverse}, the rank factor cancels the averaging denominator, leaving \(b_p/Q-b_{p-k}\le0\) (automatic when \(b_p=0\)).

Let \(g\) be any nonnegative linear combination of the nonpositive rows just constructed, and let \(B_s\) denote the reflected vertices at the lower list \(\ell\), whose symbols follow from~\eqref{ex:reflect}:
\[
 P_{B_s}(z)=(z+s)^{\overline{p-s}}\prod_{i=1}^s(z+3p-i-\ell_{p+1-i}),\qquad 0\le s\le p .
\]
Because the actual moment vector \(b\) lies in the cone generated by the \(B_s\), verifying \((f^0+g)\cdot B_s\ge0\) for every \(0\le s\le p\) certifies \(f^0\cdot b\ge0\).

\subsection{A paired comparison by shortening one column}
The signed coordinate rows above are sensitive to the first column upper bound \(U_1\). When \(U_1>U_2\), we can apply the nonpositive rows \(g\) to a shortened moment vector \(b^\flat\) whose first upper bound is lowered to \(H=U_2\), while still evaluating the target margin \(f^0\) on the original vector \(b\).

Throughout this subsection, let \(H\) denote the shortening height; at a paired leaf we take \(H=U_2\) with \(\ell_1=\ell_2\). If \(a=t_1>H\), let \(\alpha^\flat\) be the diagram obtained by shortening the first column to height \(H\). Vertical Pieri embeds \(\mathbb S_\alpha W\) isometrically into \(\mathbb S_{\alpha^\flat}W\otimes\bigwedge^{a-H}W\); keeping the omitted \((a-H)\)-wedge as an old spectator defines the shortened moment vector \(b^\flat\) (when \(a\le H\), set \(b^\flat=b\)). The shortened upper list is \((H,U_2,\ldots,U_p)\), and the original lower list remains valid. Because resolving the occupied direction on both old factors preserves total exchanges whenever both factors are counted, the pullbacks of the original and shortened operators on the conjugate-old product commute with the same diagonal unitary action. After twisting by \(\det^p\), horizontal Pieri is multiplicity-free, so both operator families act as scalars on the exact same strip subspaces (even without being projections).

To compare those two scalars explicitly on a unit vector of one strip, let \(I\) be the set of selected original indices and put \(s=|I|\). The dual contents are \(t_i-i\) for \(i\in I\) and \(p,\ldots,2p-s-1\) for the new positions (a zero original column gives a full dual column and cannot be selected), giving the reflected symbol
\[
P_b(z)=(z+s)^{\overline{p-s}}\prod_{i\in I}(z+x_i),\qquad x_i=2p+i-1-t_i .
\]
To isolate the contribution of the omitted wedge, distinguish one of its slots via the isometric inclusion. Because the skew diagram \(\alpha/\alpha^\flat\) is a single column, removing one box forces the intermediate prefix \(\rho\) with column heights \((a-1,t_2,\ldots,t_p)\). Take the ordinary slot contraction (without the wedge's square-root multiplicity) against one specified fresh slot. By one-box Pieri, its squared contraction is a scalar \(C\) times the projection onto the conjugate of \(\rho\), and taking the partial trace over the fresh slot gives the identity on the old space by isometry and the unnormalized pairing. Computing Schur dimensions in column coordinates via the hook and content formulas (namely \(\dim\mathbb S_\alpha W=\prod_i(p+i-1)_{t_i}\prod_{i<j}(t_i-t_j+j-i)/\prod_i(t_i+p-i)!\)) gives
\[
C=\frac{\dim\mathbb S_\alpha W}{\dim\mathbb S_\rho W}
 =\frac{p+1-a}{a+p-1}\prod_{i=2}^p\frac{D_i}{D_i-1},\qquad D_i=a-t_i+i-1,
\]
where every \(D_i\ge2\) whenever shortening occurs.

We next compute the probability \(\pi\) that the symmetric path line begins at the removed box. On any horizontal \(p\)-strip, the adjacent-ratio formula from the path basis implies that the squared coordinates of the symmetric line in Young's orthogonal basis are proportional to \(\prod_{i<j}(1+1/(c_j-c_i))\) in path order (invalid orders reverse a consecutive pair in a row and vanish, since no two boxes share a column). Comparing the \(1/z\) coefficient at infinity of \(\prod_b(z-b-1)/(z-b)\) with its partial-fraction expansion shows that summing over choices of the first box gives \(p\), so induction normalizes the total to \(p!\) and yields probability \(p^{-1}\prod_{b\ne c}(1-1/(c-b))\) for starting at a box of content \(c\). The distinguished contraction therefore vanishes unless \(1\in I\), in which case \(c=a-1\) and telescoping over the new contents gives
\[
\pi=\frac1p\prod_{i\in I\setminus\{1\}}\frac{D_i-1}{D_i}\cdot\frac{2p+1-s-a}{p+1-a}.
\]
After contraction, equivariance preserves the total twisted child on old type \(\rho\) (with the same twist) at fresh degree \(p-1\), removing precisely that box from the strip. Because the residual moments count all remaining old slots (including the rest of the omitted wedge), they depend only on this type and strip, giving symbol \(P_{b'}(z+1)=(z+s)^{\overline{p-s}}\prod_{i\in I\setminus\{1\}}(z+x_i)\).

At most one slot from the omitted wedge can enter the difference \(b_j-b_j^\flat\), since two antisymmetric slots vanish against fresh symmetry. Each of the \(a-H\) omitted slots has the same squared norm and can pair with the first fresh slot, while the remaining old slots are summed as unordered subsets with any fixed bijection to the remaining fresh slots. For \(1\in I\) and \(j\ge1\), we therefore obtain (with no extra factor of \(j\))
\[
b_j-b_j^\flat=(a-H)C\pi\, b'_{j-1}=\frac{\theta d_s}{p}b'_{j-1},
\quad d_s=2p+1-a-s,\qquad
\theta=\frac{a-H}{a+p-1}\prod_{i\notin I}\frac{D_i}{D_i-1}.
\]
Because the factor \(p\) cancels in \((p)_j=p(p-1)_{j-1}\), shortening merely shifts the first root \(x_1\) to \(x_1-\theta d_s\). Bounding \(D_i\ge a-H+i-1\) and placing omissions at \(2,\ldots,p-s+1\) yields \(0\le\theta d_s\le\Delta_s=d_s(a-H+p-s)/(a+p-1)<d_s\) (covering both the complete strip and a single-slot omitted wedge).

\paragraph{Interpolation with the same coefficients.}
To certify \(f^0\cdot b+g\cdot b^\flat\ge0\) across all strips simultaneously, we interpolate both \(b\) and \(b^\flat\) using identical weights. Let \(B_s\) denote the reflected vertices at the lower list \(\ell\), with factors \(z+3p-i-\ell_{p+1-i}\) (\(1\le i\le s\)). Keeping the first factor free when selected, sort the remaining \(s-1\) factors in decreasing order of their offsets (each lies strictly above \(s-1\) and at most its upper bound). Interpolating the first strict offset between its upper bound and \(s-1\) with identical weights on both symbols absorbs a factor into the rising tail in the second branch, which lowers \(s\), weakly increases \(\Delta_s\), and preserves all remaining offset bounds after reindexing. Induction reduces to the largest \(s-1\) allowed offsets together with the free first factor and its displacement.

Because the joint functional is affine in the displacement \(\theta d_s\in[0,\Delta_s]\), it suffices to test the two endpoints. Ordinary reflected interpolation covers zero displacement. At the maximal displacement \(\Delta_s\), put \(G_s=3p-2s+1-\ell_{p-s+1}\); replacing \(z+s-1\) in \(B_{s-1}\) by \(z+2p-a\) or its displaced counterpart produces the pair
\[
 b=B_{s-1}+\frac{d_s}{G_s}(B_s-B_{s-1}),\qquad
 b^\flat=B_{s-1}+\frac{d_s-\Delta_s}{G_s}(B_s-B_{s-1}),
\]
with all interpolation weights in \([0,1]\) because \(a\ge\ell_1\ge\ell_{p-s+1}\). Setting \(v_s=(f^0+g)\cdot B_s\) and \(w_s=g\cdot B_s\), the endpoint condition reduces to verifying \(v_s\ge0\) and
\[
(a+p-1)\left[G_s v_{s-1}+d_s(v_s-v_{s-1})\right]
\ge d_s(a-H+p-s)(w_s-w_{s-1})
\]
for every admissible \(a>H\) and \(1\le s\le p\). These tests certify \(f^0\cdot b+g\cdot b^\flat\ge0\) on every strip; summing with the nonnegative spectral weights of the original product and only then invoking \(g\cdot b^\flat\le0\) (valid because the omitted wedge is an old spectator and the original fresh product stays intact) yields \(f^0\cdot b\ge0\).

\subsection{Finite verification of the signed inequalities}
The exact checkers implement the leaf tests above over binary partition trees of integer height bounds. At a branching node \((i,t)\) (in zero-based indexing), one child lowers the upper bound to at most \(t\) across the suffix starting at \(i\), while the other raises the lower bound to at least \(t+1\) across the prefix ending at \(i\), partitioning all decreasing height lists at the parent. At the root, every clamped height lies in \([1,p-1]\), or in \([1,H-1]\) when a total height cap \(H\) is enforced; the fresh degree and ambient dimension always remain \(p\). At a paired leaf, the endpoint test includes \(a=U_1\) whenever \(U_1>U_2\), and the nonpositive rows use the shortened upper list; every direct charge \(a_j\Omega_j b_j\) sits inside \(f^0\), so no part of it is evaluated on \(b^\flat\).

For exact rational replay, the checkers use the following arithmetic conventions. In each signed solve, the fresh degree \(r\) equals the length of the upper list used (including \(j=0\)). Evaluating \((-1)^rP_{V_s}(-r-k)\) yields
\[
 (k)_{r-s}\prod_{i=0}^{s-1}(r+k-i+U_{i+1}),
\]
used solely for the square system with \(r\) upper bounds. Setting \(k=r-i\) makes the matrix in \((s,i)\) triangular with positive diagonal, while the evaluation functional on moment index \(a\) is \((-1)^a(r)_a(2r-i-a)_{r-a}\), allowing exact computation of \(u^\top V^{-\mathsf T}c\) by forward substitution over common denominators.

In the reflected computation, we cancel the rising tail, set \(x=z+s-1\), and multiply by the remaining linear factors via \((x)_i(x+c)=(x)_{i+1}+(c+i)(x)_i\). The coefficient of \((x)_{s-i}\) equals \((r)_i b_i\), so multiplying by \((r-i)!\) recovers \(r!b_i\); dividing by \(r!\) then produces the auxiliary maximum. The second signed solve uses \((R_*-1)a^+-(R_*+1)a^-\) with denominator \(R_*^2-1\), and the binomial factor \(\binom{i+j}j\) converts continued moments back to initial moments.

The witnesses in the \code{Proof} directory follow three naming and scaling conventions:
\begin{itemize}
\item
\code{signed_residual.py} scales nonnegative multipliers in units of \(10^{-8}\). It certifies width \(15\) via the paired comparison without reversal and width \(16\) via the unshortened comparison, giving \(S\le M\) in both cases without extra height restrictions.
\item
\code{ratio.py} and \code{bridge.py} use units of \(10^{-13}\) for unshortened rows, while \code{gray_check.py} uses \(10^{-17}\) for paired rows. Unrestricted factors appear in the \code{g} or \code{ratios/p} files. In \code{bridge.json.gz} and \code{bridge_*.json.gz}, the first charge applies at the indicated \(k\) and the second applies to all larger even indices through \(p\). The \code{gb} files charge only the largest even index, whereas the \code{gc} files charge it at rate one and the preceding even index at the recorded rate (all factor and charge parameters in file names are in thousandths).
\item
\code{profile_check.py}, \code{final_extra.py}, and \code{win_check.py} enforce a total height cap for the \code{ht}, \code{last}, and \code{win} families. In particular, the final four choices of \((p,H,d,a_p)\) with all other charges zero are
\[
 (19,12,31/20,0),\quad (19,13,42/25,0),\quad
 (20,14,37/25,10),\quad (21,14,241/100,0).
\]
At width \(20\), the uncharged factor \(7/4\) through height \(15\) also uses \code{last_20_15_1750_0}.
\end{itemize}

Multiplying each single-input inequality by its squared norm, summing across old copies, and averaging over splits establishes the signed comparison~\eqref{ex:signed} for every listed root. Note that whenever a later comparison charges \(b_j\), the entire moment \(b_j\) must be bounded even if level \(j\) is favorable; in particular, the diagonal lower bound \(B_{jj}u_j\le b_j\) cannot be used to bound \(b_j\) from above.

\section{The comparison through order 210}
\label{sec:small}
We now combine the convex-hull, contraction-reversal, and signed-moment methods of Section~\ref{sec:signed} to rule out every counterexample of order at most \(210\). Together with the shape constraints of Proposition~\ref{ex:shape}, this elimination pushes any putative failure to \(n\ge211\) and \(p\ge17\), where the tagging and Gaussian exposure machinery of the later sections takes over.

\begin{proposition}
\label{ex:small}
At every order \(n\le210\) one has \(d_\lambda(A)\le P\).
\end{proposition}

To prove Proposition~\ref{ex:small}, we assume a maximizing violator of minimum height and establish \(R-S\ge0\) across successive order bands. Every finite test below is an exact rational inequality on coefficients or on cone generators; to make the calculation reproducible, we record the ranges, normalizations, and inequalities verified with the supplied witnesses. Throughout this section, file names refer to \code{Verification/Paper_I}, with the first two checks in \code{Manuscript/checks} and the remaining order checks in \code{Extension}.

\subsection{Orders through 139}
At orders up to \(N_0=139\), an initial product screen already eliminates almost every candidate shape, leaving just \(20\) pairs \((p,h)\) (all with \(p=L\)) that yield to orbit-averaged reversal rows and a dedicated analysis of the width-\(11\) square.

\paragraph{Joint row and column test.}
Fix \(N_0=139\), and write \(H\) for the total height and \(h=H-1\). By Proposition~\ref{ex:bottom}, a maximizing shape of minimum height has every row of length at least \(H\), so \(H\le L\le p\), \(p+L+H(H-2)\le N_0\) when \(H\ge2\), and the first \(H\) tail heights equal \(h\). For each positive even \(k\le L\), we test \(E_k\le Z_k^{\rm prod}\) using these \(H\) initial heights and, when \(k>H\), balancing the remaining \(k-H\) tested heights at total
\[
 \min\{(k-H)h,\,N_0-p-Hh-(L-k)\}
\]
in decreasing order with entries differing by at most one. Because increasing heights lowers \(Z_k^{\rm prod}\), and at fixed total the actual decreasing list majorizes the balanced list (preserved under adding decreasing offsets), convexity of \(\log(1+W_k/x)\) makes this balanced value a valid lower bound on \(Z_k^{\rm prod}\). The integer product test passes at \(274\,347\) entries and leaves only \(20\) levels, all with \(p=L\), at the pairs \((p,h)\) given by
\begin{gather*}
 (8,6\text{--}7),\quad (9,8),\quad(10,6\text{--}9),\quad
 (11,9\text{--}10),\\
(12,7\text{--}10),\quad(13,9\text{--}10),\quad(14,7\text{--}10),\quad(16,8).
\end{gather*}

For these surviving pairs we test all masses \(u_U\) jointly. Number the columns by decreasing height \(c_i=\beta'_i\), reversing the scan order in \(Z_U\): for \(s=|U|\), scan \(i=p,\ldots,1\) with denominators \(d_i=c_i+p-i\), assigning factor \(1+a/d_i\) to an omission after \(a\) selections and factor \((W_s-a)/d_i\) to a selection (allowed only for \(i\in U\)), then sum all path weights. Raising any \(c_i\) weakly decreases every path weight.

Outside the square \((11,10)\), we bound the true column heights from above by
\[
 c_i^*=h\quad(i\le H),\qquad
 c_{H+j}^*=\min\{h,\,1+\lfloor(N_0-p-Hh-(p-H))/j\rfloor\},
\]
since the excess above one in the last \(p-H\) columns bounds \(j(c_{H+j}-1)\). Because the first \(g=H\) columns have genuinely equal heights, permutations of those \(g\) columns fix the highest-weight flag vector and its unitary span, keeping \(m_J\) and (by inversion) \(u_U\) constant on each orbit; we therefore average \(Z_U\) at the upper heights \(c^*\) over each orbit. For \((11,9)\) we take \(c_{11}^*=8\) unless all heights equal nine, in which case we take \(g=11\). For \((13,10)\) the last two heights \(x\ge y\) satisfy \(x+y\le16\), so for \(x=10\), \(x=9\), and \(x\le8\) we take, respectively,
\[
 (c_{12}^*,c_{13}^*,g)=(10,6,12),\ (9,7,11),\ (8,8,11).
\]

To certify nonnegativity on each orbit, set \(d=2\lfloor p/2\rfloor\). For subsets \([g]\subseteq D\subseteq I\subseteq[p]\) with \(|I|=d\) and \(|D|=e\), put \(F=I\setminus D\) and \(\omega_{j,s}=\binom{W_s}j/\binom pj\). By Lemma~\ref{ex:mass}, the coefficients of \(u_U\) in \(m_I\) and \(\sum_K m_{I\setminus K}\) are constant on each orbit and equal
\[
 M_U=\mathbf1_{I\subseteq U}\,\omega_{d,s},\qquad
 R_U=\mathbf1_{F\subseteq U}\binom{|D\cap U|}{e-k}\omega_{d-k,s}.
\]
Evaluating \(Q\) from the two-maxima bound with residual height cap \(h-1\), and writing \(\overline Z_U\) for the orbit average at the upper heights, we verify
\begin{equation}
\label{ex:test}
 \overline Z_U-(-1)^sE_s\ \ge\
 \sum_{\nu} a_\nu\left(
 Q(z_\nu)\frac{\binom pk}{\binom ek}R_U-M_U\right),
 \qquad a_\nu\ge0 ,
\end{equation}
where each row \(\nu\) selects its own \(I,D,k,z_\nu\). Multiplying~\eqref{ex:test} by \(u_U\) and summing yields a nonnegative right side by the reversal bound~\eqref{ex:reverse} with rank factor \(\binom pk\) (keeping \(F\) fixed avoids charging lower moments on unrelated columns), proving \(d_+\ge d_\lambda(A)\).

\paragraph{The width-eleven square.}
The remaining pair \((p,h)=(11,10)\) has all tail heights equal to ten. Using the exact orbit averages \(z_s=\overline Z_U\) at each size \(s\), solve the triangular system \(\sum_{j=0}^s B_{js}y_j=z_s\) of Lemma~\ref{ex:mass}; by the alternating expansion from~\eqref{ex:contents}, it suffices to prove \(f\cdot b\ge0\) for \(f_j=y_j-(-1)^j\). Because the operator on unit powers for \(b_j\) is \(\binom{N_x}j\), we may restrict to each old type \(\sigma\) on \(W\), resolve multiplicities while keeping the original fresh product, and realize \(\sigma\) in its own exterior columns padded to width \(p\) (with height at most \(p-1\) by restriction from \(\beta\)), since only the totals \(b_j\) appear.

The reflected vector \(T_p b\) is a nonnegative combination of spectral columns for the dual type of heights \(p-\sigma'_{p-i}\) (\(0\le i<p\)). Whenever \(\sigma_1<p\), the first dual column is full, so the enclosure~\eqref{ex:hull} and its interpolation proof place \(T_p b\) in \(\mathcal V(p,p;a)\) with \(a_i=i+2-p\) and \(q=p-1\), on whose vertices \((T_p^\top f)\cdot v\ge0\) passes directly.

Suppose now that \(\sigma_1=p\). Set \(u_i=\sigma'_i-1\), \(r=\#\{i:u_i>0\}\), and \(t=\sum u_i\), so \(0\le r\le p\) and \(r\le t\le(p-2)r\). Reserving at most \(p-2\) for each earlier entry bounds \(u_{p-i}\) from below, so the hull \(\mathcal V(p,p;a)\) with
\[
 a_i=i-p+1+
 \begin{cases}
 0,&i<p-r,\\
 \max\{1,\lceil(t-(p-1-i)(p-2))/(i+1-p+r)\rceil\},&i\ge p-r
 \end{cases}
\]
encloses all required dual columns for \(0\le i<p\).

Before testing on the vertices of \(\mathcal V(p,p;a)\), we adjoin two families of valid linear rows \(Rb\ge0\). The first family bounds \(b_{p-1}\) by \(b_1\):
\[
 p b_1\ge J_{p-2}(t)b_{p-1},\qquad
 p(1+t/(p-2))b_1\ge b_{p-1}\quad(r=1),
\]
where writing \(t=ja+b'\) (\(0\le b'<j\)) defines
\[
 J_j(t)^{-1}=\binom{j+a}j\frac{j+a+1}{j+a+1-b'}.
\]
To verify the operator norm behind these bounds, contract \(j\) columns of total degree at most \(j+t\) against a unit symmetric \(j\)-tensor. By unitary invariance of the mean projector onto a symmetric power of a unit vector, summing \(C_y^*C_y\) over an orthonormal basis of \(\operatorname{Sym}^j W\) equals \(\binom{p+j-1}j\) times the uniform average over unit directions of the product of the \(j\) occupancy projections. That product projects onto total occupation \(j\); it vanishes on any type \(\alpha\) of width below \(j\), while at width \(j\) the occupation space has dimension \(D_{p-1}((\alpha_2,\ldots))\) by branching (since a horizontal \(j\)-strip removes one box per column). Hook-content cancellation therefore gives the basis-sum scalar
\[
 \binom{p+j-1}j\frac{D_{p-1}((\alpha_2,\ldots))}{D_p(\alpha)}
 =\frac{\prod_{i=1}^j(\alpha'_i+j-i)}{j!}
 \le J_j(t)^{-1},
\]
where the inequality raises the total to \(j+t\), balances the decreasing heights to \(b'\) entries \(a+2\) and \(j-b'\) entries \(a+1\), and applies majorization with the offsets and concavity of the logarithm.

To deduce both \(b_1\)-rows for a \((p-1)\)-set of columns, contract one of those columns first. That first contraction leaves Schmidt rank at most \(p\), and on each Schmidt term we apply the \(j=p-2\) norm bound to the remaining \(p-2\) columns (of excess degree at most \(t\)) while tracing out the unused fresh slot. When \(r=1\), exterior Pieri forces the sole width-\((p-2)\) type on the remaining columns to have heights \((1+t,1,\dots,1)\) if the tall column survives and all ones otherwise, lowering the product to at most \(1+t/(p-2)\). Applying Cauchy--Schwarz across the Schmidt terms and summing over first columns and \((p-1)\)-sets (each \((p-1)\)-set has \(p-1\) first choices, and each singleton lies in \(p-1\) sets) yields both inequalities.

For the second family of rows, refine the reversal bound~\eqref{ex:reverse} with rank factor \(\binom pk\) at \(D=I\) and \(e=d=p-1\). On the \(d\) residual columns, the output \(w\) has total degree at most \(t\) and at most \(q=\min(r,d)\) positive degrees, so its old types have width at most \(q\) (by exterior realization) and size at most \(t\). Splitting off the spectator exterior factor keeps each type \(\alpha\) on the \(d\) chosen columns inside \(\sigma\) by vertical Pieri; contracting against a symmetric \(d\)-tensor then removes a horizontal \(d\)-strip (by equivariance and duality), forcing every column to lose one box and capping the residual height at \(p-2\).

To compute the corresponding factor \(Q_{r,t}(z)\), replace the simplex for \(c\) by the hull built across widths \(j=0,\ldots,q\) using initial contents
\[
 i-\min\{p-2,1+\lfloor(t-j)/(i+1)\rfloor\},\qquad 0\le i<j,
\]
(obtained by reserving one box per column) followed by new contents starting at \(j\), with initial lengths up to \(\min(j,k)\). For \(T_dc\), the first \(d-q\) columns are full, so we take initial contents \(d-q+i-p+1\) (\(0\le i<q\)), new contents starting at \(d\), and lengths up to \(\min(q,k)\), applying the same interpolation as in~\eqref{ex:hull}. Summing~\eqref{ex:reverse} with rank factor \(\binom pk\) over all \(d\)-sets (each \((p-1-k)\)-set appears \(k+1\) times) gives
\[
 b_{p-1}\le\frac{(k+1)p}{p-k}Q_{r,t}(z)b_{p-1-k},
 \qquad 1\le k<p-1.
\]

The checker \code{reverse139.py} verifies \((T_p^\top(f-R^\top\alpha))\cdot v\ge0\) with \(\alpha\ge0\) on every enclosing column for all \(540\) pairs \((r,t)\) separately, certifying \(f\cdot b\ge0\) by binomial inversion and \(Rb\ge0\) (at initial length zero, \(v_j=\binom pj\) makes \(T_pv\) supported at zero and gives equality). In \code{reverse139.json}, each row for~\eqref{ex:test} stores the masks of \([p]\setminus I\) and \(D\setminus[g]\) in the last \(p-g\) columns, followed by \(k\), the multiplier, and \(z\); in the square test, codes \(0,-1\) mark the two first-contraction rows and positive \(k\) marks a reversal row, with multipliers and entries of \(z\) in units of \(10^{-11}\). Covering all \(3128\) nonempty orbits outside the square (with equality at the empty orbit) and all \(540\) pairs inside it proves Proposition~\ref{ex:small} through order \(139\).

\subsection{Marked columns and grouped moments}
Beyond order \(139\), diagrams often have a large block of equal-height columns alongside a few shorter columns. To keep the state space small while preserving exact information on those shorter columns, we mark a few columns individually and aggregate the remaining \(g\) columns into grouped moments.

For each subset \(A\) of marked positions, define the grouped moment \(B_j^{(A)}=\sum_{J\subseteq[g],\,|J|=j}m_{J\cup A}\), and let \(u_{t,M}\) be the total mass over supports containing \(t\) grouped positions and exact marked set \(M\). By Lemma~\ref{ex:mass},
\[
 B^{(A)}_j=\sum_{M\supseteq A,\,t\ge j}\binom tj\omega_{j+|A|,t+|M|}u_{t,M},
\]
a triangular relation with positive diagonal. When the \(g\) final positions are genuinely equal columns of the original diagram with denominators starting at \(c\), the averaged coefficient of \(B_j^{(A)}\) in the margin is
\[
 w_A(p)_{j+|A|}\frac{(c+g)^{\overline{|A|}}}{c^{\overline{j+|A|}}}-(-1)^{j+|A|},
\]
where \(w_A\) denotes the marked scan with selection numerator one. Indeed, factoring out all omissions on the final block and counting \(j\) selections (with \(a=|A|\)) yields, by induction on the block length, the mean remaining weight \((c+a)^{\overline g}/[c^{\overline g}(c+a)^{\overline j}]\), which equals the displayed rising-factorial quotient.

To apply old-type restrictions to these grouped moments, restrict to the \(p\)-dimensional fresh space (enlarging it if needed) and resolve \emph{only} the grouped tensor factors under its unitary action into types and multiplicity copies \emph{before} contracting any mark. On residual fresh powers, the grouped moment sums have binomial occupation symbols after old transposition; polarization therefore guarantees that projecting onto those copies preserves every summed functional, even with entanglement after fixed contractions. Re-realizing each grouped copy in its own exterior columns (padding by empty columns as needed), residual inversion yields nonnegative masses that sum back to the original aggregated masses via the triangular relation above, without requiring permutation invariance across unequal factors or individual supports.

Height bounds transfer cleanly under this grouped resolution. Projection onto the grouped factors commutes with the total old diagonal action, so its image has height at most the initial tail height \(h=H-1\); removing one exterior factor takes subdiagrams by vertical Pieri and interlaces adjacent column heights. Selecting \(n_0\) of the \(g\) grouped factors from a type with height bounds \(\ell,U\) and adjoining \(r\) active marks therefore allows the active lists
\[
 (\ell_{g-n_0+1},\dots,\ell_g,1^r),\qquad (h^r,U_1,\dots,U_{n_0})
\]
whenever full contraction is nonzero (a lower bound of one for a padded zero follows from the required full width). Symmetric full contraction removes one cell per column by horizontal Pieri, giving ordinary lower contents \(i+1-V_{i+1}\) (where \(V_i\) are the active upper bounds, so residual upper bounds are \(V_i-1\)) and twisted lower contents from the reversed residual heights floored at one. After fixing marks, the outer hull for a grouped type \(\alpha\) has parameters \(g,p-|A|\) and contents \(i-p+\max(1,\alpha'_{g-i})\), with ambient dimension remaining \(p\).

Combining grouped factors with a specified mark set \(S\) and a fixed subset \(F\subseteq S\) yields our grouped reversal rows. Choose \(n_0\) grouped factors uniformly, set \(d=n_0+|S|\) and \(e=d-|F|\), and apply contraction reversal on the \(e\) active factors with residual adjoint bound \(Q\); because each survivor set determines the reversed subset inside the chosen positions with inclusion probability \(\binom{n_0}{j}/\binom gj\), we obtain the nonnegative \emph{reversal row}
\[
 \frac{Q R_{d,k}}{\binom ek}
 \sum_{F\subseteq A\subseteq S}\frac{\binom{n_0}{j}}{\binom gj}B^{(A)}_j
 -\frac{B^{(S)}_{n_0}}{\binom g{n_0}}\ge0,\qquad j=d-k-|A|,
\]
omitting invalid indices \(j\). With a single mark \(*\) (writing singleton sets without braces in superscripts below), residual positivity from Lemma~\ref{ex:mass} applied after \(j\) grouped contractions (with one active old column, \(p-j\) fresh slots, denominator \(2p-j-1\), and all other factors as spectators so entanglement is allowed) also supplies the \emph{linking row}
\[
 \frac{2p-j-1}{p-j}B_j^{(\varnothing)}-B_j^{(*)}\ge0\qquad (j<p).
\]

\subsection{Orders 140 through 168}
We now advance the verification through order \(168\). At any counterexample, a maximizing diagram of minimum height \(H\) (with tail height \(h=H-1\) and first two rows \(p,L\)) satisfies, by Proposition~\ref{ex:bottom}, the height condition, and the shape bounds~\eqref{ex:allshapes},
\[
 3\le H\le L\le p,\qquad
 p+L+H(H-2)\le n\le p+hL,\qquad n>p+.24p^2 ,
\]
where \(H=2\) is excluded because \(n\le2p\) contradicts \(n>p+.24p^2\) for \(p\ge70\). In particular, \(H^2\le n\le p^2\) and the first \(H\) tail columns have height \(h\).

Applying the balanced product bound at the exact order \(n\) (setting the first \(\min(s,H)\) heights \(c_i\) equal to \(h\), and for \(s>H\) distributing \(\min\{(s-H)h,n-p-Hh-(L-s)\}\) boxes over the remaining \(s-H\) positions in decreasing order with entries differing by at most one) yields
\[
 Z_s^{\rm bal}=\prod_{i=1}^{s}\left(1+\frac{W_s}{c_i+L-i}\right),
 \qquad W_s=2p+L-1-s,\qquad E_s=\binom{p+L-2}s\bigg/\binom ps .
\]
The table below lists every positive even level with \(Z_s^{\rm bal}<E_s\) (at \(p=14, H=12\), the two levels have distinct order ranges), together with the comparison that settles the entire diagram, favorable levels included.

\begin{center}
\small
\begin{tabular}{@{}rrrlll@{}}
\toprule
\(p\)&\(L\)&\(H\)&Orders&Levels&Comparison\\
\midrule
12&12&12&144&10, 12&Last column\\
13&12&12&145&12&Coupled moments\\
13&13&11&140--143&12&Supports, then coupled moments from 142\\
13&13&12&146--156&12&Coupled moments\\
14&14&10&140&14&Last two columns\\
14&14&11&140--154&14&Last two columns\\
14&14&12&148--168, 150--168&12, 14&Supports\\
15&14&12&168&14&Signed\\
15&15&11&150--165&14&Signed\\
15&15&12&159--168&14&Signed\\
16&16&9&140--144&16&Signed\\
16&16&10&145--160&16&Signed\\
16&16&11&154--168&16&Signed\\
16&16&12&165--168&16&Signed\\
18&18&9&161--162&18&Direct\\
18&18&10&167--168&18&Direct\\
\bottomrule
\end{tabular}
\end{center}

The checker \code{small_orders.py} confirms that this table matches the computed survivor list at every order, and the signed inequalities of Section~\ref{sec:signed} already close widths \(15\) and \(16\). For the remaining entries, write for a \(j\)-subset \(J\) of columns
\[
 \omega_{j,s}=\binom{W_s}j\bigg/\binom pj,\qquad
 A_j(s)=\frac{\binom sj}{\binom Lj}\omega_{j,s}.
\]
By Lemma~\ref{ex:mass}, the mass \(u_U\) (\(|U|=s\)) enters \(m_J\) with coefficient \(\mathbf 1_{J\subseteq U}\omega_{j,s}\), whose mean over \(J\) is \(A_j(s)\). All split inequalities are homogeneous, so spectral tests use unit inputs and sum with squared-norm weights.

\paragraph{Direct comparison.}
For the two width-\(18\) entries (\(p=L\)), we use the lower margin
\[
 G_s=\max\left\{Z_s^{\rm bal},
          \binom{4p-3}s\bigg/\binom{p+s-2}s\right\}-(-1)^sE_s ,
\]
where the second branch comes from the equal-column average~\eqref{ex:blockavg} (whose proof holds at \(s=1\) as well) and both give \(G_0=0\). The verifier checks
\[
 G_s\ge \sum_k a_k\left[Q_k R_{L,k} A_{L-k}(s)-A_L(s)\right],
 \qquad 0\le s\le L,\qquad a_k\ge0 .
\]
Multiplying by \(u_s\) and summing certifies \(R\ge S\) by the reversal bound~\eqref{ex:reverse} with \(D=I=[L]\). Because raising the order bound at fixed \((p,H)\) increases the balanced entries one at a time and weakens \(Z_s^{\rm bal}\), evaluating the margins and residual height bounds at the endpoints \((p,H,n)=(18,9,162)\) and \((18,10,168)\) covers both ranges.

\paragraph{Restriction to old types.}
For the entries labeled by final columns (\(p=12,14\)), solve the triangular system
\[
 G_s=\sum_{j=0}^s f_j\binom pj A_j(s),
\]
so that the merge difference is bounded below by the average of \(f\cdot b\), where \(b_j\) sums moments over all \(j\)-sets in the split. At \(p=14\) we use \((H,n)=(11,154)\), which also covers \(H=10\) since every height may be raised to ten. At the square \(p=12\) (all heights eleven), we instead use the exact averaged coefficient from~\eqref{ex:blockavg}, where Vandermonde's identity yields
\[
 G_s=\frac{(11+W_s)^{\overline s}}{11^{\overline s}}-(-1)^sE_s,
 \qquad f_j=\binom{12}j\bigg/\binom{10+j}j-(-1)^j .
\]

With this lower margin fixed on the original diagram, we restrict to a \(p\)-dimensional space \(W\) containing the fresh labels, resolve the old types \(\sigma\) on \(W\), and realize each in its own exterior columns (preserving the totals \(b_j\) without requiring individual support invariance). If \(\sigma_1<p\), the first dual column is full and \(f\cdot T_pv\ge0\) passes directly on \(\mathcal V(p,p;(2-p,\ldots,0))\). Otherwise, given column bounds \(l_i\le\sigma'_i\le U_i\), the outer hull
\[
 \mathcal V\bigl(p,p;(i-p+l_{p-i})_{0\le i<p}\bigr)
\]
contains \(T_pb\) for unit inputs, and every full contraction drops each residual height into \([l_i-1,U_i-1]\). At every outer vertex \(v\), setting \(b=T_p v\), the verifier checks
\[
 f\cdot b\ge\sum_k a_k(Q_k b_{p-k}-b_p),\qquad a_k\ge0 ;
\]
taking the convex combination representing the actual vector makes the right side nonnegative by~\eqref{ex:reverse} with \(e=d=p\).

For \(p=12\), splitting into \(\sigma'_p=1\) and \(\sigma'_p\ge2\) (all heights at most eleven) suffices: when \(\sigma'_p=1\) the final residual column is empty (so the first dual entry is dropped), while \(\sigma'_p\ge2\) raises every outer content bound by one. For \(p=14\), taking \(w=2\) splits into the three cases below (exponents denote repetitions), using the simple residual dual list \(i+1-p\) (dropping the first entry when \(\sigma'_p=1\)).
\begin{center}
\small
\begin{tabular}{@{}lll@{}}
\toprule
Condition&\(l\)&\(U\)\\
\midrule
\(\sigma'_p=1\)&\(1^p\)&\(10^{p-1},1\)\\
\(\sigma'_p\ge2,\ \sigma'_{p-w+1}=2\)&\(2^p\)&\(10^{p-w},2^w\)\\
\(\sigma'_p\ge2,\ \sigma'_{p-w+1}\ge3\)&\(3^{p-w+1},2^{w-1}\)&\(10^p\)\\
\bottomrule
\end{tabular}
\end{center}

\paragraph{Comparisons on support orbits.}
For the entries labeled ``Supports'' (\(L=p\)), number the first \(g\) columns of equal height \(h\) in diagram order and encode the remaining positions by a bit mask starting at the least significant bit, using the upper height bounds below.
\begin{center}
\small
\begin{tabular}{@{}rrrl@{}}
\toprule
\(p\)&\(h\)&\(g\)&Upper lists\\
\midrule
13&10&11&\((9,9)\)\\
13&10&12&\((8)\)\\
14&11&12&\((11,11)\)\\
\bottomrule
\end{tabular}
\end{center}
At \(p=13\) and \(n=140,141\), the final two heights sum to \(17\) or \(18\), so the second row applies if the penultimate height equals ten and the first row applies otherwise.

Consider a support with \(t\) tall positions and remaining mask \(U_0\), of total size \(s=t+|U_0|\). Because raising heights only lowers weights in \(Z_U\), we scan the masked positions from right to left and, after \(j\) selections, apply the exact equal-column continuation from~\eqref{ex:blockavg}:
\[
 \frac{(c+j)^{\overline g}}{c^{\overline g}}
 \frac{(c+W_s)^{\overline t}}{(c+j)^{\overline t}},\qquad c=h+p-g .
\]
For each reversal, pick a mask \(B\) of remaining positions and a fixed subset \(F\subseteq B\), let \(I\) consist of \(B\) plus a uniform \(d_t=d-|B|\) subset of tall positions, and set \(D=I\setminus F\). The reversal row vanishes if \(F\not\subseteq U_0\); otherwise, putting \(y=|(B\setminus F)\cap U_0|\), its orbit coefficient is
\[
 \frac{Q_kR_{d,k}}{\binom ek}\omega_{d-k,s}
 \sum_i\binom y{e-k-i}\binom ti\frac{\binom{d_t}i}{\binom gi}
 -
 \mathbf1_{B\subseteq U_0}\frac{\binom t{d_t}}{\binom g{d_t}}
 \omega_{d,s},
\]
because the surviving \(e-k\) positions in \(D\) contain \(i\) tall positions (each choice lying in \(I\) with probability \(\binom{d_t}i/\binom gi\)), while the negative term requires \(I\subseteq U\). Checking that the averaged merged coefficient minus \((-1)^s E_s\) dominates a nonnegative combination of these rows on every orbit and summing against the masses closes these diagrams, even when two levels are unfavorable.

\paragraph{Coupling two moment vectors at width 13.}
The remaining entries at \(p=13\) have \(g=12\) equal tall columns and at most one marked column: at orders \(142\text{--}143\) the last two heights sum to \(19\text{--}20\) (forcing the first twelve to equal ten), at \(145\) the tail is \((12^{11})\) (zero marked degree), and at \(146\text{--}156\) the first twelve heights equal eleven while the last lies in \([1,11]\). With one mark of height \(a>0\) and \(c=h+1\), the equal-column continuation after choosing (\(u=1\)) or omitting (\(u=0\)) the mark gives the mean scanned coefficient of a prescribed grouped \(j\)-set as
\[
a^{-u}\frac{(p)_{j+u}(c+g)^{\overline u}}{c^{\overline{j+u}}}-(-1)^{j+u}.
\]
Because each merged weight decreases in \(a\) and \(h\) (canceling into positive reciprocal factors), and \(L=12\) uses only \(u=0\) with \(c=h=11\), the parameters \((p,h,a)=(13,11,11)\) supply a common lower bound; the checker also recomposes this bound against the exact scan on every grouped support, keeping the true \(L\) in \(W_s\) and \(E_s\).

In the grouped resolution, write \(b_j^{(u)}=B_j^{(A)}\) for \(A=\varnothing\) (\(u=0\)) or the mark (\(u=1\)), and normalize \(\bar b_j^{(u)}=b_j^{(u)}/\binom gj\). Three types of valid rows couple these two vectors. First, separate reversal on \(e=g-u\) grouped positions with the mark fixed in \(I\) (\(d=g\)) yields \(Q R_{g,k}\bar b_{e-k}^{(u)}-\bar b_e^{(u)}\ge0\), with dual residual lower list \(i-p+\max(1,\ell_{g-i}-1)\) restricted to \(U_{e-i}\ge2\) (the shifted index accounts for deleting \(u\) grouped columns). Second, mixed reversal on \(I=D\) consisting of the mark and \(g-1\) grouped positions deletes the mark with probability \(k/g\), yielding
\[
Q R_{g,k}\big[(k/g)\bar b_{g-k}^{(0)}+((g-k)/g)\bar b_{g-1-k}^{(1)}\big]-\bar b_{g-1}^{(1)}\ge0,
\]
with safe active height lists \((\ell_2,\ldots,\ell_g,1)\) and \((p,U_1,\ldots,U_{g-1})\). Third, applying residual positivity on each grouped \(j\)-set with one active mark and fresh degree \(p-j\) (denominator \(2p-j-1\)) yields the linking row \((2p-j-1)b_j^{(0)}/(p-j)-b_j^{(1)}\ge0\), valid even for entangled outputs.

With restricted heights bounded by eleven, the counts of heights reaching \(2,3,4\) form \(\binom{15}3=455\) decreasing triples. The routine \code{orders168.coupled} verifies that each triple belongs to a unique record; for count ranges \([a,b],[c,d],[r,s]\), it forms the lower list from \(4,3,2,1\) with breaks after \(r,c,a\) and the upper list from \(11,3,2,1\) with breaks after \(s,d,b\). Because the mixed and linking multipliers are shared across \(u=0\) and \(u=1\) (neither component of a mixed row need be nonnegative on its own), subtracting those shared multiples plus nonnegative multiples of the separate rows leaves a pair of remainders tested on every reflected vertex of their respective cones. Summing both cones restores the desired joint inequality (all rank bounds refer back to the original fresh product), completing the proof through order \(168\).

\subsection{Widths 13 and 14 from order 169}
From order \(169\) onwards, the height condition \(n\le p^2\) restricts width \(13\) to the single square at \(n=169\). At width \(14\) and \(169\le n\le196\), the bound \(n\le pH\) forces \(H\ge13\): when \(H=13\) and \(L=13\), the first thirteen tail heights force \(n=170\) (which passes the product screen with no unfavorable level); when \(H=13\) and \(L=14\), the final height \(a=n-170\) yields orders \(171\text{--}182\); and when \(H=14\), only the square at \(n=196\) survives. To handle orders \(169\) and \(171\text{--}181\), we first derive a one-column Schmidt bound.

\paragraph{A one-column Schmidt bound.}
Let \(d\) be the number of untouched columns, and contract one specified column against one fresh slot. Expanding in an orthonormal basis of that fresh slot writes the contracted output \(z\) as a sum of at most \(p\) product tensors across the old/fresh cut, with normalized Schmidt expansion \(z=\sum_i s_i\bar x_i\otimes y_i\). Set \(A=(|z\rangle\langle z|)^{\Gamma_{\rm old}}\) and \(G=\sum_{i,j}s_i s_j|x_i\otimes y_j\rangle\langle x_i\otimes y_j|\). On the span of \(x_i\otimes y_j\), the operator \(A\) swaps the two indices with weight \(s_i s_j\), so \(G\pm A\succeq0\) and \(\operatorname{tr}G=(\sum_i s_i)^2\le p\|z\|^2\).

Let \(c\) and \(b'\) denote the ordinary exchange vectors of \(A\) and \(G\) on the untouched columns. Because the old Schmidt vectors are fresh-side slices of \(z\), they remain inside the allowed old subspace; positivity of \(G\pm A\) and their shared spectral enclosure therefore give \(|\xi_i(c)|\le\xi_i(b')\) in ordinary vertex coordinates, while the product structure of \(G\) gives \(T_db'\in(\operatorname{tr}G)\mathcal V_2\). Hence for any weight vector \(v\),
\[
v\cdot\xi(c)\le |v|\cdot\xi(b')\le q(v)\operatorname{tr}G,
\qquad q(v)=\max\{0,\max_{w\in\mathcal V_2}|v|\cdot\xi(T_dw)\}.
\]
Transposing the old exchanges back shows that \(c_j\) sums contractions on the specified first column paired with \(j\) others, so summing over the first column counts each \((j+1)\)-set \(j+1\) times. This derivation keeps the touched old column as a spectator and never treats \(A\) as positive.

\paragraph{The square at 169.}
For \(p=13\) and \(d=12\), with \(b_j\) summing all \(j\)-set moments, the equal-column lower margin equals the functional \(F_j=(13)_j/12^{\overline j}-(-1)^j\) (recomposed across all sizes by \code{starting169.py}). Set \(C=(12,10,8,6,5,5,4,4,4,3,3,3,3)\). Whenever \(T_i=\max(1,\alpha_i')>C_i\) at some index \(i\), the first \(i\) positions all have height at least \(C_i+1\), and the direct outer test with that lower list covers every such excursion (since \(T_i\le12\)).

On the remaining types, let \(m\) and \(n'\) (a local count) count the heights reaching \(4\) and \(3\), respectively, so \(0\le m\le n'\le13\). Partition \(m\) into \([0,2],\{3\},\{4\},\{5\},\{6\},[7,13]\) and \(n'\) into \([0,6]\) or \([6,13]\) (or simply \([0,13]\) for \(m\ge7\)), taking the coordinatewise minimum of \(C\) and the resulting upper list. Removing one column interlaces the remaining heights, giving primal list \(i-U_{i+1}\) and dual list \(i-p+\ell_{p-i}\) (\(0\le i<d\)) for the Schmidt row
\[
p\,q(v)b_1-v\cdot\xi\big(((j+1)b_{j+1})_{j=0}^d\big)\ge0 .
\]
For uniform \(d\)-position reversals at \(k=8,9\), subtracting one from these interlaced bounds gives the residual ordinary and dual lists for \(Q\), producing reversal rows with \(Q R_{d,k}\), \(b_{d-k}/\binom p{d-k}\), and \(b_d/p\). Using integer numerators at scale \(10^{12}\), the checker subtracts the Schmidt and reversal rows and verifies the residual on every vertex of the outer hull at the lower list.

\paragraph{Orders 171 through 181.}
Group the first \(g=13\) columns of height \(12\) and mark the last column, taking \((p,h,a)=(14,12,11)\) as upper parameters in the common coefficient formula. Partition the count of grouped heights reaching \(3\) into \([i,j]=[0,8],[9,10],[11,13]\), with lower list \((3^i,1^{13-i})\) and upper list \((12^j,2^{13-j})\). Applying the Schmidt row solely to the mark yields \(p q(v) B^{(*)}_0-v\cdot\xi(B^{(*)})\ge0\), and the linking row at \(j=g=13\) has unmarked coefficient \((2p-g-1)/(p-g)=p\).

We also adjoin two reversal rows: tall reversal with \(d=p,e=g\) and the mark fixed gives
\[
Q \binom pk B^{(*)}_{g-k}/\binom gk-B^{(*)}_g\ge0 ,
\]
while full reversal with \(d=e=p\) allows both \(A=\varnothing\) and \(A=\{*\}\), giving
\[
Q (B^{(\varnothing)}_{p-k}+B^{(*)}_{p-k-1})-B^{(*)}_g\ge0
\]
with active lists \((\ell,1)\) and \((p,U)\). In units of \(10^{-14}\), \code{starting169_width14.py} uses common multipliers across both components and verifies each remainder on its reflected hull (the all-grouped outer vector has degree \(p\) with zero final coordinate before twisting in width \(g\)).

\paragraph{Order 182.}
Order \(182\) is a rectangle of old height \(12\), with functional \((14)_j/12^{\overline j}-(-1)^j\). Using all fourteen positions, \code{orders181.rectangle} reuses the preceding whole-row penalties with new nonnegative multipliers (in thousandths) across three bands covering counts \(0\text{--}14\): each \([i,j]\) covers \([i,j+1]\) heights reaching \(3\), with lower list \(3^i,1^{14-i}\) and deliberately weak upper list \(14,12^j,2^{13-j}\). Here \(d=e=p\) gives reversal rows \(Qb_{p-k}-b_p\ge0\); recomposing the functional at every support size and testing every outer vertex settles order \(182\).

\subsection{The square at 196 and its neighbor at 197}
The remaining width-\(14\) diagram \((14^{14})\) and its neighbor \((15,14^{13})\) (which is also covered by the signed comparison) both have \(L=14\) and old height \(13\), giving the margin functional \(f_j^0=\binom pj/\binom{12+j}j-(-1)^j\). We verify both jointly in \code{square196.py} because the terminal vertex admits a clean reduction to one variable via convexity. Write \(B=b\) for the total moment vector on each resolved type.

\paragraph{Reversal and vertex order.}
Put \(T_i=\max(1,\alpha'_i)\) and take bounds \(\ell\le T\le U\). In a uniform \(d\)-position reversal, use \(a_{i-1}=i-U_i\) and \(\beta=p-1-\#\{i\le d:U_i=1\}\) (since unit upper bounds force empty residual columns; any larger \(\beta\le p-1\) is also valid). Normalizing at degree \(d-k\) gives
\[
C(d,k)=B_{d-k}-\binom{14}{d-k}B_d/(\binom{14}d R_{d,k}Q)\ge0 .
\]
For \(p=15\), subtracting \(\tfrac54C(14,9)+C(14,11)\) with \(\ell=1^{14}\), \(U=13^{14}\), and dual offset \(14\) passes on every reflected vertex. For \(p=14\) with at most four heights reaching \(2\), subtracting \(\tfrac12 C(14,11)+2C(12,11)\) with \(U=13^4,1^{10}\) and dual offsets \(3,5\) likewise passes on every reflected vertex.

In the remaining square case (at least five heights reaching \(2\)), subtract \(\tfrac53 C(14,11)\) with \(U=T\) and \(\beta=13\), and set \(f=f^0-\tfrac53 e_3\) (where \(e_3\) is the degree-\(3\) coordinate vector). Substituting \(z=x-p+1\) into the reflection identity~\eqref{ex:reflect} gives, at reflected vertex \(v\),
\[
\sum_{j=0}^{14}(p)_jB_j(x)_{p-j}
=(x)_{p-v}\prod_{i=15-v}^{14}(x+p+i-T_i).
\]
Dividing by \((x)_{p-v}\) and evaluating at \(x=p-v\) shows \(B_j=0\) for \(j>v\) and \(B_v>0\). Weakening the lower list to \(2^5,1^9\) enlarges the hull, and no nonterminal vertex can acquire a terminal component because only the terminal generator has \(B_{14}>0\); testing \(f\) on the weakened nonterminal vertices therefore covers every \(v<14\). For the terminal vertex \(v=14\), because \(R_{14,11}=\binom{14}3\), it remains to show \(f\cdot B/B_{14}+5/(3Q)\ge0\).

\paragraph{The terminal vertex.}
Write \(\left\{\begin{smallmatrix}s\\j\end{smallmatrix}\right\}\) for the Stirling numbers of the second kind (the coefficients of \((x)_j\) in \(x^s\), nonnegative by \(x(x)_j=(x)_{j+1}+j(x)_j\)). Dividing the terminal symbol by \(14!B_{14}\), expanding powers in falling factorials, and setting \(Y_i=(14+i-T_i)^{-1}\) expresses the normalized margin as a symmetric polynomial in \(Y\):
\[
H(T)=f\cdot B/B_{14}=\sum_{s=0}^{14}A_se_s(Y),
\qquad A_s=\sum_{j=0}^{14}f_j(14-j)!\left\{\begin{matrix}s\\14-j\end{matrix}\right\}.
\]
Shifting to nonnegative variables \(Z_i=Y_i-u\in[0,L_0]\) with \(u=1/27\) and \(L_0=1/2-u\) gives \(e_j(Z)\) the coefficient \(D_j=\sum_{s\ge j}\binom{14-j}{s-j}A_su^{s-j}\). Put \(D_{15}=0\) and \(E_j=D_j-tD_{j+1}\). By linearity in \(t\), the rational checks in \code{translate} at \(t=-1/4\) and \(t=1/60\) certify throughout \([-1/4,1/60]\) that
\[
E_j>0\ (j\ge3),\quad E_2+L_0 E_3/2>0,\quad
\min(E_1,E_1+L_0E_2)>2/5 .
\]
For any sublist \(Z'\) of at most thirteen entries, these three inequalities imply \(\sum_{j\ge1}E_j e_{j-1}(Z')>2/5\): when \(S=\sum Z'\le L_0\) the constant and linear terms suffice, while when \(S\ge L_0\) the bound \(2e_2\ge S(S-L_0)\ge L_0(S-L_0)\) combines with \(E_2+L_0 E_3/2>0\). At \(t=0\), the same checks yield \(H_i=\partial_{Y_i}H\ge c=\min(D_1,D_1+L_0D_2)>.43\) and \(H_{ij}\ge D_2\) for \(i\ne j\) (with \(D_2<0\)).

We use these derivative bounds to reduce \(H+5/(3Q)\) to a one-variable function. For \(i<j\le11\), writing \(H=a_0+a(Z_i+Z_j)+bZ_iZ_j\) and differentiating gives
\[
\partial_{T_i}H-\partial_{T_j}H=(Y_i-Y_j)(Y_i+Y_j)(a-tb),\qquad
t=u-\frac{1}{28+i+j-T_i-T_j}.
\]
Because the denominator lies in \([5,47]\), we have \(-1/4\le t\le1/60\) and hence \(a-tb>0\) by the sublist inequality, showing that the gradient of \(H\) decreases across the first eleven positions. Meanwhile, the reciprocal price uses indices \(4,5\) with weights \(9/28,19/28\):
\[
1/Q=\sum_{j=4,5}w_j\frac{(14)_{11}}{(14+j)_{11}}
       \prod_{i=1}^{11}(1+j/(14-i+T_i)),
\]
whose gradient also decreases in \(i\) because \(\log(1+j/x)\) is convex and \(14-i+T_i\) decreases. First lower the last three heights to \(1\) (which lowers \(H\) since \(H_i>0\) and leaves \(1/Q\) unchanged), and then replace the first eleven heights by their common mean \(h\): along the straight segment from the mean to the actual heights, both the gradient and the zero-sum displacement are decreasing, so their inner product is nonnegative and the mean lowers the objective.

Along the resulting one-variable segment \(1\le h\le13\), the reciprocal price \(1/Q\) is convex because each product is log-convex term by term. For \(H(h^{11},1^3)\), the bounds \(2\sum_{i<j}Y_i^2Y_j^2\le(\sum Y_i^2)^2\le\sum Y_i^3\sum Y_i\) and \(Y_i\le1/(i+1)\) on the first block give a second derivative of at least
\[
\left(2c+D_2\sum_{j=2}^{12}1/j\right)\sum_{i=1}^{11}Y_i^3,
\]
where \code{translate} checks that the parenthesized constant is positive, making \(H+5/(3Q)\) convex on \([1,13]\). The routine \code{tangent} computes the derivative using \(Y_i'=Y_i^2\) and logarithmic derivative \(-j/[x(x+j)]\) on each price factor, cross-checks the value and price against the original routines at \(h=5\) and \(h=6\), and verifies that the slopes are negative at \(5\) and positive at \(6\) while both tangent lines at \(11/2\) exceed \(11/1000\). The tangent at \(5\) covers \([1,11/2]\) and the tangent at \(6\) covers \([11/2,13]\), proving positivity across all types.

\subsection{The remaining comparisons from 169 through 210}
Between orders \(169\) and \(210\), the area bound and height condition restrict candidate shapes to \(p\le27\) and \(H\le14\). For each triple \(3\le H\le L\le p\), intersecting the order range with
\[
 [p+L+H(H-2),p+(H-1)L]\ \cap\ (p+.24p^2,\infty)
\]
and testing \(Z_s^{\rm bal}\ge E_s\) across positive even levels above \(.72p\) (sufficient by the equal-column bound, with testing at the largest order in a range ruling out the whole range) eliminates almost all remaining diagrams. Six successive screens (\code{nonsquare169}, \code{orders178}, \code{orders181}, \code{after191}, \code{after196_high}, and \code{after202_high}) cover upper endpoints \(173,180,191,196,202,210\). Because widths \(p\le16\) are already settled, every remaining case (possibly including orders already cleared by the product) appears in the table below, with \(L=p\) except in the first row.
\begin{center}
\small
\begin{tabular}{@{}rrll@{}}
\toprule
\(p\)&\(H\)&Orders&Comparison\\
\midrule
17&13&203--209, \(L=16\)&Full reversal\\
17&11&175--187&Single omissions\\
17&12&182--196&Reversal and single omissions\\
17&12&197--202&Short columns\\
17&12&203--204&One mark or a rectangle\\
17&13&192--210&One random mark and a tangent\\
17&14&207--210&One fixed mark and a tangent\\
18&10&169--180&Split at \(T_6=5\)\\
18&11--13&through 210&Short pair or a tangent\\
19&12&209--210&Split at \(T_4=3\)\\
20&10&191--200&Full reversal\\
20&11--12&through 210&Split at \(T_9=6\)\\
\bottomrule
\end{tabular}
\end{center}

\paragraph{Direct tests.}
Two entries succumb directly to full reversal. For \((p,L,H)=(17,16,13)\), taking \(d=e=16\), \(k=11\), and multiplier \(.11\) on the reversal row scales uniform-subset moments by \(\binom{17}j\) and yields the coefficient (from \(R_{16,11}=\binom{17}5\))
\[
 Q b(5)-b(16)/\binom{17}{16},\qquad
 b(j)=\binom sj\binom{W_s}j/\binom{16}j ,
\]
verified by \code{after202_high.direct} against the maximum of the balanced product at \(209\) and the equal-column bound. At \((p,H)=(20,10)\), \code{after196_high.direct} likewise uses \(d=e=20\) and \(k=10,12,16\) through order \(200\).

\paragraph{Splitting by one restricted height.}
Three entries close by branching on a single restricted height \(T_j=\max(1,\alpha_j')\) of the grouped type. Splitting at \(T_j=b\) assigns upper list \(((H-1)^{j-1},(b-1)^{p-j+1})\) when \(T_j<b\) and lower list \((b^j,1^{p-j})\) when \(T_j\ge b\), keeping trivial bounds on the opposite side of each box. After inverting the margin triangularly, we subtract nonnegative multiples of uniform \(d\)-set reversal rows with \(d=2\lfloor p/2\rfloor\) (namely \(Q b_{d-k}-b_d/\binom pd\) whenever \(R_{d,k}=\binom p{d-k}\)) and test every reflected vertex. Width \(18\), height \(10\) is checked by \code{orders178.split} at \(180\), while widths \(19\) and \(20\) are checked by \code{after202_high.outer} at \(210\).

\paragraph{Joint convexity for a marked or unmarked vector.}
To justify the tangent comparisons in \code{after202_high.terminal_test}, let \(d\) be the number of grouped positions, fix \(a\in\{0,1\}\) marks, set \(e=d-a\) and \(q=p-a\), and write \(B_j\) for the corresponding grouped totals. Choosing \(e\) grouped positions uniformly while holding any mark fixed gives \(d\) total chosen columns and (for rows with \(\binom p{d-k}\le\binom pk\)) the reversal bound
\[
 \mathcal R_k Q_k(T)B_{e-k}-B_e\ge0,\qquad
 \mathcal R_k=\binom p{d-k}\binom de/\binom d{e-k},
\]
where \(Q_k\) uses the reciprocal formula with ordinary lower list \(i+1-T_{i+1}\) and dual offset \(p-1\) (the upper list \(T_1,\ldots,T_e\) remains valid even when one grouped column is omitted).

Subtracting fixed multiples \(c_k B_{e-k}\) from the target functional \(f^0\) to obtain \(f\), and adding \(J(T) B_e\) with \(J=\sum c_k/(\mathcal R_k Q_k)\), it suffices to prove \(f\cdot B+J(T)B_e\ge0\) on every reflected vertex \(v\). Substituting \(x=z+q-1\) into the reflection identity~\eqref{ex:reflect} gives the vertex symbol
\[
 \sum_j(q)_j B_j(x)_{q-j}=(x)_{q-v}\prod_{i=d-v+1}^d(x+p+i-T_i),\qquad q=p-a .
\]
Setting \(x=y+q-v\) leaves factors with positive constants, so nonnegative Stirling numbers force \(B_v>0\) and \(B_j=0\) for \(j>v\). Consequently, the nonnegative correction at \(v>e\) may be dropped; at \(v<e\), weakening the lower list to ones decomposes any vertex solely into vertices of index at most \(v\), so testing those weakened vertices suffices.

For \(v\ge e\), setting \(x=y+q-v\), dividing out \((x)_{q-v}\), normalizing the constant term, and expanding \(\prod_i(1+yY_i)\) in powers of \(y\) and then in falling powers expresses \(f\cdot B/B_v\) as \(\sum_s A_s e_s(Y)\), where \(e_s\) is the \(s\)-th elementary symmetric polynomial over \(d-v+1\le i\le d\) (with \((q-v)!=1\) in every application) and
\[
 Y_i=(p+q-v+i-T_i)^{-1},\qquad
 A_s=\sum_{j=0}^v f_j\frac{(q-j)!}{(q-v)!}\left\{\begin{matrix}s\\v-j\end{matrix}\right\}.
\]
Shifting by \(u=1/(p+q-v+d-1)\) to nonnegative coordinates gives \(D_j=\sum_{s\ge j}\binom{v-j}{s-j}A_su^{s-j}\). For the sole case with \(v>e\), we have \(D_j\ge0\) for all \(j\ge2\), so bounding the linear term by the coordinatewise maximum of \(\sum_i(Y_i-u)\) when \(D_1<0\) reduces the test to \(D_0+\min(0,D_1)\sum_i((p+q-v+i-C)^{-1}-u)>0\).

At \(v=e\), we certify convexity of \(P(T)+J(T)\) (where \(P(T)=f\cdot B/B_e\)) over \(1\le T_i\le C\). Conjugating the height Hessian of \(P\) by \(\operatorname{diag}(1/Y_i)\) produces a matrix with diagonal entries \(2Y_iP_i\) and off-diagonal entries \(Y_iY_jP_{ij}\) (partials in \(Y\)). Because this matrix is multi-affine in \(Y\), it is an average of corner matrices on the containing interval \([u,1/(19+d-e-C)]\) (since \(p+q-e=18\)). By symmetry, a corner depends only on the block sizes \(r,m\) of its two extreme values: denoting the two diagonal entries by \(X,Y\), within-block off-diagonals by \(a,b\), and cross entries by \(c\), the eigenvalues are \(X-a\) and \(Y-b\) on the zero-sum subspaces, and the eigenvalues of the \(2\times2\) block-constant matrix with diagonal \(x=X+(r-1)a\), \(y=Y+(m-1)b\) and off-diagonal \(\sqrt{rm}\,c\). The routine \code{convex} checks \(X\ge a\), \(Y\ge b\), \(x,y\ge0\), and \(xy\ge rmc^2\) (omitting empty blocks).

Because each reciprocal price is a positive mixture of products of \(1+j/(e-i+T_i)\) (log-convex by direct differentiation), \(P+J\) is convex. Since every decreasing vector \(T\in[1,C]^d\) is a convex combination of prefix vertices, a supporting tangent of gradient \(g\) at \(T^*\) has minimum
\[
 (P+J)(T^*)+\sum g_i(1-T_i^*)+(C-1)\min_{0\le r\le d}\sum_{i\le r}g_i .
\]
The checker \code{joint} computes the gradient via \(Y_i^2P_i\) and logarithmic derivatives \(-j/[x(x+j)]\), cross-checks its reciprocal formula at \(T^*\), and certifies a strictly positive tangent minimum for each case below (where \((k,w)\) denotes \(c_k=w/1000\), with \(C=12\) except \(C=13\) at height \(14\)).
\begin{center}
\small
\begin{tabular}{@{}rcll@{}}
\toprule
\((p,H)\)&\(a\)&\(T^*\)&\((k,w)\)\\
\midrule
\((17,13)\)&0&\((6.51^{13},1^3)\)&\((9,250),(11,680),(13,1690)\)\\
\((17,13)\)&1&\((12,1.5^{12},1^3)\)&\((11,1200),(13,1900),(14,1200)\)\\
\((17,14)\)&0&\((5^{13},1^3)\)&\((11,400),(13,1100)\)\\
\((18,11\text{--}13)\)&0&\((7^{15},1^3)\)&\((10,45),(12,470),(14,1114),(15,587)\)\\
\bottomrule
\end{tabular}
\end{center}

\paragraph{Width 18, heights 11 through 13.}
The routine \code{after202_high.width18} handles heights \(11,12,13\) together unless the two shortest columns at height \(13\) sum to at most \(3\). In that short-pair case, raising those two heights to \(1,2\) and the rest to \(12\), and reversing on the other sixteen columns with \(k=11\) and multiplier \(.012\), gives support coefficients \(\binom tj\omega_{j,s}\) (for \(t\) eligible positions among the sixteen); using the product on the latest eligible positions of each block (and the stronger balanced product at size \(16\) when both short positions are absent) settles the short-pair case. Otherwise the two shortest heights sum to at least \(4\), removing two additional cells from the first sixteen columns so that the size-\(16\) product at \(208\) remains valid through \(210\); taking minimum margins at \(\min(210,18H)\) for all other sizes and applying triangular inversion plus the joint tangent test at \(d=e=18\) finishes width \(18\).

\subsection{Omitting a column at width 17}
The remaining entries in Proposition~\ref{ex:small} all have \(p=L=17\). To balance deficits at level \(16\) against surpluses at other omissions without losing track of the true equal-height blocks, we first record three general monotonicity and deletion-mass properties of the scan coefficients \(Z_U\) in increasing scan order \(0,\ldots,16\) (calling members of \(U\) \emph{eligible}).

First, raising any height weakly decreases every path weight, and moving eligibility to a later position also lowers the scan: an adjacent swap with denominators \(x<y\) replaces the single-selection numerator \((W-a)(y+a+1)\) by \((W-a)(x+a)\). Inside a genuinely equal-height block, adding a uniform absent index or removing a uniform present index preserves uniformity, so the same monotonicity holds for averages when shifting eligibility between blocks. Moreover, on consecutive eligible positions, the transfer matrices \(I+D/b_i\) commute (with common rows \(a,W-a\) in columns \(a,a+1\) of \(D\)), and at fixed \(b_i+b_j\) increasing \(b_i b_j\) lowers the two-step matrix entrywise because its nonconstant part on reachable states is \(((b_i+b_j)D+D^2)/(b_i b_j)\); balancing heights across an eligible run therefore lowers the scan.

Second, demoting one column \(a\) to spectator status and applying subset inversion on the remaining \(L-1\) positions (with \(D=2p+L-1\)) yields nonnegative reduced masses
\[
 0\le\widehat u_S=u_{S\cup\{a\}}+\frac{D-t}{D-2t}u_S
 -\frac{\sum_{i\notin S\cup\{a\}}u_{S\cup\{i\}}}{D-2t-2},\qquad t=|S|,
\]
omitting the last sum when empty. Indeed, a mass containing \(a\) transfers unchanged, while a mass of size \(r\) omitting \(a\) gets weight \(w/(w-r)\) on itself and \(-1/(w-r)\) on each one-element deletion (with \(w=D-r\)), reproducing every moment via \(w(w-1)_j-(r-j)(w)_j=(w-r)(w)_j\); nonnegativity follows from residual inversion with column \(a\) as spectator. At \(p=L=17\), writing \(x_i\) and \(y_{ij}\) for the masses omitting exactly the indicated positions and taking \(t=15\) (with \(i\) or \(j\) as spectator as needed) yields the deletion row \(x_i\le18x_j+(63/2)y_{ij}\).

Third, write \(h_i\) for the tail height at scan position \(i\). For a single omission at level \(16\), introduce local notation \(b_i=h_i+i\), \(W=34\), \(P_r=\prod_{i<r}(1-1/(34+b_i))\), and \(Z=\prod_i(1+34/b_i)/E_{16}\). Because an eligible step has total factor independent of the prior selection count, normalizing every eligible branch to probability one gives mean remaining count \(34P_i\) before step \(i\) (since the expected decrement equals the current remainder divided by \(34+b_i\)). The normalized level-\(16\) coefficient for omitting position \(i\) is therefore \(z_i=Z(1-34(P_i-P_{i+1}))\), which increases with \(i\). For constant heights \(h\), telescoping gives mean selected count \(34i/(34+h+i-1)\); after an initial omission, this formula starts at \(h+1\) with one fewer position and \(W=35\) for two omissions.

\paragraph{Height 11.}
Raise all heights to \(10\) without assuming extra permutation symmetry. For \(s\le14\), the ratio of the product bound to \(E_s\) is \((76-s)_s(17)_s/[(26)_s(32)_s]\). Putting \(x=17-s\), the sign of the next-step ratio minus one equals that of \(x(42+2x)(41+2x)-(59+x)(9+x)(15+x)\), whose descending coefficients have a single sign change (dividing by the power at the sign change leaves an increasing function of \(x>0\)), so as \(s\) increases the ratio can change sign at most once, from positive to negative; endpoint checks at \(s=0\) and \(s=14\) therefore settle all \(s\le14\).

At level \(s=16\), write \(Z_i\) and \(Z_{ij}\) for the unnormalized coefficients omitting \(i\) and \(\{i,j\}\), set \(\delta_i=(E_{16}-Z_i)_+\) (with \(\delta_0>0\)) and \(\Delta=\sum\delta_i\), and for each surplus position \(j\) apply the deletion row against every deficit \(i\) with weight \(\delta_i\mu_j\), where
\[
 \mu_j=\min\left\{\frac{Z_j-E_{16}}{18\Delta},
       \frac{E_{15}+Z_{0j}}{(63/2)\delta_0}\right\}.
\]
Summing \(\delta_i\mu_j(18x_j+(63/2)y_{ij}-x_i)\ge0\) over all deficit--surplus pairs bounds the margin from below: the first entry in \(\mu_j\) spends at most the available surplus at \(j\), the second spends at most \(E_{15}+Z_{0j}\le E_{15}+Z_{ij}\) on each pair (since \(\delta_i\le\delta_0\), with no pair used twice), and \code{conceptual_columns.py} verifies both endpoints and \(\sum_j\mu_j>1\), paying every deficit. Level \(17\) has favorable sign.

\paragraph{Height 12 through 196.}
In \code{extra17.py}, the last twelve positions have height \(11\), and filling from the right enlarges the first five heights to sum \(47\), so their deficits form partitions of \(8\) (exhausted recursively by running each first part from the ceiling of the remaining average to the previous part). Pick an omission among those five positions with probabilities \(\pi_i\) and reverse on the remaining sixteen columns using \((k,a_k,Q_k)=(9,.045,3.21),(11,.068,7.37),(13,.052,26.6)\) (each \(Q_k\) dominating the reciprocal bound at upper height \(11\)):
\[
 A_j(s,t)=\binom tj\omega_{j,s}/\binom{16}j,\qquad
 C(s,t)=\sum_k a_k\left[Q_k\binom{17}{16-k}A_{16-k}(s,t)-A_{16}(s,t)\right].
\]
For \(s\) eligible positions of which \(t\) are retained, \(C(s,t)\) is the reversal cost.

When \(s<15\), retaining all eligible positions bounds \(C(s,t)\) from above, so the global averaged bound through \(13\) and the level-\(14\) product suffice. At \(s=16\), the reversal cost divided by \(E_{16}\) is at most \(.016-.594\pi_i\) for omission \(i\). Adding deletion rows from \(0\le i\le2\) to \(j\ge5\) with weight \(E_{16}\alpha_j\), where \(\alpha_j=\min(.01,(z_j-1.016)/54)\), the checker verifies \(\alpha_j\ge0\), \(\sum\alpha_j\ge.096\), and sufficient probability mass to choose \(\pi_i\ge(1.016-z_i-.096\mathbf1_{i\le2})_+/.594\) for \(i<5\), paying every single omission. Every used pair \((i,j)\) carries cost at most \(.019+.315<.336\) in units of \(E_{16}\), and the smallest such scan omits \(\{0,5\}\) at height \(11\), whose correction after four eligible positions is \(1+35\cdot4/(50\cdot16)\) by the mean-selected formula; all remaining pairs incur only the ordinary cost bounded by \(.019 E_{16}\le E_{15}\), while level \(17\) has nonpositive cost.

\paragraph{Height 12 at orders 197 through 202.}
Here \(m\le5\) positions are genuinely short, with total deficit \(204-n\in\{2,\ldots,7\}\). When at most three positions are short and equal, their upper heights are \(9,10,10\) for \(m=1,2,3\) (\code{after196_high.equal_marks} averages both true equal blocks). Otherwise, for \(2\le m\le4\) the shortest height is at most \(9\) except for four equal tens (handled in its own case); for \(m=5\), the extra deficit beyond five single units is \(0,1\), or \(2\) (either \(2\) or \(1+1\)), giving all tens, one at most \(9\) with four tens, or two nines with three tens. These cases form precisely the seven rows of \code{after196_high.height12}.

Each row specifies omission probabilities (in hundredths) and reversal triples \((r,k,w)\) (multiplier \(w/1000\)): omit one short position, hold \(r\) uniformly chosen other short positions fixed, and reverse \(k\) of the remaining \(16-r\) columns. For \(a\) eligible short positions and probability \(x\) of omitting an eligible one, the conditional counts \((b,t)=(a,s)\) or \((a-1,s-1)\) yield expected surviving choices \(\binom br\binom{t-r}{16-r-k}/\binom{m-1}r\), multiplied by \(Q R_{16,k}\omega_{16-k,s}/\binom{16-r}k\) (the short count drops out at \(r=0\)). In the equal-block tests, omitting a uniform short or tall position gives \(x=a/m\) or \(x=(s-a)/(17-m)\) (using \(r=0\) for the latter). The negative term carries \(-\omega_{16,s}\) times the probability that all sixteen chosen columns are eligible. Below size \(16\), the cost decreases in \(x\), so taking the last (smallest) \(a\) probability weights gives an upper bound; for the merged coefficient we shift eligibility to the latest positions and average only across genuine ties crossing the boundary. At size \(16\) the checker averages genuine ties and tests every omission separately, and level \(17\) is favorable.

\paragraph{Height 12 at orders 203 and 204.}
At order \(203\), a single column has height \(10\) and the other \(16\) have height \(11\). The routine \code{after202_high.one_short} splits the grouped type into \(T_4\le3\) and \(T_4\ge4\), using two reversal rows (omitting the mark, or holding it fixed and omitting a uniform tall column) with rank bound \(\binom{17}5\), \(e=16,15\), and \(k=11\): multiplier \(.16\) on the first row and \(.68\) (for \(T_4\le3\)) or \(0\) (for \(T_4\ge4\)) on the second. Scan lower bounds are taken before resolution; supports omitting the mark are tested directly on nonnegative masses in the resolved copy, while supports including the mark invert triangularly onto the \(16,16\) hull. At order \(204\), all heights equal \(11\), giving the exact rectangular scan settled by splitting at \(T_6=5\) in \code{after202_high.outer}.

\paragraph{Height 13 through 210.}
Here four early columns have heights summing to at most \(37\); we mark one of these four. All decimal margins in this case are multiples of \(E_{16}\). Through size \(13\), shifting eligibility to the tall block (keeping one mark as late as possible among the four when present), averaging on the tall block, and raising all heights to \(12\) yields valid lower scans. At sizes \(14\) and \(15\), the last-position products suffice, lowering the normalized size-\(15\) margins to \(.166\) (unmarked) and \(.209\) (marked). Prescribing size-\(16\) margins \(-1.86\) (marked omission) and \(-.027\) (otherwise) and \(E_{17}\) at size \(17\), the triangular systems in \code{after202_high.height13} produce functionals on unmarked and marked moments of \(16\) grouped positions that are certified nonnegative by the joint convexity test.

Averaging these valid inequalities over the choice of mark constrains the mark probabilities \(\pi_i\) only at size \(16\). Set \(S_r=\sum_{i<r}z_i=Z(r-34+34P_r)\). Apart from positive factors, \(S_r\) equals \(34\prod_{i<r}(1+33/b_i)-(34-r)\prod_{i<r}(1+34/b_i)\). At fixed sum \(A\) of two denominators, the coefficient of their reciprocal product is nonnegative (since the ratio from those two is \(33(A+33)/(34(A+34))\ge(33/34)^2\), the other ratios are at least \(33/34\), and \(34(33/34)^r\ge34-r\)), so balancing minimizes \(S_r\) at fixed height sum. Meanwhile, the tall sum \(Z[13-34P_4(1-P_{17}/P_4)]\) has positive bracket and fixed \(P_{17}/P_4\), while log-concavity of \(1-1/(34+x)\) makes \(Z\) decrease and \(P_4\) increase under balancing.

Raising the early heights to sum \(37\) (which only lowers each \(z_i\)) and balancing to \((9,9,9,10)\) therefore minimizes both \(S_4\) and the tall sum; for \(S_3\), the fourth entry is \(10,11\), or \(12\) and the first three balance for each choice, while setting all heights to \(12\) gives \(z_0>.25\). Together, the checks certify \(S_4>2.064\), \(S_3>1.43\), and \((S_{17}-S_4)/13\ge.973\), whence \(\sum_{i<4}(.973-z_i)_+=\max_{0\le r\le4}(.973r-S_r)<1.833\). Choosing \(\pi_i\ge(.973-z_i)_+/1.833\) (distributing any leftover probability) gives \(-.027-1.833\pi_i\le z_i-1\), while the true tall orbit covers all other omissions.

\paragraph{Height 14.}
Finally, at height \(14\), the three early heights \(a\le b\le c\) sum to at most \(11\), and we mark the earliest. In \code{after202_high.height14}, the unmarked margins through size \(14\) come from moving eligibility to the true block of \(14\), averaging there, and raising early heights to \(13\); at sizes \(15\) and \(16\) we prescribe \(.16 E_{16}\) (justified by the last-\(15\) product and favorable sign) and \(-.48 E_{16}\). Triangular inversion yields a functional \(f\) of unmarked moments alone, certified nonnegative by the joint tangent test. On a marked support of total size \(s\), its proposed coefficient \(\sum_j f_j\binom{s-1}j\omega_{j,s}\) is tested against the same lower margins through \(15\) (except at \(14\), where the mark contributes factor at least \(1+36/3=13\) alongside the last thirteen factors) and against \(E_{17}\) at \(17\). At size \(16\), \(a\in\{1,2,3\}\): balancing \(b,c\) at sum \(11-a\) in the eligible tail gives \(z_0>.52\) for the first omission, raising \(b,c\) separately to \(\lfloor(11-a)/2\rfloor\) and \(11-2a\) gives \(z_1>1.10\) for the second, and interchange covers all later omissions, paying the respective margins \(-.48\) and \(.095\) in units of \(E_{16}\).

Every bound above uses true equal-column orbits before resolving grouped types, so the resolved bounds apply to the exact same moment sums. These comparisons close width \(17\) and complete the proof of Proposition~\ref{ex:small}.\qed

\section{From exchanges to symmetric tensors}\label{sec:tags}

By Proposition~\ref{ex:small} and the shape constraints of Proposition~\ref{ex:shape}, we may henceforth assume \(n\ge211\) and \(p\ge17\); in particular, \(p<\sqrt{25n/6}<2.042\sqrt n\) and \(n-2p\ge120\). For these larger orders, diagram-level comparisons alone no longer suffice, so our goal in this section is to separate the cost of a high exchange moment \(b_k\) into two independent factors: a combinatorial factor controlled by the shape of \(\beta\), and a positive symmetric-tensor expectation \(U_{p,k}\) depending solely on the Gram vectors.

\subsection{Excess over a merge}
We first express the excess of \(S\) over \(dR\) directly in terms of the high exchange moments \(b_k\). Recall that \(W_k=2p+L-k-1\), and that in full normalization Lemma~\ref{ex:mass} and the merged comparison give
\[
 b_j=\sum_{k\ge j}\binom kj\frac{(W_k)_j}{(p)_j}u_k,\quad
 S=\sum_k(-1)^k E_k u_k,\quad E_k=\frac{(p+L-2)_k}{(p)_k},\quad
 R\ge\sum_k Z_k u_k .
\]
Because the numerator of each factor in \(E_k/B_{kk}\) is smaller than its denominator by \(p+1-k\), this ratio is maximized at \(L=p\), giving \(E_k u_k\le\Omega_k b_k\) with \(\Omega_k=(2p-2)_k/(3p-k-1)_k\). Dropping the negative odd levels and noting that \(S\) has constant term \(u_0\) (while \(Z_0=1\)), any bounds \(D_k\ge E_k/Z_k\) at the even levels and any weight \(d\ge1\) yield termwise
\begin{equation}\label{tag:excess}
 S\le dR+\sum_{\substack{k\ge2\ {\rm even}\\ D_k>d}}(1-d/D_k)\Omega_k b_k .
\end{equation}
Because \(M\le R\), we may equally well replace~\eqref{tag:excess} by any signed certificate \(S\le dM+\sum_k a_k\Omega_k b_k\) (\(a_k\ge0\)) from Section~\ref{sec:signed}; in that alternative, a positive charge \(a_k\) applies to the entire moment \(b_k\) even on diagrams where level \(k\) is favorable in the first comparison.

\subsection{Tagging}
To bound \(b_k\) without keeping track of the full representation on the tail \(\beta\), we isolate the \(k\) exchanged old slots as distinguished ``tags'' and apply minimality of \(n\) to the remaining \(m-k\) untagged labels.

For any label subset \(B\), put \(g_B=\sqrt{|B|!}\,\Sym\bigotimes_{i\in B}v_i\), where \(\Sym\) is the orthogonal symmetrizer, so that \(\|g_B\|^2=P_B\), and write \(\rho_k(B)\) for the partial trace of \(g_Bg_B^*\) onto \(k\) slots. For a uniform \(p\)-subset \(B\) with complement \(T=B^c\), define the tagged expectation
\[
 U_{p,k}=\frac1P\,\E_B\sum_{\substack{I\subseteq T\\ |I|=k}}
 P_{T\setminus I}\langle g_I,\rho_k(B)g_I\rangle ,
\]
where the inner sum counts each \(k\)-subset once with no normalization by \(\binom mk\).

\begin{lemma}\label{tag:projection}
For \(1\le k\le L\),
\[
 b_k\le\binom mk\sum_{\eta:\ \beta/\eta\ \mathrm{horizontal},\,|\eta|=m-k}
    \left(\frac{f^\eta}{f^\beta}\right)^2 U_{p,k}
 \le\binom mk\left(\frac{f^{\beta/(k)}}{f^\beta}\right)^2 U_{p,k}.
\]
\end{lemma}
\begin{proof}
Fix the fresh set \(B\). By the partial-trace identity, taking the expectation of a \(k\)-slot swap in the fresh slots leaves \(\rho_k(B)\) acting on the selected old slots. Summing over all \(k\)-subsets of old slots realizes this quadratic form as the squared norm of a map on the old tensor: for each \(k\)-subset, move its factors into a second, orthogonal copy of the space, apply \(\rho_k(B)^{1/2}\) there, and sum over subsets. Distinct subsets of tagged slots land in orthogonal summands, permuting old slots permutes those patterns, and the ordering within the tagged slots is immaterial because \(\rho_k(B)^{1/2}\) is supported on symmetric tensors; the map therefore intertwines all old slot permutations.

We may consequently commute the old central projection \(E_\beta\) to the output of this map. Decomposing the untagged factors into irreducible types \(\eta\), the sum over patterns induces the permutation representation paired with a trivial \(k\)-block, so by the horizontal Pieri rule only types \(\eta\) with \(\beta/\eta\) a horizontal \(k\)-strip survive projection onto \(\beta\). Dropping that final orthogonal projection only increases the squared norm.

Now collect the normalizations: the old factor carries \(m!/(f^\beta)^2\), the tagged block carries squared norm \(\langle g_I,\rho_k(B)g_I\rangle/k!\), and the untagged block carries \((f^\eta)^2 d_\eta(A[T\setminus I])/(m-k)!\). Bounding \(d_\eta(A[T\setminus I])\le P_{T\setminus I}\) by minimality of \(n\) at order \(m-k\), dividing by \(P\), and averaging over \(B\) gives the first inequality. Finally, restriction with prefix \((k)\) (or horizontal Pieri) gives \(\sum_\eta f^\eta=f^{\beta/(k)}\), yielding the second inequality.
\end{proof}

\subsection{A height correction to the skew dimension}
To turn Lemma~\ref{tag:projection} into a clean explicit bound on \(\Omega_k b_k\), we upper-bound the skew-dimension ratio \(f^{\beta/(k)}/f^\beta\) in terms of the tail area \(m\) and the width \(p\), incorporating a correction factor \(\sigma_k\le1\) whenever a lower bound on the diagram height forces short bottom rows.

Write \(A_j(t)=t^{\overline j}/j!\). Let \(Z\ge m\) and suppose the total diagram height is at least \(h\ge2\); set \(d_0=h-1\) (if \(Z<d_0h\), no such diagram exists). For \(h<p\), put
\[
 c=\max\{0,\min\{h-2,\lfloor(d_0p-Z)/(p-h)\rfloor\}\},
\]
taking \(c=0\) when \(h=p\), and define the height-correction factor
\begin{equation}\label{tag:skew}
 \sigma_k=\frac{1}{A_k(Z/p)}
 \sum_{i=0}^k A_i(c)\frac{(h)_i}{(p)_i}A_{k-i}((Z-ch)/p),
\end{equation}
so that the uncorrected choice \(c=0\) gives \(\sigma_k=1\).

\begin{lemma}\label{tag:cost}
At the extremum, and with \(c=0\) also for any tail of width at most \(p\),
\begin{align}
 (m)_k f^{\beta/(k)}/f^\beta&\le \sigma_k(p)_k A_k(m/p),\nonumber\\
 \Omega_k b_k&\le \sigma_k^2 T_{p,k}(m)U_{p,k},
 &T_{p,k}(m)&=\frac{\Omega_k(p)_k^2}{(k!)^3}
 \prod_{i=0}^{k-1}\frac{(m/p+i)^2}{m-i}.
 \label{tag:price}
\end{align}
The second inequality requires dominance at order \(m-k\).
\end{lemma}
\begin{proof}
Let \(d=\ell(\beta)\) and \(x_i=\beta_i+d-i\). Replacing the empty inner shape by \((k)\) in the skew-dimension determinant~\eqref{ex:det} and multiplying row \(i\) by \(x_i!\) changes only the first column, from \((x_i)_{d-1}\) to \((x_i)_{d+k-1}\). Expanding against the Vandermonde minors identifies the quotient of determinants (which equals \((m)_k f^{\beta/(k)}/f^\beta\)) with the divided difference of \(f(x)=(x)_{d+k-1}\) at the ascending nodes \(x_d,\ldots,x_1\).

Iterating the product rule \((uv)[t_0,\ldots,t_s]=\sum_i u[t_0,\ldots,t_i]v[t_i,\ldots,t_s]\) (which follows from the divided-difference recursion) expresses this divided difference as a sum over paths where each linear factor of \(f\) either advances a node with coefficient one or stays at the current node. Exactly \(k\) factors stay; because the node offset equals the number of prior advances, the \(j\)-th stay at a row of length \(l\) contributes \(l-j+1\), with visited row lengths nondecreasing. Any negative factor must be preceded by a zero factor, so every positive product has each factor bounded by \(l(p-j+1)/p\). Summing over stays gives at most
\[
 \frac{(p)_k}{p^k}[x^k]\prod_i(1-\beta_i x)^{-1}
 \le (p)_k A_k(m/p),
\]
because \(\sum_i\beta_i^j\le mp^{j-1}\) in the logarithmic series and exponentiation preserves coefficientwise inequalities. That bound establishes the uncorrected case \(c=0\).

When \(c>0\), we have \(m<d_0p\). First empty any rows below the first \(d_0\) into the earliest unsaturated rows (taking from the last nonzero row first), then shift cells upward as far as possible within the first \(d_0\) rows while keeping every row of length at least \(h\). Each transfer between nodes \(x>y\) (with remaining nodes \(X\)) changes the divided difference by
\[
 (x+1-y)f[X,x+1,x,y,y-1],
\]
obtained by moving the two nodes in turn via the difference recursion. Because every legal move preserves distinct nonnegative integer nodes (with nondecreasing lengths \(t_i-i\ge0\) in increasing order), the same product rule makes this change nonnegative, while zero padding leaves the quotient unchanged. The resulting diagram has at most one intermediate row and at least \(c\) rows of length \(h\) among the first \(d_0\).

Allocating \(i\) stays to those \(c\) rows contributes \(A_i(c)(h)_i\), and bounding the remaining \(k-i\) stays as above with falling factors \((p-i)_{k-i}\) gives the formula~\eqref{tag:skew} with \(m\) in place of \(Z\). To relax \(m\) to \(Z\ge m\), put \(s_i=A_i(c)(h)_i/(p)_i\) for \(i\le h\) (zero thereafter). Direct multiplication yields \((i+1)s_{i+1}\le(ch/p+i)s_i\), and convolving with \(A_j((m-ch)/p)\) gives the same inequality with \(m/p\) in place of \(ch/p\) (splitting \(i+j\) between the two sequences), so the ratio to \(A_j(m/p)\) decreases with degree. Convolving both numerator and denominator with \(A_j((Z-m)/p)\) averages ratios at that and lower degrees, which can only increase the ratio at fixed degree and establishes the first bound in~\eqref{tag:price}. Substituting that bound into Lemma~\ref{tag:projection} yields the second inequality in~\eqref{tag:price}.
\end{proof}

\section{Deletion and the geometry of a pair}
\label{sec:deletion}

To estimate both the cut loss from splitting off rows and the tagged moment \(U_{p,k}\) from Section~\ref{sec:tags}, we must link how much principal permanents drop under single-label deletion to the pairwise correlations among the Gram vectors. In this section we relate the total deletion deficit \(\Delta(W)\) to the combined deletion-and-correlation cost \(D_a(W)\) (Proposition~\ref{sp:deletion}), and we establish a uniform spectral bound on the frame of labels with small deficit (Lemma~\ref{sp:strong}).

Let \(W\) be a list of \(N\) unit vectors \(v_i\) with Gram matrix \(A\), and write \(P_W=\per A\) with \(P_\varnothing=1\) and \(W-i=W\setminus\{i\}\). The deletion weights, total deficit, and frames
\[
 r_i=\frac{P_{W-i}}{P_W},\qquad \delta_i=1-r_i,\qquad
 \Delta(W)=\sum_{i\in W}\delta_i,\qquad
 F_W=\sum_{i\in W}v_iv_i^*,\qquad K_W=\sum_{i\in W} r_i v_iv_i^*
\]
are always evaluated on the current list \(W\). For \(a>0\), we compare \(\Delta(W)\) with the minimum cost of deleting labels and paying for squared off-diagonal correlations on the retained subset:
\[
 e_J=\|A[J]-I\|_F^2,\qquad
 D_a(W)=\min_{J\subseteq W}\bigl(N-|J|+a e_J\bigr),
\]
where \(e_J=\sum_{i,j\in J,\ i\ne j}|A_{ij}|^2\) counts ordered pairs. Restricting to a sublist can only decrease \(D_a\), and deleting \(j\) labels lowers \(D_a\) by at most \(j\) (by restricting a minimizing set or discarding the deleted labels). Whenever \(A\) is singular, keeping all labels forces \(e_W\ge1\), so \(D_a(W)\ge\min(1,a)\).

\begin{proposition}
\label{sp:deletion}
For every list,
\[
 \Delta(W)\ge .210 D_{.60}(W),\qquad
 D_{1.25}(W)\le 10\Delta(W).
\]
If \(\delta_i\le .10\) throughout \(J\), then \(e_J\le 8\sum_{i\in J}\delta_i\). If \(\delta_i\le .16\) throughout \(J\), retain its labels independently with probabilities \(z_i=(1+1.3\delta_i)(1-3.99\delta_i)\). The retained set \(U\) satisfies
\[
 \E e_U\le\sum_{i\in J}\epsilon_i,\qquad
 \epsilon_i=2\delta_i+1.69\delta_i^2(1-2\delta_i),\qquad
 1-z_i+1.25\epsilon_i\le6.25\delta_i .
\]
In particular \(\Delta(W)\ge .16 D_{1.25}(W)\).
\end{proposition}

The strategy is to project each deleted product of linear forms onto the subspace orthogonal to its missing direction; a signed lower bound on inner products of pairs of these projected quotients then pays for the correlations on the retained subset.

\subsection{Quotients and projections}
We first translate deletion deficits and pairwise correlations into quadratic-form quotients in the Fischer inner product (conjugate linear in the left argument). Write \(\ell_i(z)=v_i^{\mathsf T}z\), \(f=\prod_{i\in W}\ell_i/\sqrt{P_W}\), and \(f_i=f/\ell_i\). Applying the adjoint annihilators of one product of linear forms to another of the same degree pairs the forms over all bijections by the Leibniz rule, so their Fischer inner product equals the permanent of the cross Gram matrix; in particular, \(\|f\|^2=1\) and \(\|f_i\|^2=r_i\).

Working in coordinates with \(\ell_i\) as the first variable, let \(N_i\ge1\) denote the random degree of \(\ell_i\) in \(f\), weighted by the squared norms of the homogeneous components. The factorial ratios give \(r_i=\E(1/N_i)\le1\). Letting \(h_i\) be the degree-zero component of \(f_i\) in the same variable, we obtain
\[
 p_i=\|h_i\|^2=\Pr(N_i=1),\qquad 1-2\delta_i\le p_i\le1-\delta_i.
\]
Set \(t_i=v_i\otimes h_i\) and \(R_J=\sum_{i\in J}v_i\otimes f_i\). Product differentiation gives \(R_W=\nabla f\), so adjointness of multiplication and differentiation gives \(\langle R_J,R_W\rangle=|J|\), while \(\langle t_i,R_J\rangle=p_i\) for every \(i\in J\) because all other quotients contain \(\ell_i\). Moreover, scaling the off-diagonal blocks across the cut \((J,W\setminus J)\) by a real parameter \(s\) produces a permanent with nonnegative coefficients by the block expansion~\eqref{ex:block}; its derivative at \(s=1\) equals \(2P_W\operatorname{Re}\langle R_J,R_{W\setminus J}\rangle\) by permanent minors, yielding
\begin{equation}
\label{sp:cut}
 \|R_J\|^2\le |J|.
\end{equation}

We now analyze a single pair of distinct labels \(i,j\) with overlap \(t=|A_{ij}|\) and mean deficit \(l=(\delta_i+\delta_j)/2\). The projected cross term vanishes if \(t=0\), while \(t=1\) forces \(\delta_i,\delta_j\ge1/2\). For \(0<t<1\), define
\[
 C=-\operatorname{Re}\langle t_i,t_j\rangle/t^2 .
\]
Rephase the two forms to make their overlap real and equal to \(t\) (which multiplies all \(t_i\) by a common phase), and choose orthonormal coordinates in their plane so that the forms become \(\sqrt u X\pm\sqrt v Y\) with \(u=(1+t)/2\) and \(v=(1-t)/2\). Decompose \(f/(\ell_i\ell_j)\) by total degree \(d\) in that plane, treating all other variables as Hilbert-space coefficients. In the normalized monomial basis indexed by \(X\)-degree \(k\), let \(T\) measure the squared norm after multiplying by \(uX^2-vY^2\) (restoring both factors) and let \(W_0\) measure the mean squared norm after restoring either factor alone. Putting \(A_0=k+1\) and \(B_0=d-k+1\), the nonzero entries up to symmetry are
\begin{align*}
 T_{kk}&=u^2 A_0(A_0+1)+v^2 B_0(B_0+1),&
 (W_0)_{kk}&=uA_0+v B_0,\\
 T_{k,k+2}&=-uv\sqrt{A_0(A_0+1)(B_0-1)(B_0-2)},
\end{align*}
with \(T\succeq W_0\succ0\) because multiplying by a unit linear form cannot decrease squared norms.

To represent \(C\) on the same parity blocks, define the real matrix
\[
 Q_{kh}=(-1)^k(1-t^2)(d+1)t^d
 \sqrt{\binom dk\binom dh}\,v^{(k+h)/2}u^{d-(k+h)/2}.
\]
We claim that \((l,C)\) is a convex combination (weighted by the \(T\)-masses) of the pairs of quadratic-form quotients
\begin{equation}
\label{sp:pairquot}
 \left(\lambda,\frac{Q}{T}\right),\qquad \lambda=\frac{T-W_0}{T},
\end{equation}
where \(Q/T\) denotes \(\langle c,Qc\rangle/\langle c,Tc\rangle\) for a nonzero coefficient vector \(c\) (with the identity on the remaining variables). Indeed, projecting onto the perpendicular directions \((\mp\sqrt v,\sqrt u)\) evaluates the opposite form to \(\mp 2\sqrt{uv}\) (multiplied by \(\sqrt{d+1}\) in the normalized pure-power basis), evaluates the quotient with coefficients \(\sqrt{\binom dk}(\mp\sqrt v)^k(\sqrt u)^{d-k}\), and contributes \(t^{d+1}\) from the overlap of projected powers together with \(t\) from the outer vectors \(v_i,v_j\). Opposite parities cancel upon taking real parts (even for complex coefficients), giving \(Q\), whose even block is positive semidefinite and whose odd block has norm \((1-t^2)(d+1)t^d(1-t^d)/2\) by the binomial theorem.

\subsection{Bounds on the two quadratic form quotients}
To turn the quotient representation~\eqref{sp:pairquot} into linear lower bounds linking \(C\) and \(l\), we establish certified semidefinite inequalities between \(Q\), \(T\), and \(W_0\). For every finite polynomial check below, given a polynomial \(p\) of degree at most \(n\), we expand
\[
 (1+y)^n p\bigl((a+by)/(1+y)\bigr);
\]
nonnegativity of its coefficients proves \(p\ge0\) on \([a,b]\) (including endpoints by continuity). Dividing the \(k\)-th coefficient by \(\binom nk\) produces the Bernstein coefficients, whose extremes enclose the range of \(p\), and coefficientwise ratios enclose any ratio of same-degree polynomials with positive denominator coefficients, by taking weighted averages over \(0\le y<\infty\).

\begin{lemma}
\label{sp:lines}
Suppose \(l\le .210\) and \(t>0\). Then \(t<.70\) and
\[
 C+5.43l\ge1,\qquad C+Bl\ge g_B(t)\quad(B=4,7/5).
\]
For \(t\le .22\) use
\[
 g_B(t)=\frac{t(1+t)(1-t^2)+B(1-3t+4t^2)/2}{2(1-t+t^2)} .
\]
For \(t>.22\) the two values are respectively \(.795,.374\).
\end{lemma}
\begin{proof}
We record the certificate implemented in \code{Proof/cproof.py}. First we bound \(\lambda=(T-W_0)/T\) from below independently of the sign of \(Q\). To certify \(\lambda>\delta\), put \(x=v/u\) and \(1-\delta=r/s\), and compute the leading principal minors of \(s u^{-2}((1-\delta)T-W_0)\) in reverse order \(k=d-j\), separately by parity. The diagonal entry and squared off-diagonal toward \(j-2\) are
\begin{align*}
 &(r(A_0+1)-s)A_0-s(A_0+B_0)x+(r(B_0+1)-s)B_0 x^2,\\
 &r^2 A_0(A_0+1)j(j-1)x^2 .
\end{align*}
Positive leading minors (propagated via the tridiagonal recurrence, with \code{minors} clearing one squared denominator per step) certify positive definiteness by elimination with positive pivots. The check \code{high} confirms strictly positive coefficients for every leading minor in the ranges
\[
\begin{array}{c|c|c}
 d & x\ \text{(subdivision points included)} & \delta\\ \hline
 0,\ldots,9 & 0,\ 3/17 & .210\\
 10,\ldots,35 & 3/17,\ .2,\ .3,\ 1 & .305 .
\end{array}
\]

For the infinite degree tails, we prove \(T\succeq h W_0\) for \(d\ge d_0\) and \(x_0\le x\le1\) with parameters
\[
 (d_0,x_0,h,\theta)=(10,0,1.27,.5),\quad (36,3/17,1.4,.7).
\]
Using local variables \(A=A_0\), \(s=xB_0\), and \(a=1-\theta\), the diagonal and squared off-diagonal to \(k+2\) in \(u^{-2}(T-hW_0)\) are
\[
 D_k=A(A+1)+s(s+x)-h(1+x)(A+s),\qquad
 E_k^2=A(A+1)(s-x)(s-2x).
\]
Split each diagonal toward its present neighbors \(k+2\) and \(k-2\) via
\begin{align*}
 U_k&=\theta(s-x)(s-2x)+a(A+1/2)(s-3x/2),\\
 V_k&=\theta(A-1)(A-2)+a(A-3/2)(s+x/2).
\end{align*}
On every edge \((k,k+2)\), the terms multiplied by \(a\) in \(U_k\) and \(V_{k+2}\) coincide and dominate \(|E_k|\) by the arithmetic--geometric mean inequality, while the remaining two terms multiply to \(E_k^2\); hence \(U_k V_{k+2}\ge E_k^2\), making each \(2\times2\) edge block positive semidefinite.

At every interior index, the leftover diagonal equals
\[
 D_k-U_k-V_k=a(A-s)^2+bA+es+f,
\]
with \(b=a(1-h)(1+x)+\theta(4-h(1+x))\), \(e=a(1-h)(1+x)+\theta(4x-h(1+x))\), and \(f=3ax/2-2\theta(1+x^2)\). At fixed \(s\) this expression is concave in \(x\), and at each endpoint \code{tail} checks that its unconstrained minimum over \(s\), namely \((b+e)A+f-e^2/(4a)\), is positive at \(A=3\) and increasing in \(A\). At the upper boundary, \(k=d-1\) omits a nonnegative \(U_k\), while at \(k=d\) we have \(A\ge11\) and \(V_k\le .7 A^2+.75A\), so \(D_k-V_k\ge .3 A^2-(2h-.25)A-2h>0\). At the lower boundary of the second range, \(A\in\{1,2\}\) forces \(s\ge6\); adding back the omitted \(V_k=a(A-3/2)(s+x/2)\) yields a convex function of \(s\) whose value and \(s\)-derivative at \(s=6\) are checked positive at each endpoint in \(x\) by \code{tail}.

At the lower boundary of the first range, we group the first two indices of each parity, requiring for \(A\in\{1,2\}\) that
\[
 D_k>0,\qquad D_k(D_{k+2}-U_{k+2})-E_k^2>0.
\]
Substituting \(x=ws\) with \(w=1/B_0\le1/9\) (and using \(A+2,s-2x\) at index \(k+2\)) produces polynomials of degree at most three in \(w\). Setting \(w=y/[9(1+y)]\) and clearing \((1+y)^3\), \code{tail} recovers their coefficients by cubic interpolation at \(y=0,1,2,3\) and verifies positivity of each coefficient in \(s\) across five unit intervals up to \(s=5\) and in powers of \(s-5\) thereafter. Both infinite-range bounds follow.

Combining the finite and infinite checks yields \(\lambda>.210\) at every degree whenever \(t\ge .70\), ruling out \(t\ge .70\) by~\eqref{sp:pairquot}. When \(t\le .70\) and \(d\ge10\), we have \(T\succeq W_0\succeq(1+.15d)I\), so the odd-block norm and monotonicity of \(t^d(1-t^2)\) on \([0,.70]\) give
\[
 Q/T\ge -\frac{.51(d+1)(.70)^d}{2(1+.15d)}.
\]
Because the right side decreases in magnitude with \(d\), testing at \(d=10\) and \(d=36\) with the lower bounds \(\lambda>.305\) and \(\lambda\ge2/7\) certifies \(Q/T+4\lambda\ge1\) and \(Q/T+1.4\lambda\ge .381\). These inequalities suffice for all three claimed lines, since \code{scalar} bounds \(g_4\le1\) and \(g_{7/5}\le .381\) via coefficient ratios on the \(220\) subintervals of length \(.001\) in \([0,.22]\).

For the remaining low degrees \(0\le d\le9\), \code{low} verifies
\[
 Q+B(T-W_0)-g_B T\succeq0,\qquad g_{5.43}=1 .
\]
Congruence by \(\diag(\sqrt{\binom dk})\) removes all square roots (giving transformed off-diagonal \(-uv\binom dk(d-k)(d-k-1)\) for \(T\)). On \([0,.22]\) and \([.22,.70]\) (subdivided at hundredths where needed), \code{planes} clears the positive denominator of \(g_B\) and substitution denominators and checks every leading minor by determinant expansion. Except for the identically vanishing even singleton at \(d=1\) on \([0,.22]\) for \(B=4,7/5\), nonnegative coefficients with at least one positive entry certify strict positive definiteness on the interior and semidefiniteness at endpoints (including both values at the break \(t=.22\)). Averaging over degrees proves all inequalities of the lemma, with the hypothesis \(l\le .210\) used solely to exclude \(t\ge .70\).
\end{proof}

\subsection{Choosing the retained set}
We now deduce Proposition~\ref{sp:deletion} by pairing the pairwise lower bounds of Lemma~\ref{sp:lines} with a random retention rule on labels of small deficit.

\begin{proof}[Proof of Proposition~\ref{sp:deletion}]
On any subset \(J\subseteq W\), pick weights \(1\le w_i\le2\) and independent retention probabilities \(z_i\in[0,1]\). Whenever \(C\ge z_i z_j/(w_iw_j)\) holds on every nonorthogonal pair in \(J\), expanding \(\|\sum_{i\in J}w_i t_i-R_J\|^2\ge0\) and applying the cut norm bound~\eqref{sp:cut} yields
\begin{equation}
\label{sp:retained}
 \E e_U\le\sum_{i\in J}\bigl[1+(w_i^2-2w_i)p_i\bigr]
 \le\sum_{i\in J}\bigl[2\delta_i+(w_i-1)^2(1-2\delta_i)\bigr].
\end{equation}
When \(\delta_i\le .10\) on \(J\), Lemma~\ref{sp:lines} gives \(C\ge .457>1/4\), so taking \(w_i=1\) and \(z_i=1/2\) (where \(\E e_U=e_J/4\)) proves \(e_J\le 8\sum_{i\in J}\delta_i\); retaining all labels with \(\delta_i\le .10\) and discarding the rest then yields \(D_{1.25}(W)\le10\Delta(W)\). When \(\delta_i\le .16\) on \(J\), choosing \(w_i=1+1.3\delta_i\) and \(z_i=(1+1.3\delta_i)(1-3.99\delta_i)\) gives \(z_i z_j/(w_i w_j)\le(1-3.99l)^2\le1-5.43l\le C\), so~\eqref{sp:retained} yields the claimed \(\E e_U\) bound; because \(5.19+x(7.2995-4.225x)\le6.24976\) on \([0,.16]\), taking \(J=\{i:\delta_i\le .16\}\) proves \(1-z_i+1.25\epsilon_i\le6.25\delta_i\) and hence \(\Delta(W)\ge .16 D_{1.25}(W)\).

To establish the sharper bound \(\Delta(W)\ge .210 D_{.60}(W)\), set \(a=.60\), \(c=.210\), and \(J=\{i:\delta_i\le c\}\). For \(0\le x\le c\), define
\[
 P=a(1-2x),\quad Y=1+a-x/c,\quad S=\sqrt{PY},\quad
 q=2S-2P,\quad w=\sqrt{Y/P}.
\]
The ratio \(Y/P\) decreases on \([0,c]\) with \(1\le w\le\sqrt{1+1/a}\le\min(2,1/(2ac))\), and concavity of the geometric mean makes \(q\) concave and nonnegative. Direct differentiation gives
\begin{align*}
 (wq)'&=-(2-1/w)/c+2aw\le0,\\
 (q^2)''&=8P'(Y'+P'-2S')-8P S''\ge0,
\end{align*}
using \(Y'+P'-2S'=(w-1)(2a-1/(cw))\le0\).

We verify \(C\ge q(l)^2\) via Lemma~\ref{sp:lines}. On each subinterval of length \(.001\) in \([0,.22]\), let \(g,h\) be the lower coefficient ratios for \(g_4,g_{7/5}\) (and take the two constants \(.795,.374\) for \(t>.22\)), and set \(R(x)=\max(g-4x,h-1.4x)\). Convexity of \(q^2\) reduces \(q^2\le R\) on \([0,c]\) to the endpoints \(0,c\) and the interior intersection \(5(g-h)/13\) (when present), where \code{scalar} verifies
\[
 R\ge0,\qquad 64P^3Y\ge [4P(Y+P)-R]_+^2 ,
\]
establishing \(C\ge q(l)^2\).

Finally, put \(m=3.545\) and \(r=.052\), and set \((w_i,q_i)=(1,1-m\delta_i)\) if \(\delta_i\le r\) and \((w(\delta_i),q(\delta_i))\) otherwise. The checks \(4P(r)Y(r)\ge[2Y(r)-1]_+^2\) and \((1-mx+2P)^2\ge4PY\) on \([0,c]\) in \code{scalar} ensure \(z_i=w_i q_i\in[0,1]\) (by monotonicity of \(wq\) and \(q_i\le1-mx\)). If both labels lie in the second branch, concavity of \(q\) and the arithmetic--geometric mean give \(q_iq_j\le q(l)^2\le C\); otherwise \(l\le(r+c)/2\), giving \(q_iq_j\le(1-ml)^2\le1-5.43l\le C\). Hence~\eqref{sp:retained} applies. Including the deletion probability \(1-z_i\), the expected cost per label on the second branch is at most
\[
 1-wq+2ax+P(w-1)^2=1+2ax-q-q^2/(4P)=x/c,
\]
on the first branch it is at most \((m+2a)x\le x/c\), and outside \(J\) it is \(1\le x/c\). Taking the minimum over retained subsets proves \(\Delta(W)\ge c D_a(W)\).
\end{proof}

\subsection{The frame on labels of small deficit}
Before deriving logarithmic spectral bounds on \(K_W\) in the next section, we prove a constant spectral bound on the frame restricted to labels whose deletion deficit stays below \(d\in\{.16,.18,.20\}\). This bound will absorb the small-deficit contribution in Lemma~\ref{sp:terminal}.

\begin{lemma}
\label{sp:strong}
For \((d,J)=(.16,3.05),(.18,3.10),(.20,3.15)\) one has
\[
 \left\|\sum_i(1-\delta_i/d)_+v_iv_i^*\right\|\le J.
\]
\end{lemma}
\begin{proof}
Set \(d_i=(1-\delta_i/d)_+\), and restrict all matrices below to the indices with \(d_i>0\). For \(l=0,1,2\), let \(G_l\) be the Gram matrix of \(\ell_i^l h_i/\sqrt{l!}\), whose diagonal is \(p_i\). Because \(\ell_i h_i\) is the occupation-one projection of \(f\), projecting onto \(f\) gives \(G_1\succeq pp^*\); since entrywise products of Gram matrices are Gram matrices of tensor products, the combined matrix
\[
 H=G_0+\bar A\circ G_1+\bar A^{\circ2}\circ G_2
 \succeq \diag(p)\bar A\diag(p)
\]
dominates the weighted conjugate Gram matrix. We show that this three-term combination cancels the leading off-diagonal entries: with \(e_i=p_i-3d_i/J\),
\begin{equation}
\label{sp:off}
 |H_{ij}|\le |A_{ij}|^2\sqrt{p_i e_i p_j e_j}\quad(i\ne j).
\end{equation}

Rephasing \(v_i\) by a unimodular scalar \(\zeta_i\) multiplies each vector in \(G_l\) by the common product phase times \(\zeta_i^{l-1}\), so all three summands of \(H\) transform by the same diagonal unitary. For a fixed pair \((i,j)\), take real overlap \(t=|A_{ij}|\) and orthonormal plane coordinates \((X,Y)\) alongside the rotated axes \(X'=tX+\sqrt{1-t^2}Y\) and \(Y'=-\sqrt{1-t^2}X+tY\). In the plane-degree decomposition of \(h_i\) and \(h_j\), only degrees \(m\ge1\) appear (since the opposite factor remains), and in degree \(m\) they are normalized pure powers of \(Y\) and \(Y'\) tensored with coefficient vectors in the remaining variables. The coefficient of \(X^lY^m\) in \((X')^l(Y')^m\) is
\[
 \sum_a(-1)^a\binom la\binom ma(1-t^2)^a t^{l+m-2a},
\]
with matching factorial normalizations. Multiplying by \(t^l\) and summing over \(l=0,1,2\) yields \(t^2 R_m(t)\), where
\[
 R_1=3t^3,\qquad
 R_m=t^{m-2}\left[\binom{m-1}{2}+(1-m^2)t^2+\binom{m+2}{2}t^4\right]\quad(m\ge2),
\]
extending continuously to \(t=0\).

We bound the deficit mass of each plane degree \(m\). At \(m=1\), expanding the second factor along the first shows that the degree-\(2\) part of \(f\) has deficit \(t^2/(1+t^2)\) and occupation-one probability \((1-t^2)/(1+t^2)\) for either axis. For \(m\ge2\), the quotient calculation~\eqref{sp:pairquot} at degree \(m-1\) combines with the infinite-range bounds above and \code{Proof/frame_strong.py} (which runs \code{minors} on degrees \(1,\ldots,9\) over \(0\le x\le(1-t_0)/(1+t_0)\), subdividing \([0,1]\) into tenths for \(t_0=0\)) to give the lower bounds
\[
 \begin{array}{c|ccccc}
 t\ge &0&.49&.55&.58&.65\\ \hline
 \lambda\ge &.14&.16&.18&.188&.20
 \end{array}
\]
Because the pair mean satisfies \(l=(\delta_i+\delta_j)/2<d\le .20\), those lower bounds force \(t<.65\).

To certify~\eqref{sp:off} over \(t\in[0,.65]\), partition \([0,.65]\) into cells \([x,x+.01]\), set \(L_0=x^2/(1+x^2)\), let \(L\) be the applicable lower bound for \(m\ge2\), and let \(B_0,B_1\) bound \(|R_1|\) and \(\sup_{m\ge2}|R_m|\) on the cell (via Bernstein coefficients through \(m=29\); for \(m\ge30\), the bracket has magnitude at most \(2m^2\) and \(m^2(.65)^{m-2}\) decreases). Letting \(\omega\) be the mass of plane degree \(2\) in \(f\), we have \(l\ge\omega L_0+(1-\omega)L\). By Cauchy--Schwarz, the absolute inner products of coefficient vectors sum to at most \(\sqrt{p_i p_j}\); meanwhile, the \(m=1\) term contributes at most \(\omega(1-2L_0)\) and all \(m\ge2\) terms contribute at most \(1-\omega\) (since projection is contractive and removing the sole factor on occupation one is isometric).

On any interval \(l\in[u,v]\), we therefore start with \(B=\max(B_0,B_1)\) as an upper bound for \(|H_{ij}|/(t^2\sqrt{p_i p_j})\) (\(t>0\)) and tighten it (using \(\sqrt{p_i p_j}\ge1-2d\) and the \(\omega\)-bounds) to the minimum with
\[
 \begin{cases}
 B_0+(B_1-B_0)_+\dfrac{v-L_0}{(L-L_0)(1-2d)},& L_0<L,\\[6pt]
 B_1+(B_0-B_1)_+\dfrac{(1-2L_0)(v-L)}{(L_0-L)(1-2d)},& L_0>L ,
 \end{cases}
\]
retaining the initial bound when \(L_0=L\). Tiling \([0,d]\) by thousandths (clipping below at \(\min(L,L_0)\)), \code{verify} checks
\[
 B^2\le(a+bz)(a+b(2u-z)),\quad
 z=\min(d,2u),\quad a=1-3/J,\quad b=3/(Jd)-2 .
\]
Because \(e_i\ge a+b\delta_i\) with \(a,b>0\), lowering \(\delta_i+\delta_j\) to \(2u\) and minimizing the concave product at an endpoint shows that the right side is at most \(e_i e_j\), establishing the off-diagonal bound~\eqref{sp:off}.

Now let \(\lambda>0\) be the operator norm to be bounded (the zero case is trivial), and let \(x_i\) be the overlaps of a unit top eigenvector of the conjugate frame with \(\bar v_i\), so that \(\bar A\diag(d_i)x=\lambda x\) and \(\sum_i d_i|x_i|^2=\lambda\). Testing \(H\) on \(y_i=d_i x_i/p_i\) gives a lower bound of \(\lambda^2\), while applying~\eqref{sp:off}, \(2ab\le a^2+b^2\), and \(\sum_j d_j|A_{ij}|^2\le\lambda\) on the off-diagonal terms yields
\[
 \lambda^2\le 3\sum_i d_i^2|x_i|^2/p_i+
 \lambda\sum_i d_i|x_i|^2 e_i/p_i
 =\lambda^2+3(1-\lambda/J)\sum_i d_i^2|x_i|^2/p_i .
\]
Because the final sum is strictly positive, \(\lambda\le J\).
\end{proof}

\section{Spectral bounds by Gaussian translation}
\label{sp:spectral}

To control each transition of the label-exposure recursion in Section~\ref{sec:exposure}, we need simultaneous operator bounds on the deletion-weighted frame \(K_W\) by multiples of \(I\) and by multiples of \(Y_b(F_W)\), where \(Y_b(X)=X(bI+X)^{-1}\) for \(b>0\). In this section we obtain those bounds by translating a tilted complex Gaussian measure: we first derive an unweighted logarithmic cap on \(K_W\) (Lemma~\ref{sp:plain}), then refine it by retaining the relative-entropy remainder to incorporate deficit weights (Lemma~\ref{sp:projection}), and finally combine that weighted estimate with the small-deficit frame bound of Lemma~\ref{sp:strong} to compare \(K_W\) with \(Y_b(F_W)\) (Lemma~\ref{sp:terminal}).

\subsection{Translation of the tilted law}
We realize the Fischer squared norm of \(f\) as a tilted Gaussian measure on \(\C^N\) (containing the span of the \(N\ge1\) vectors), letting \(Z\) have density proportional to
\[
 e^{-\|Z\|^2}\prod_i |v_i^* Z|^2 .
\]
Under the product standard complex Gaussian law, polar integration makes distinct monomials orthogonal with squared norms equal to their multi-index factorials, so this law conjugates the Fischer norm. By homogeneity, \(\|Z\|^2\) follows a unit-scale gamma distribution of shape \(2N\). For each label \(i\), circular symmetry and fixed total degree make distinct powers of \(v_i^*Z\) orthogonal after integrating out the remaining coordinates, so \(|v_i^*Z|^2\) is distributed as a unit-scale gamma variable \(G_j\) of random shape \(j=N_i+1\ge2\); writing \(\E_i\) for this shape mixture, we have \(\E_i(1/(j-1))=r_i\).

Translating \(Z\) along a fixed unit vector \(w\) and rescaling to preserve \(\E\|Z\|^2=2N\) yields a nonnegative relative entropy. Put \(z_i=|v_i^*w|^2\), and define
\[
 a_j(x)=\E \log_+(x/G_j),\qquad A(t)=\sum_i\E_i a_j(t z_i),
\]
where \(\log_+ x=\max(0,\log x)\) with \(\log_+ 0=0\). Then the relative entropy of \((Z+\sqrt t\,w)/\sqrt{1+t/(2N)}\) with respect to the law of \(Z\) equals
\begin{equation}
\label{sp:entropy}
 \mathcal K(t)=2N\log(1+t/(2N))-A(t)\ge0 .
\end{equation}
Indeed, \(\E Z=0\) and \(\E\|Z\|^2=2N\) keep the quadratic term unchanged, while the real Jacobian and the \(N\) homogeneous factors each contribute \(N\log(1+t/(2N))\). For the subtracted term \(A(t)\), the power series of the logarithm on the unit disc gives circular mean \(\log\max(|a|^2,|b|^2)\) for \(\log|a+be^{i\theta}|^2\) (with equal nonzero moduli covered by dominated convergence via \(|1-re^{i\theta}|^2\ge1-\cos\theta\) for \(1/2\le r\le1\)); every logarithm is integrable because each hyperplane has measure zero. For any densities \(p,q\) with \(q>0\) almost everywhere, Jensen's inequality on \(qe^g/p\) under \(p\) gives the variational bound \(\int p\log(p/q)\ge\int p g-\log\int q e^g\), and setting \(g=0\) yields \(\mathcal K(t)\ge0\).

To extract a quadratic-form bound on \(K_W\) from~\eqref{sp:entropy}, we integrate \(A(t)/t^2\) in \(t\). For a positive parameter \(B\), define the scalar function (distinct from \(D_a(W)\))
\[
 D_j(x)=\frac{j-1}{x}\E\left[\left(\frac{x}{G_j}-1-(1+B)\log\frac{x}{G_j}\right)
 \mathbf 1_{G_j<x}\right],\qquad D_j(0)=0 ,
\]
which is continuous at zero by scaling the integration variable by \(x\). Integrating first for fixed \(G_j\) and applying Tonelli gives
\begin{equation}
\label{sp:integral}
 \int_0^T a_j(tz)\frac{dt}{t^2}
 =\frac B T a_j(Tz)+\frac{z}{j-1}D_j(Tz),\qquad
 \int_0^\infty a_j(tz)\frac{dt}{t^2}=\frac{z}{j-1}.
\end{equation}
Differentiating yields
\[
 \frac{x^2 D_j'(x)}{j-1}=(1+B)a_j(x)-B\Pr(G_j<x).
\]
Notice that \(a_j(x)/\Pr(G_j<x)\) equals the mean of \(-\log v\) under the density proportional to \(v^{j-1}e^{-xv}\) on \((0,1)\). Its \(x\)-derivative is the covariance of \(-\log v\) with \(-v\) (positive), and its increment from \(j\) to \(j+1\) is the covariance with \(v\) divided by \(\E v\) (negative), as seen by pairing independent copies. Thus \(a_j(x)/\Pr(G_j<x)\) increases with \(x\) and decreases with \(j\); in particular, \(D_j\) attains its maximum on any compact interval at an endpoint, and \([D_j]_+\) is nondecreasing.

Suppose \(0<T\le2N\) and \(h_i\in[0,1]\) satisfy \(D_j(Tz_i)\le h_i\) for every shape \(j\ge2\). Subtracting \(\sum_i h_i r_i z_i\) from the full integral in~\eqref{sp:integral}, applying~\eqref{sp:integral} on \([0,T]\), inserting~\eqref{sp:entropy} and integrating by parts on \([T,2N]\), and bounding \(A(t)\le A(2N)+N\log(t/(2N))\) for \(t>2N\) (since \(A\) is \(N\)-Lipschitz in \(\log t\)) yields, with \(u=T/(2N)\) and \(f_0(u)=\log(1+u)/u\),
\begin{align}
 \sum_i(1-h_i)r_i z_i
 &\le \log(N/T)+1/2+(1+u+B)f_0(u)-\mathcal R(T),\label{sp:project}\\
 \mathcal R(T)&=\frac{B\mathcal K(T)}T+\int_T^{2N}\mathcal K(t)\frac{dt}{t^2}
 +\frac{\mathcal K(2N)}{2N}.\notag
\end{align}

Choosing \(T\) so that \(D_2(T)=0\) and dropping the nonnegative remainder \(\mathcal R(T)\) immediately gives our first spectral bound on \(K_W\).

\begin{lemma}
\label{sp:plain}
For \(N\ge1\), \(K_W\preceq(\log N+2.166)I\).
\end{lemma}
\begin{proof}
When \(N\le3\), the trace bound \(\tr K_W\le N\) suffices. For \(N\ge4\), set \(T=7/2\) and \(B=(T-1+e^{-T})/a_2(T)-1\), so that \(D_2(T)=0\) by direct integration. Because \(a_j(x)/(xa'_j(x))=a_j(x)/\Pr(G_j<x)\) increases in \(x\) and decreases in \(j\), integrating logarithmic derivatives gives
\[
 a_j(tz)\le a_j(Tz)a_2(t)/a_2(T),\qquad 0<t\le T,\quad 0\le z\le1
\]
(with \(z=0\) trivial), so the identity~\eqref{sp:integral} forces \(D_j(Tz)\le0\). Taking \(h_i=0\) in~\eqref{sp:project}, we have \(B>1.8\) and \(1.5+B-\log T<2.166\), certified in \code{Verification/Paper_I/Supplement_II/spectral.py} via partial sums through \(40,41\) of the alternating series for \(e^{-T}\) and
\begin{equation}
\label{sp:aseries}
 a_j(x)=\sum_{k\ge0}\frac{(-1)^k x^{k+j}}{k!(j-1)!(k+j)^2}
\end{equation}
(obtained by termwise integration, with terms strictly decreasing beyond the truncation indices), together with twenty terms of \(2\operatorname{arctanh}((T-1)/(T+1))\) for a lower bound on \(\log T\). Finally, integrating \(\log(1+u)\le u\) gives \((1+u)f_0(u)\le1+u/2\), while \(B(1-f_0(u))\ge1.8u(1/2-u/3)\ge u/2\) for \(u\le7/16\); dropping \(\mathcal R(T)\) finishes the proof.
\end{proof}

\subsection{Using the loss in the entropy inequality}
Keeping the entropy remainder \(\mathcal R(T)\) in~\eqref{sp:project} lowers the additive constant \(2.166\) substantially once we downweight labels with large deletion deficit \(\delta_i\).

\begin{lemma}
\label{sp:projection}
Let \(N\ge120\). For the triples \((d,\alpha,C)\) below,
\begin{equation}
\label{sp:weighted}
 \sum_i r_i\min\left(1,\frac{1+\alpha d}{1+\alpha\delta_i}\right)v_i v_i^*
 \preceq(\log N+C)I .
\end{equation}
For \(d=0\) the first group of pairs is given in thousandths,
\[
\begin{array}{c|rrrrrrrrrrrrr}
 1000\alpha&8&14&20&28&40&55&75&100&130&165&210&270&300\\
 1000C&2147&2121&2096&2065&2022&1973&1915&1851&1783&1715&1639&1554&1516
\end{array}
\]
and the remaining pairs for \(d=0\) in hundredths,
\[
\begin{array}{c|rrrrrrrrrrr}
 100\alpha&35&40&45&50&55&60&65&70&75&80&85\\
 100C&146&141&137&133&129&126&123&120&117&115&113\\ \hline
 100\alpha&90&95&100&110&120&130&140&150&175&200\\
 100C&111&109&107&103&100&98&95&93&88&84
\end{array}
\]
For \(d>0\) use the following values of \(100C\),
\[
\begin{array}{c|rrrrrrrrrr}
 100\alpha&35&40&45&50&55&60&65&70&75&80\\ \hline
 d=.16&161&158&155&153&151&150&149&148&148&147\\
 d=.18&163&160&158&156&155&154&153&153&153&153\\
 d=.20&165&163&161&159&158&157&157&157&157&157
\end{array}
\]
\end{lemma}
\begin{proof}
Fix \(B=7/4\) and \(M=23/2\). We first show that across all shapes \(j\ge2\) on \([0,M]\),
\begin{equation}
\label{sp:gammas}
 D_j\le[D_2]_+ .
\end{equation}
The scalar checks below certify
\[
 D_2(2.90)<0,\quad D_3(8)<0,\quad \max(0,D_3(M))<D_2(8),
\]
so the endpoint-maximum property immediately yields~\eqref{sp:gammas} for \(j=3\). For \(j\ge4\), the integrand for \(D_j\) equals that of \(D_3\) multiplied by \(y^{j-3}/(j-2)!\) at gamma variable \(y\), which is positive for \(y<x/r_*\) and negative on \((x/r_*,x)\), where \(r_*>1\) solves \(r-1=(1+B)\log r\). Strict convexity of the difference and its negative value at \(M/2\) force \(x/r_*<2\), so replacing the increasing factor \(y^{j-3}/(j-2)!\) by its value at the sign change (at most \(2^{j-3}/(j-2)!\le1\)) bounds \(D_j\le D_3\) and completes~\eqref{sp:gammas}.

Now put \(h_i=\alpha(\delta_i-d)_+/(1+\alpha\delta_i)\) and choose the largest \(T\in[0,M]\) such that \([D_2(Tz_i)]_+\le h_i\) for every label \(i\). Then \(T\ge2.90\), so~\eqref{sp:project} applies. Since \(u=T/(2N)\le23/480\), the bound \(f_0(u)\le1-u/2+u^2/3\) implies \((1+u+B)f_0(u)\le1+B\), reducing the constant in~\eqref{sp:project} to
\[
 13/4-\log T-\mathcal R(T).
\]
If \(T=M\), dropping \(\mathcal R(M)\) suffices. Otherwise, taking a sequence of violations approaching \(T\) from above yields a witness label \(i\) with \(x=Tz_i>2.90\), \(D=D_2(x)=h_i\ge0\), and
\begin{equation}
\label{sp:ri}
 r_i\ge 1-\frac{d+D/\alpha}{1-D}
\end{equation}
(using \(\delta_i\le d\) when \(h_i=0\)). That witness label produces a definite lower bound on \(\mathcal K(t)\).

Rotate the \(i\)-th coordinate so that the translation is real and positive. Integrating out the imaginary part leaves the shape-\(j\) real marginal density
\[
 \pi^{-1/2} e^{-y^2}\sum_{k=0}^{j-1}y^{2k}c_{j-1-k}/k!,\qquad
 c_m=\binom{2m}{m}/4^m .
\]
Because \(c_{m+1}/c_m=(2m+1)/(2m+2)\) gives \(c_m\ge1/(m+1)\) by induction, the constant and quadratic terms dominate the shape-\(2\) density divided by \(j-1\). The original probability of \([0,h]\) is therefore at least \(r_i H(h)\), where
\[
 H(h)=\pi^{-1/2}\int_0^h(y^2+1/2)e^{-y^2}\,dy .
\]
For \(t\ge sT\) (\(s\ge1\)), monotonicity in \(t\) places the new center at least at \(a_s=\sqrt{sx/(1+sM/240)}\) with scale at most one. For \(1/2<\theta<1\), define
\[
 p=1/2+r_i H((1-\theta)a_s),\qquad q=1/2-r_i H(\theta a_s).
\]
On the disjoint half-lines \([\theta a_s,\infty)\) and \((-\infty,(1-\theta)a_s]\), the translated probabilities are at least \(p\) and at most \(q\), while the original probabilities are at most \(q\) and at least \(p\). Setting \(g=\log(p/q)\) on the first half-line, \(-\log(p/q)\) on the second, and \(0\) elsewhere gives \(\E_{\rm old}e^g\le1\), so the variational entropy bound yields
\[
 \mathcal K(t)\ge \E_{\rm new} g\ge (p-q)\log(p/q),
\]
which increases in \(p\) and decreases in \(q\).

Evaluating the best lower bound \(k_s\) across \(\theta=.55,.60,\ldots,.95\) at each \(s\in\{1,5/4,3/2,2,11/4,4,6,10,16\}\) (noting \(16M\le2N\)) and applying \(k_s\) on \([sT,s_{\rm next}T]\) (with the final bound also at \(2N\)) gives
\[
 \mathcal R(T)\ge Y/T,\qquad
 Y=B k_1+\sum_s(1/s-1/s_{\rm next})k_s,
\]
taking zero as the last reciprocal. Over \(T\ge x\), the expression \(13/4-\log T-Y/T\) is maximized at \(T=\max(x,Y)\), and lower bounds on \(x\) and \(Y\) only increase that maximum.

The rational certificate \code{Proof/frame_projection.py} verifies all constants as follows. Using integration, \code{bounds} evaluates
\[
 xD_2=x-1+e^{-x}-(1+B)a_2,\qquad
 xD_3=x-2+(x+2)e^{-x}-2(1+B)a_3
\]
at \(x\le11.5\), bracketing~\eqref{sp:aseries} by partial sums through \(71,72\) and bounding the positive exponential tail after degree \(71\) by twice its first omitted term. For \(H\), differentiation gives
\[
 H(h)=\frac{he^{-h^2}}{\sqrt\pi}
 \left(\frac12+\sum_{k\ge1}\frac{(2h^2)^k}{(2k+1)!!}\right),
\]
where \code{gaussian} rounds the numerator series through \(47\) down and the exponential denominator through \(62\) up on scale \(10^{22}\) (one extra copy of the last denominator term covers the tail for \(h\le3.5\) since \(12.25/63<1/5\)), using \(.564189<1/\sqrt\pi\) (from \(\pi<355/113\) via five and two terms of \(\pi=16\arctan(1/5)-4\arctan(1/239)\)). For logarithms, \code{log_lo} performs binary range reduction using \(.6931471805<\log 2\) (seventeen terms of \(2\operatorname{arctanh}(1/3)\)) followed by four downward-rounded terms on the residual ratio.

Across the \(860\) subintervals of length \(.01\) in \([2.90,11.50]\), \code{check} evaluates \([D_2]_+\) at the right endpoint and the displacement at the left endpoint, rounds \(D/(1-D)\) upward on scale \(10^{10}\), subtracts upward bounds in~\eqref{sp:ri}, and clips the lower bound at zero. Integer square roots, downward rounding to thousandths, and truncation at \(3.5\) lower the arguments of \(H\), making the computed \(p\) a lower bound and \(q\) an upper bound. Rounding each contribution to \(Y\) down on scale \(10^{10}\) and rounding the logarithm and quotient down yields valid upper bounds matching every table entry (including \(T=M\)).
\end{proof}

Combining the weighted spectral cap of Lemma~\ref{sp:projection} with the small-deficit frame bound of Lemma~\ref{sp:strong} now converts both into our target operator inequality \(K_W\preceq(\lambda+b)Y_b(F_W)\).

\begin{lemma}
\label{sp:terminal}
Let \(b>0\). For any row of Lemma~\ref{sp:projection} take \(N\ge120\), and for \(d>0\) take the corresponding \(J\) of Lemma~\ref{sp:strong} or a larger one. For \(d=0\) put \(J=0\). One may also take \((d,\alpha,C,J)=(0,0,2.166,0)\) at any \(N\ge1\). If \(\lambda>0\) satisfies
\[
 b/\lambda\ge\alpha,\qquad
 \lambda^2-(\log N+C-bd)\lambda-bdJ\ge0 ,
\]
then \(K_W\preceq(\lambda+b)Y_b(F_W)\).
\end{lemma}
\begin{proof}
Set \(\beta=b/\lambda\ge\alpha\); raising \(\alpha\) to \(\beta\) only decreases the left side of~\eqref{sp:weighted}. Because
\[
 \frac{(1+\beta d)r_i}{1+\beta\delta_i}
 \le r_i\min\left(1,\frac{1+\beta d}{1+\beta\delta_i}\right)
 +\beta(d-\delta_i)_+ ,
\]
combining Lemma~\ref{sp:projection} with Lemma~\ref{sp:strong} and the quadratic inequality on \(\lambda\) yields
\[
 \sum_i\frac{r_i v_iv_i^*}{1+\beta\delta_i}\preceq\lambda I .
\]
Write \(V=(v_i)_{i\in W}\), \(D=\diag(r_i)\), and \(F=VV^*\). Reversing the order of the Gram product and clearing the diagonal denominators \(1+\beta\delta_i\) gives \(D^{1/2}(V^*V+bI)D^{1/2}\preceq(\lambda+b)I\). On the range of \(F\), the operator \(V^*F^{-1}V\) is a projection (by direct multiplication), so \(D^{1/2}V^*(I+bF^{-1})VD^{1/2}\preceq(\lambda+b)I\). Reversing the product once more yields \(K_W\preceq(\lambda+b)Y_b(F)\) on the range of \(F\), and both sides vanish on its orthogonal complement.
\end{proof}

Because \(Y_b(X)=I-b(bI+X)^{-1}\) is operator monotone, we may always replace \(F_W\) on the right side of Lemma~\ref{sp:terminal} by any larger frame. Given a uniform upper bound \(L\ge\log N+2.166\), the routines \code{terminal} and \code{terminal_frame} in \code{Proof/frame_projection.py} substitute \(L-2.166\) for \(\log N\); for \(d>0\), rounding the square root in the positive quadratic root upward to units of \(10^{-7}\) before checking \(b\ge\alpha\lambda\) only strengthens the test (with the default \(J=3.4\) admissible for \(d=.16\)). The small-\(\alpha\) rows in the first table apply both to Lemma~\ref{sp:terminal} and directly to~\eqref{sp:weighted}.

\section{Trace estimates after removing one label}
\label{sec:trace}

Every marked transition in the label-exposure recursion of Section~\ref{sec:exposure} produces the deletion-weighted trace mean \(H_b\) defined below. To keep the criterion~\eqref{main:criterion} balanced near zero deletion cost (where both \(F\) and the cut loss \(s\) must vanish linearly), we need to bound \(bNH_b\) directly by the deletion cost \(D_a(W)\). In this section we first bound the gap between the unweighted mean \(U_b\) and \(H_b\) (Lemma~\ref{sp:gain}), then control the contribution of discarded labels by smoothing the tilted Gaussian law solely along those labels (Lemma~\ref{sp:score}), and finally combine the two into the linear trace bound \(bNH_b\le C_{a,b}D_a(W)\) (Proposition~\ref{sp:trace}).

For \(b>0\) and \(N>0\), define
\[
 G_i=v_i^*Y_b(F_{W-i})v_i,\qquad
 U_b=\frac1N\sum_{i\in W}G_i,\qquad
 H_b=\frac1N\sum_{i\in W}r_iG_i .
\]
Smoothing the tilted law along the discarded subset retains the original deletion weights \(r_i\) of the full list even when the discarded sublist is much smaller than \(W\).

\begin{lemma}
\label{sp:gain}
For \(b\ge4\), \(c_b=1+(1+1/b)^2\),
\[
 U_b-H_b\ge \frac{.16}{c_b}(U_b-.12/b)_+ .
\]
The factor may be decreased to \(.0688\) for \(b\ge7\), or to \(.043\) for all \(b\ge4\).
\end{lemma}
\begin{proof}
Write \(g=Y_b\) and \(a_i=v_i^*g(F_W)v_i\). Rank-one inversion expresses \(G_i=((b+1)a_i-1)/(b-1+a_i)\), which is increasing and concave for \(a_i\ge g(1)\) with value \(0\) and slope \((1+1/b)^2\) at \(g(1)\). For any split \(W=J\sqcup(W\setminus J)\), set \(A_0=F_J\), \(T=F_{W\setminus J}\), and \(S=(I+A_0/b)^{-1}\). Conjugating \((bI+A_0+T)^{-1}\) by \((bI+A_0)^{1/2}\) and applying \((1+x)^{-1}\ge1-x\) (\(x>-1\)) yields the operator tangent bound
\[
 g(A_0+T)\preceq g(A_0)+STS/b .
\]
Tracing the extra term against \(A_0\) costs at most \(\tr[Tg(A_0)]\le\sum_{i\notin J}G_i\) by monotonicity. Meanwhile, for the eigenvalues \(x\) of \(A[J]\) (zeros included), subtracting the tangent of \(xg(x)\) at \(x=1\) leaves the remainder
\[
 \frac{(x-1)^2}{b(1+1/b)^2(1+x/b)} .
\]
Because \(\sum(x-1)=0\), summing over all labels and using the tangent of \(G_i\) at \(g(1)\) gives
\[
 \sum_i G_i\le e_J/b+c_b\sum_{i\notin J} G_i .
\]

Now apply this inequality to the random retained set \(U\) of Proposition~\ref{sp:deletion} on an arbitrary subset of labels satisfying \(\delta_i\le .16\). Taking expectations and optimizing the eligible subset label by label yields
\[
 \sum_i G_i\le\sum_i \min\bigl(c_bG_i,\ \epsilon_i/b+c_b(1-z_i)G_i\bigr),
\]
where the second branch is available only when \(\delta_i\le .16\). Subtracting \((c_b/.16)\delta_i G_i\) from each summand on the right leaves a nonpositive value for ineligible labels; for eligible labels, \(1-z_i\le6.25\delta_i\) gives the two linear branches opposite weak slopes in \(G_i\), so their minimum peaks at their intersection \(\epsilon_i(1-6.25\delta_i)/(bz_i)\). Expanding \(.12z_i-\epsilon_i(1-6.25\delta_i)\) in \(x=\delta_i\) yields
\[
 .12-2.3228x+10.18756x^2+13.9425x^3-21.125x^4 ,
\]
whose second derivative exceeds \(20\) on \([0,.16]\) while its value at \(x=.1\) exceeds \(.001\) with absolute slope below \(.05\), making its quadratic lower bound strictly positive and hence \(\epsilon_i(1-6.25\delta_i)/(bz_i)\le .12/b\). Summing over \(i\) and using \(G_i\ge0\) completes the proof.
\end{proof}

\subsection{Smoothing in a subspace}
To bound the discarded-label contribution in Proposition~\ref{sp:trace} while keeping the full-list deletion weights \(r_i\), we add Gaussian noise solely in the subspace spanned by a subset \(B\subseteq W\) and evaluate the entropy production via a score test function.

\begin{lemma}
\label{sp:score}
For \(B\subseteq W\), put \(T=F_B,\ x_i=v_i^*Tv_i\) and \(g_L(y)=2Ly/(L+y)\). For each row below,
\begin{equation}
\label{sp:scorebound}
 \sum_{i\in B} r_i\bigl(g_L(x_i-1)+\rho\bigr)\le |B|V .
\end{equation}
The intermediate parameters \(u,\gamma,\ell,\alpha\) specify the scalar certificate.
\[
 \begin{array}{rr|rrrr|r}
 L&\rho&u&\gamma&\ell&\alpha&V\\ \hline
 10&0&.37437&10.76550&.31507&.06632&4.687\\
 10&3&.53285&10.63334&.47769&.11561&7.018\\
 14&2&.33868&15.61609&.44339&.10604&6.505\\
 14&3&.36737&15.47036&.48271&.10312&7.270\\
 20&2&.30039&19.04149&.36988&.07712&6.970\\
 20&3&.33393&18.45759&.44942&.10787&7.650
 \end{array}
\]
\end{lemma}
\begin{proof}
We may assume \(B\ne\varnothing\). To the random vector \(Z\) under the full tilted law of Section~\ref{sp:spectral}, add independent centered circular complex Gaussian noise of covariance \(tuT\) (\(0\le t\le1\)), writing \(p_t\) for the resulting density and \(\mathcal H(p)=-\int p\log p\) for differential entropy. For an independent unit exponential \(Y\), we have \(\Pr(Y/G_j>s)=(1+s)^{-j}\), so
\[
 \phi_j(v)=\E\log_+(vY/G_j)
 =\int_0^v s^{j-1}(1+s)^{-j}\,ds
 =\sum_{d\ge j}\frac1d\left(\frac{v}{1+v}\right)^d .
\]
In the relative entropy of \(p_1\) with respect to \(p_0\), the quadratic cost is \(u\tr T=u|B|\), and the circular average of~\eqref{sp:entropy} evaluates the logarithmic factor changes; dropping the nonnegative translation terms on \(W\setminus B\) yields
\begin{equation}
\label{sp:noise}
 \sum_{i\in B}\E_i\phi_j(ux_i)+\mathcal H(p_1)-\mathcal H(p_0)\le u|B|.
\end{equation}

Writing \(\partial_v\) for the Wirtinger derivative along a complex direction \(v\) (so \(\partial_v\overline\partial_v\) for unit \(v\) is one quarter of the real planar Laplacian), we express the entropy gain through the heat-flow identity
\begin{equation}
\label{sp:heat}
 \mathcal H(p_1)-\mathcal H(p_0)=
 u\int_0^1\sum_{i\in B}\E_{p_t}|\partial_{v_i}\log p_t|^2\,dt .
\end{equation}
To verify~\eqref{sp:heat} even when \(T\) is singular, condition on coordinates orthogonal to the range of \(T\). On almost every fiber, the initial conditional density is a normalized nonzero polynomial times a Gaussian and the added noise is nondegenerate. Completing the square and integrating Gaussian moments shows that each convolution remains a polynomial times a Gaussian with coefficients continuous in \(t\in[0,1]\); dominated convergence via \(|x\log x|\le C(\sqrt x+x^2)\) makes the conditional entropy continuous at \(t=0\).

On any compact subinterval of \((0,1]\), integrating the Gaussian kernel over a ball of positive initial mass gives a lower bound \(c e^{-C\|z\|^2}\) on the conditional density (so its logarithm has at most quadratic growth while its derivatives carry polynomial-times-Gaussian bounds), and conditional Jensen makes the squared logarithmic derivative integrable because the score of the convolution is the conditional mean of the kernel score. Differentiating the kernel yields \(\partial_t p_t=u\sum_{i\in B}\partial_{v_i}\overline\partial_{v_i}p_t\) on each fiber; differentiating entropy and integrating by parts with a smooth cutoff produces the integrand in~\eqref{sp:heat}. Integrating in \(t\) on each fiber (passing to \(t=0\) by monotone convergence of the nonnegative integrand), noting that joint and orthogonal marginal entropies at the endpoints are finite by polynomial-Gaussian domination, and applying the entropy chain rule and Tonelli establishes~\eqref{sp:heat} (since conditional normalization leaves derivatives along smoothed directions unchanged).

We now lower-bound the Fisher integrand using a single test function across all shapes. Fix \(i\in B\), set \(v=tux_i\), and normalize the scalar coordinate to \(z=v_i^*Z_t/\sqrt{1+v}\), where \(Z_t\sim p_t\). Conditioned on the initial coordinate \(z_0\), adding the Gaussian noise yields Laplace transform
\[
 (1+sv/(1+v))^{-1}\exp\bigl(-s|z_0|^2/(1+v+sv)\bigr),
\]
and averaging over \(|z_0|^2=G_j\) produces the marginal transform
\[
 \E e^{-s|z|^2}=
 \frac{(1+sv/(1+v))^{j-1}}{(1+s)^j},
\]
which is the transform of a unit-scale gamma variable of random shape \(1+\operatorname{Bin}(j-1,1/(1+v))\) (a marginal identity valid after averaging over fibers).

Introduce the test function \(B_0(z)=\ell z e^{-\alpha|z|^2}\). Expanding \(\E_{p_t}|\sqrt{1+v}\,\partial_{v_i}\log p_t+\overline{B_0(z)}|^2\ge0\) and integrating the cross term by parts gives
\[
 (1+v)\E_{p_t}|\partial_{v_i}\log p_t|^2
 \ge \E_{p_t}\bigl[2\operatorname{Re}\partial_z B_0(z)-|B_0(z)|^2\bigr],
\]
a linear functional of the marginal law. Because \(\partial_z B_0=\ell(1-\alpha|z|^2)e^{-\alpha|z|^2}\), its expectation on each gamma shape \(d\ge1\) equals
\[
 s_d=\frac{2\ell(1-(d-1)\alpha)}{(1+\alpha)^{d+1}}
       -\frac{\ell^2 d}{(1+2\alpha)^{d+1}} .
\]

Put \(h=\min_{d\ge1}s_d\), \(m=j-1\), and \(y=ux/(1+ux)\), and change variables to \(w=tux/(1+tux)\) in the time integral. Extracting \(h\), integrating the zero-success term directly, and using the differentiation identity
\[
 \int_0^y\binom md(1-w)^{d-1}w^{m-d}\,dw
 =\Pr(\operatorname{Bin}(m,1-y)<d)/d
\]
for \(1\le d\le m\), we obtain \(\mathcal H(p_1)-\mathcal H(p_0)\ge\sum_{i\in B}\E_i I_j(x_i)\), where
\begin{align}
 xI_j(x)&=\int_0^y\frac{\E s_{1+\operatorname{Bin}(m,1-w)}}{1-w}\,dw\notag\\
 &=h\log(1+ux)+(s_1-h)\phi_j(ux)\notag\\
 &\quad+\sum_{d=1}^{m}\frac{s_{d+1}-h}{d}
        \Pr(\operatorname{Bin}(m,1-y)<d).\label{sp:integrated}
\end{align}
Averaging over the initial shapes recovers \(r_i\) on the left of~\eqref{sp:scorebound} and combines with~\eqref{sp:noise}, so it suffices to verify the scalar inequality
\begin{equation}
\label{sp:scalartest}
 \frac{g_L(x-1)+\rho}{j-1}
 \le V-\gamma u+\gamma\bigl(\phi_j(ux)+I_j(x)\bigr),
 \qquad x\ge1,\quad j\ge2.
\end{equation}

The rational checker \code{Proof/score_rows.py} certifies~\eqref{sp:scalartest} across all six parameter rows as follows. First, the minimum over \(d\le500\) is negative and bounds all \(s_d\) from below, since
\[
 s_d\ge -(2\ell\alpha+\ell^2)d/(1+\alpha)^{d+1},
\]
whose right side increases for \(d\ge500\) (as \(500\alpha>1\)) and is checked against the minimum at \(d=500\). Next, bisect \([u/(1+u),1]\) in \(y\). By monotonicity in \(y\), the left endpoint yields lower bounds on \(\phi_j\) and on every nonnegative cumulative term in~\eqref{sp:integrated}, with powers through degree \(220\), gains \(s_1-h\) and \((s_{d+1}-h)/d\), binomial masses (via \(P_{m,k}=yP_{m-1,k}+(1-y)P_{m-1,k-1}\), \(P_{0,0}=1\)), and products rounded down on scale \(2^{64}\).

For the negative term \(h\log(1+ux)/x\), truncating
\[
 \frac{\log(1+ux)}x=u\left(1-\sum_{d\ge1}\frac{y^d}{d(d+1)}\right)
\]
at degree \(220\) and rounding the subtracted terms down at the left endpoint yields an upper multiplier on \(h<0\), while the right endpoint supplies an upper \(g_L(x-1)\) and a lower \(1/x\) on the nonnegative terms (taking limiting values at \(y=1\)). Shapes \(j=2,\ldots,96\) are tested individually; at \(j=97\), dropping all positive terms from \(\phi_j\) and~\eqref{sp:integrated} and keeping denominator \(96\) on the left covers every \(j\ge97\) because the numerator is nonnegative. The bisection accepts a cell only if every shape passes or both halves pass, failing if any unresolved cell shrinks to width \(10^{-9}\); all six rows pass across the full domain.
\end{proof}

\subsection{The trace in terms of deletion cost}
Combining the subspace score bounds of Lemma~\ref{sp:score} with an operator-square completion on any partition \(W=J\sqcup B\) yields our linear bound on \(bNH_b\) in terms of the deletion cost \(D_a(W)\).

\begin{proposition}
\label{sp:trace}
For \(a=.60,1.25\) and \(4\le b\le18\),
\[
 b N H_b\le C_{a,b} D_a(W).
\]
At integer arguments \(1000 C_{a,b}\) is given by the two rows indexed by \(a\),
\[
 \begin{array}{c|rrrrrrrr}
 b&4&5&6&7&8&9&10&11\\ \hline
 .60&2783&3097&3354&3567&3747&3902&4036&4153\\
 1.25&2609&2881&3101&3282&3433&3563&3675&3772\\ \hline
 b&12&13&14&15&16&17&18\\ \hline
 .60&4257&4349&4432&4510&4591&4668&4740\\
 1.25&3865&3957&4040&4115&4184&4248&4309
 \end{array}
\]
and \(C_{a,b}/b\) is interpolated linearly between consecutive integers. In particular \(bNH_b\le4.309D_{1.25}(W)\) for \(0<b\le18\).
\end{proposition}
\begin{proof}
Fix an integer \(b\in\{4,\ldots,18\}\) and abbreviate \(C=C_{a,b}\). For any partition \(W=J\sqcup B\), set
\[
 A_0=F_J,\qquad T=F_B,\qquad K=\sum_{i\in B}r_i v_iv_i^*,\qquad
 R=A_0-I,\qquad d=|B| .
\]
Because \(A_0\) and \(A[J]\) share the same nonzero spectrum, \(\tr(R+R^2)=\tr[A_0(A_0-I)]=e_J\). Put \(e=e_J\), \(l=b+1\), \(Y(X)=lX(lI+X)^{-1}\), and \(S=(I+T/l)^{-1}\). Setting \(m_i=v_i^*(bI+A_0+T)^{-1}v_i\le1/l\), rank-one inversion yields
\[
 bG_i=b-\frac{b^2m_i}{1-m_i}
 \le \theta^2 v_i^*Y(T+R)v_i+bl(1-\theta)^2 ,
\]
with nonnegative slack \((l\theta\sqrt{1-m_i}-b/\sqrt{1-m_i})^2\). Take \(\theta=1\) on \(J\) (raising the weights there to one, since the quadratic forms are nonnegative), and take a common \(0<\theta\le1\) on \(B\) with \(q=\theta^2\) and \(d_0=bl(1-\theta)^2\). Because \(lI+T+R=bI+F_W\succ0\), the operator tangent \(Y(T+R)\preceq Y(T)+SRS\) remains valid for indefinite \(R\) (via \((1+x)^{-1}\ge1-x\) for \(x>-1\)), giving
\[
 bNH_b\le\tr\bigl((A_0+qK)(Y(T)+SRS)\bigr)+d_0\tr K .
\]

To separate the correlation error \(R\) from the discarded-label frame \(T\), define \(D=I-S^2\), \(Z=Y(T)-D=(I-S)(bI-S)\), \(E=qSKS\), and \(U=TS^2\), so that \(D,Z\succeq0\) and \(0\preceq E\preceq U\). Because \(2(\tr R^2 S^2-\tr RSRS)=\|[R,S]\|_F^2\ge0\), expanding the preceding bound yields
\[
 bNH_b\le e+\tr Y(T)+q\tr[KY(T)]+d_0\tr K
 +\tr[R(Z+E)]-\tr R^2 D .
\]
Replacing \(R\) by its positive part \(Q=R_+\) in the last two terms only increases the right side, and the Gram spectrum gives \(\tr Q^2\le e\). Setting \(M=aC I-S^2\succ0\) (as \(aC>1\)), writing \(D=M-(aC-1)I\), using \(\tr Q^2 M\ge\tr[(M^{1/4}QM^{1/4})^2]\) by the same commutator identity, and completing the square yields
\begin{equation}
\label{sp:square}
 \tr[Q(Z+E)]-\tr Q^2 D
 \le (aC-1)e+\tfrac14\tr\bigl[(M^{-1/4}(Z+E)M^{-1/4})^2\bigr].
\end{equation}
In the term quadratic in \(E\), replacing one factor \(E\) by \(U\) only increases the trace (tracing \(U-E\succeq0\) against \(M^{-1/2}EM^{-1/2}\succeq0\)), leaving every factor except \(K\) as a function of \(T\).

For \(t\ge0\) and \(s=l/(l+t)\), introduce the spectral functions
\[
 j(t)=s+\frac{s(1-s)(b-s)^2}{4l(aC-s^2)},\qquad
 k(t)=\frac{s^2(1-s)(2b+(b-1)s)}{4(aC-s^2)} ,
\]
so that \(Tj(T)=Y(T)+Z^2/(4M)\) and \(k(T)=S^2(2Z+U)/(4M)\). Substituting \(E=qSKS\) into the remaining linear terms of~\eqref{sp:square} gives
\[
 bNH_b\le aC e+\tr[(T-K)j(T)]+
 \tr\bigl[K(j(T)+qk(T)+qY(T)+d_0 I)\bigr].
\]

Index the six rows of Lemma~\ref{sp:score} by \(i=1,\ldots,6\) in order. The certificate supplies parameters \(u,w,m_1,\ldots,m_6\) (with \(w,m_i\ge0\)) such that for all \(t\ge0\),
\begin{align}
 j(t)&\le u,\notag\\
 j(t)+qk(t)+qY(t)+d_0
 &\le u+w+\sum_i m_i\bigl(g_{L_i}(t-1)+\rho_i\bigr),\label{sp:tracecert}\\
 u+w+\sum_i m_i V_i&\le C.\notag
\end{align}
Applying the first two inequalities to \(T-K\succeq0\) and \(K\succeq0\), and using concavity of \(g_{L_i}\) on \([-1,\infty)\) via scalar Jensen in the spectral measure of \(T\) at each label \(j\in B\), we obtain
\[
 \tr\bigl[K(g_{L_i}(T-I)+\rho_i I)\bigr]
 \le\sum_{j\in B} r_j\bigl(g_{L_i}(x_j-1)+\rho_i\bigr)\le d V_i .
\]
Because \(\tr K\le\tr T=d\), combining these bounds gives \(bNH_b\le C(d+ae)\); minimizing over the split \(W=J\sqcup B\) proves \(bNH_b\le C_{a,b}D_a(W)\).

The certificate \code{Proof/trace_fix.json} is indexed by \(100a\) and then \(b=4,\ldots,18\), storing the integers
\[
 (10^3 C,10^4\theta,10^4u,10^4w,10^6 m_1,\ldots,10^6m_6),
\]
verified by \code{Proof/trace_fix.py}. After checking signs, \(aC>1\), and \(0<\theta\le1\), the script substitutes \(t=l(1-s)/s\) into~\eqref{sp:tracecert}: \(j\) and \(k\) share denominator \(4l(aC-s^2)>0\), while \(g_{L_i}(t-1)\) has numerator \(2L_i(l-(b+2)s)\) and denominator \(l(1-s)+(L_i-1)s>0\). Clearing these positive factors reduces~\eqref{sp:tracecert} to polynomial nonnegativity on \([0,1]\). Expressing \(p(s)=\sum_{j=0}^n p_j s^j\) in the Bernstein basis with coefficients \(\sum_{j\le k}p_j\binom{k}{j}/\binom{n}{j}\), \code{positive} clears the common denominator and bisects via successive adjacent sums (scaled by \(2^n\) per bisection, corresponding to \(s/2\) and \((1+s)/2\)), requiring nonnegative coefficients at every leaf by depth \(18\).

Finally, because \(t/(b+t)\) is convex in \(b>0\) for every \(t\ge0\), linear interpolation of \(C_{a,b}/b\) between consecutive integers is valid. The same spectral representation makes \(bNH_b\) nondecreasing in \(b\), so the bound at \(b=18\) yields \(bNH_b\le4.309D_{1.25}(W)\) for all \(0<b\le18\) (and likewise \(bNH_b\le C_{a,4}D_a(W)\) for \(0<b<4\)).
\end{proof}

\section{Exposing the fresh labels}\label{sec:exposure}

For \(B\subseteq[n]\) let \(V_B\) have columns \(v_i\), \(i\in B\), and set
\[
 f_B(X)=\langle g_B,X^{\otimes |B|}g_B\rangle=\per(V_B^*XV_B).
\]
Our state at time \(j\) and degree \(i\) is
\begin{equation}\label{exp:state}
 \E_{|B|=j}\frac{P_W}{P}[t^i] f_B(I+tY_b(F_W)),\qquad W=B^c,\qquad N=n-j .
\end{equation}
The metric parameter \(b\) may depend on \(i\). Initially the only entry is one. An exposure that raises \(i\) is called a mark. We give bounds on the two transitions and the final conversion to \(U_{p,k}\).

\subsection{Bordering the permanent}
At the destination parameter \(b\) abbreviate \(F=F_W\), \(Y=Y_b(F)\), \(Y_l=Y_b(F-v_lv_l^*)\). Expose a uniform \(l\in W\). The weight changes by \(r_l\). We have the coefficientwise bound
\begin{align}
 f_{B\cup\{l\}}(I+tY_l)
 &\le_{\rm coeff}(1+t v_l^*Y_lv_l) f_B(I+tY)\nonumber\\
 &\quad + D f_B(I+tY)[(I+tY_l)v_lv_l^*(I+tY_l)] . \label{exp:border}
\end{align}
Indeed \(Y_l\preceq Y\) by inverse monotonicity. Increase the old principal block of the linear coefficient of the bordered Gram matrix by \(V_B^*(Y-Y_l)V_B\). Expanding the permanent as a symmetric tensor expectation proves coefficientwise monotonicity under this positive addition. In the enlarged permanent, permutations fixing the border give the first summand. Choosing the incoming and outgoing indices for the border gives exactly the cofactor expansion of the differential. For any positive semidefinite direction the coefficients of this differential are nonnegative by tensor expansion. Thus an upper bound in semidefinite order on any summed direction suffices, even for an indefinite direction.

\begin{lemma}[Three directions]\label{exp:mixed}
Write \(K=K_W\preceq\Lambda I\), \(K\preceq MY\), and
\[
 \sum_l r_l (I+tY_l)v_lv_l^*(I+tY_l)=K+tL_1+t^2L_2.
\]
If \(M\ge\Lambda(2+1/b)^2/4\), then \(L_1\preceq C Y\) with \(C=\Lambda+\sqrt{\Lambda M}\). Always \(L_2\preceq(\Lambda+1/b)Y\). More precisely if \(\sum_l r_lv_lv_l^*/(1+e\delta_l)\preceq\lambda_e I\), \(e>0\), then
\begin{equation}\label{exp:young}
 L_2\preceq T_eY^2+A_eY(I-Y),\qquad
 T_e=(1+e)\lambda_e,\qquad A_e=(1+1/e)/b .
\end{equation}
\end{lemma}
\begin{proof}
Rank-one inversion gives
\[
 Y_lv_l=Yv_l-\alpha_l(I-Y)v_l,\qquad
 \alpha_l=v_l^*(bI+F-v_lv_l^*)^{-1}v_l\in[0,1/b].
\]
On the range of \(F\) conjugate by \((MY)^{-1/2}\). Denote the transform of \(K\) by \(D\) and the transform with \(b\alpha_l\) inserted in each summand by \(E\). Then \(0\preceq E\preceq D\preceq I\), so \(E=D^{1/2}GD^{1/2}\) with \(0\preceq G\preceq I\), using the inverse on the support. Also \(\|Y^{1/2}D^{1/2}\|\le s=\sqrt{\Lambda/M}\). The row operator \([Y^{1/2},D^{1/2}]\) has squared norm at most \(1+s\) by its two-by-two block Gram matrix. The transform of \(L_1\) is
\[
 Y(D+E/b)+(D+E/b)Y-2E/b .
\]
On a vector \(x\) the first two terms are at most \(2s\|Y^{1/2}x\|\|(I+G/b)D^{1/2}x\|\). Apply \(2uv\le u^2+v^2\) and \(G^2\preceq G\). This gives an upper bound
\[
 s(Y+D)+[s(2/b+1/b^2)-2/b]E\preceq s(1+s)I .
\]
Undoing the conjugation proves the mixed estimate. The enlargement of \(M\) needed here affects only this estimate.

For the square of \(u-v\) use the matrix upper bound \((1+\tau)uu^*+(1+1/\tau)vv^*\), with \(u=Yv_l\), \(v=\alpha_l(I-Y)v_l\). For \(\tau=r_l/(1+1/e-r_l)\), the two coefficients after multiplication by \(r_l\) are \((1+e)r_l/(1+e\delta_l)\) and \(1+1/e\). Now \((I-Y)F(I-Y)=bY(I-Y)\), proving \eqref{exp:young}. Taking instead \(\tau=1/(b\Lambda)\) and using \(r_l\le1\) on the second square gives the unweighted bound.
\end{proof}

\subsection{A varying metric}
An unmarked step keeps the parameter fixed. Its multiplier is at most
\begin{equation}\label{exp:unmark}
 \bar r_W+\frac{\Lambda(j-i)+Ci}{N},\qquad
 \bar r_W=N^{-1}\sum_{l\in W} r_l .
\end{equation}
Indeed differentiation in \(I\) counts the \(j-i\) identity factors, and differentiation in \(Y\) with one extra power of \(t\) counts the \(i\) marked factors. Use a uniform upper bound for \(\bar r_W\), at most one. For a mark the scalar part is at most \(H_b(W)=N^{-1}\sum_l r_lv_l^*Y_lv_l\). The term \(t^2L_2\) in the differential replaces one \(Y\) and supplies two powers of \(t\).

Suppose the source parameter is \(b'\ge b\). Put \(r=b'/b-1\). In an eigenbasis of \(F\) the degree \(i\) coefficient at the destination parameter is a nonnegative sum of monomials in \(i\) eigenvalues \(y\) of \(Y\), allowing repetitions. Zero monomials also vanish in the commuting differential majorant \eqref{exp:young}. For a nonzero product let \(\sigma\) be the mean of \(1-y\) over its factors. The sum of replacements divided by this product is \(i[T_e(1-\sigma)+A_e\sigma]\). Each source eigenvalue divided by the corresponding destination eigenvalue is \(1/(1+r(1-y))\). The product of ratios is at least \((1+r\sigma)^{-i}\) by arithmetic-geometric means. Average in the normalized \emph{destination} monomial weights and put \(s=\E\sigma\). The derivative bound is affine in \(s\), and the ratio is bounded below by \((1+rs)^{-i}\) by Jensen. When the destination coefficient is zero both terms vanish.

Fix a smallest desired final degree \(k_0\). Retain only paths with \(j-i\le p-k_0\) and put
\[
 J_i=\min(p-1,p-k_0+i),\qquad M_i=n-J_i .
\]
Before a mark we have \(N\ge M_i\). If \(H_i\) bounds \(H_b(W)\), a mark at degree zero costs at most \(H_0\). Otherwise a multiplier is
\begin{equation}\label{exp:mark}
 \sup_{0\le s\le1}\left(H_i+\frac{i}{M_i}\min_e\{T_e(1-s)+A_e s\}\right)(1+rs)^i .
\end{equation}
The minimum is over any nonempty finite set of proved rows. At a fixed order we can upper bound this expression by taking the minimum \emph{after} the supremum. For one row write \(D=T_e-A_e\). If \(D\le0\) take \(s=1\). For \(D>0,r=0\) take zero. Otherwise the derivative has the sign of \(r(M_iH_i+iT_e)-D-(i+1)rDs\), so take its zero clipped to \([0,1]\).

\subsection{Terminal contraction}
For fixed \(B\) of size \(p\), order \(k\) distinct deletions from \(T=B^c\). Each product of ratios telescopes to \(P_{T\setminus I}/P_T\). In the sum of ordered tensor products of \(v_lv_l^*\), compression to symmetric tensors gives \(|g_I\rangle\langle g_I|\) per set, since all \(k!\) orders give identical compression. If at depth \(i\) every residual list satisfies
\[
 K_W\preceq Q_iY_b(F_W)\preceq Q_iY_b(F_T)
\]
at the final parameter, sum backwards in the positive tensor order, replacing one factor at a time. Pair with \(\rho_k(B)\) and use
\[
 [t^k]f_B(I+tY_b(F_T))=\binom pk\tr(\rho_k(B)Y_b(F_T)^{\otimes k}).
\]
Thus \(\binom pk U_{p,k}\) is at most \eqref{exp:state} at \((p,k)\) times \(\prod_{i<k}Q_i\). The trace estimates are needed only before completing \(B\). The terminal frame estimates are needed also on the shorter lists.

Equivalently, sum the products of the unmarked bounds over words of length \(p\) with \(k\) marks, and divide by \(\binom pk\). Multiply by the product of the \(k\) mark bounds and the terminal factors. Indeed each position has the two transitions just proved and the mark bounds depend only on the count of earlier marks. This gives the bound on \(U_{p,k}\) used below. At a fixed metric scaled by \(M\), replacing \(Y\) by \(MY\) multiplies the degree \(i\) state by \(M^i\), hence multiplies each mark by \(M\) and divides each terminal factor by \(M\).

\subsection{Interpolation in the order}\label{exp:interpolation}
Let \(a\le n\le z\), with parameters and \(p,k_0\) fixed. Suppose the trace substitutions are nonnegative linear combinations of \(1,1/(n-j),n/(n-j)\) with fixed \(j\ge0\), allowing sums over \(j\). Use a constant scalar term in \eqref{exp:unmark} and constants for the terminal frames. Then the resulting upper price in \eqref{tag:price}, with a fixed skew correction, is bounded by the larger of its two endpoint values. The same holds for any fixed nonnegative combination of these prices.

Indeed all three functions are log convex in \(\log n\), and this property passes to products, sums by H\"older, and suprema. For \eqref{exp:mark} the minimum at fixed \(s\) is independent of \(n\), so use this formula \emph{before} interchanging the extrema. In \(T_{p,k}\), \(k\ge2\), cancel one \(m\) and pair the other with \(1/(m-1)\) to give \(1+1/(n-p-1)\). The remaining numerator factors are proportional to \(n+(i-1)p\), \(i\ge1\). All factors therefore have the claimed property. Rounding upwards and interchanging extrema are safe at the endpoints. A different signed comparison at each endpoint would not justify interpolation of their minimum.

\section{How much is lost at a cut?}\label{sec:transfer}

Let \(q\) be the shortest row of the maximizing diagram. All leading merges after the first have nonnegative gain. Indeed the current first length \(B\) is at least \(p+L\), the next length \(L'\le L\), and the height is at most \(L'\). The factors of \(E_k\) are at most \(1+(L'-2)/(p+1)<2\), whereas those in the product bound for \(Z_k\) are at least two. Consequently \(R\le d_{(n-q,q)}/P\le1\) when the first merge leaves at least two rows. In our range \(n/p>2\), so this is automatic.

\begin{lemma}[Transfer]\label{tr:transfer}
Let \(q_i=\E_{|B|=i}P_BP_{B^c}/P\). If \(a\le n\), \(p/a\le .175\), and the two factors below are positive, then for every \(1\le j\le q\)
\begin{equation}\label{tr:factor}
 1-R\ge \tau(a,p)(1-q_j),\qquad
 \tau(a,p)=\left(1-1.3(p/a)^3\right)
 \left(1-\frac{1.3(p+.5)^3}{3a^2}\right).
\end{equation}
In particular \(1-R\ge 2.10\,\tau(a,p)v\) for \(v=D_{.60}([n])/(10n)\).
\end{lemma}
\begin{proof}
For a two-row diagram \((s,i)\), \(s=n-i\ge i\), take
\[
 E_k=\binom{n-2}k\bigg/\binom sk,\qquad Z_k=\binom{2n-i-1}k .
\]
The latter follows from \eqref{ex:blockavg} with \(g=i,c=1\), since all old columns have height one. Any \(\eta_i\in[0,1]\) bounding \((E_k-1)/(Z_k-1)\) at the positive even levels gives \(d_{(s,i)}/P\le q_i+\eta_i(1-q_i)\) by the mass inequalities, since \(b_0=q_i\). The permutation module on \(i\)-subsets contains exactly \((n-l,l)\), \(0\le l\le i\), once each by Pieri. Subtract the module for \(i-1\) and use the split normalization. Then \(q_i\) is the mean of \(d_{(s,i)}/P\) and \(q_{i-1}\) with respective weights \(1-i/(n-i+1)\) and \(i/(n-i+1)\). Hence
\begin{equation}\label{tr:pieri}
 1-q_i\ge(1-q_{i-1})/(1+y_i),\qquad y_i=(n+1-2i)\eta_i/i .
\end{equation}
For \(x=i/n\le.175\), \(E_k\le(1+x/(1-2x))^k\) and \(Z_k\ge(2/x-2)^k\) by comparing factors. For \(1\le u<w\), \((u^k-1)/(w^k-1)\) decreases in \(k\) by geometric summation. At \(k=2\) the resulting bound divided by \(x^3\) is
\[
 \frac{2/(1-2x)+x/(1-2x)^2}{(2-2x)^2-x^2}\le1.3
\]
by monotonicity and the right endpoint. Use \(\eta_i=1.3x^3\). Iterating \eqref{tr:pieri} from \(j\) to \(q\), use \(\prod(1+y_i)^{-1}\ge1-\sum y_i\) and \(\sum_{i=1}^q i^2\le(q+.5)^3/3\), then the factor \(1-\eta_q\). For \(j=1\) use \(1-q_1=\Delta([n])/n\) and Proposition~\ref{sp:deletion}.
\end{proof}

\subsection{Shortening several blocks}
The following finite version permits many cuts of different sizes to be compared with blocks of a single size \(r\).
\begin{lemma}\label{tr:short}
On a list of size \(m\le1380\), if \(3\le r\le\min(i,m-i)\), then
\[
 1-q_i\ge \rho(1-q_r),\qquad \rho=1-\frac9{80r},
\]
where the averages use this list.
\end{lemma}
\begin{proof}
Take \(i\le m/2\) by symmetry. For each step \(r<i\le690\) of \eqref{tr:pieri}, first put \(s=i\). The bound \(\eta_i\le.7/i^2\) is checked at \(k=2\) and also \(k=4\) if \(i=4\), by
\[
 10i^2\left(\binom{2i-2}k-\binom ik\right)
 \le7\binom ik\left(\binom{3i-1}k-1\right).
\]
For \(i\ge5\) and \(k\ge4\), check the stronger \(E_k/Z_k\le.7/i^2\) at \(4,i\). The successive ratio \((2i-2-k)(k+1)/((i-k)(3i-1-k))\) increases, so the endpoints suffice. These are the integer tests in \code{ordered_cut.verify_two_rows}.

For fixed \(i,k\), expanding \(E_k=\prod_{j<k}(1+(i-2)/(s-j))\) shows that \(s(E_k-1)\) decreases in \(s\). Also \((Z_k-1)/(2s+i)^2\) increases, by factoring \((2s+i)^k\) from \(Z_k\). Thus at \(s=m-i\)
\[
 \eta_i\le\frac{.7}{i^2}\frac{i}{s}\left(\frac{3i}{2s+i}\right)^2,\qquad
 y_i\le\frac{6.3(1-3x/4)(1+x)^2}{(2+x)^2m^2}\le\frac{1.8}{m^2},\qquad x=i/s .
\]
Here \(i\ge4\) and the last polynomial slack is \(.9-.675x+4.95x^2+4.725x^3\ge0\). Sum the errors, using \(1.8(m/2-r)/m^2\le9/(80r)\).
\end{proof}

In a uniform partition into blocks, condition on all blocks except the first and one selected block. The lemma permits that block to be shortened to \(r\) with weight \(\rho\) and absorbed into the first otherwise, in an upper bound on the mean permanent product. Indeed the union of the two blocks is fixed and its split is uniform. Both resulting partitions are uniform at their new sizes. Since the first block only grows, this procedure can be repeated independently for each remaining block of size at least \(r\) when the first also has size at least \(r\).

\subsection{Successive choices between merging and splitting}\label{tr:choices}
Suppose \(j\) untouched rows remain after a leading group of length \(B\). The longest of those rows has length \(L\). The leading group is either a single row (\(B\ge L\)) or a merged group (\(B\ge2L\)). The untouched rows are an original suffix, each of length at least \(H\), so on \(a\le n\le z\)
\begin{equation}\label{tr:area}
 j(p-L)\le Hp-a,\qquad L\ge \max\{H,p-\lfloor(Hp-a)/j\rfloor\}.
\end{equation}
With \(c=j+L-H\) the first \(H\) columns of the suffix have common height \(j\). Using this plateau in the equal-height comparison and the upper bound \(j\) on all heights in the product comparison gives
\begin{align}
 E_k&=\binom{B+L-2}k\bigg/\binom Bk,\nonumber\\
 Z_k^*&=\max\left\{\binom{c+2B+L-2}k\bigg/\binom{c+k-1}k,\
 \binom{2B+2L+j-2-k}k\bigg/\binom{j+L-1}k\right\}. \label{tr:levels}
\end{align}
Indeed the plateau starts at denominator \(c\). With \(l\) eligible positions there, \eqref{ex:blockavg} supplies the first \(l\) factors of the progression with denominators \(c,c+1,\ldots\). Each preceding eligible position contributes at least \(1+(2B+L-k-1)/c\), enough for all remaining factors. The quotient \(e_k=(E_k-1)/(Z_k^*-1)\) decreases with \(B\) by inspection of the factors. Take a common upper bound \(e\in[0,1]\) at positive even levels. Comparing coefficients gives the next merged diagram with weight \(e\) and the uniform split into a permanent on the leading group and the remaining immanant with weight \(1-e\). The odd terms are favorable and the split has coefficient one on each mass. The same rounded-up \(e\le1\) must be used on both branches.

\begin{example}
Let \(n=236,\ p=19,\ H=13\). The bounding rectangle has only eleven missing cells. At \(j=7\), admitting \(L=k=14\) in the single-row comparison gives \(25753864/23504901>1\), although it would require at least 35 missing cells. Equation~\eqref{tr:area} forces \(L\ge18\). Maximizing the quotient from \eqref{tr:levels} at \(B=L\) over \(L=18,19\) and even \(2\le k\le L\) now gives \(8815845716/19243386011<.459\). Thus at least \(.541\) of the comparison can use the split.
\end{example}

\subsection{Allowing an error at high levels}
For a single row we can use a smaller \(e\) by allowing errors only at even \(k\ge K\). Let \(b_{j,k}\) bound \(e_k\) over all eligible lengths at \(B=L\). If \(e_k>e\), the uncovered positive coefficient is
\[
 E_k-1-e(Z_k^*-1)=(1-e/e_k)(E_k-1)
 \le(1-e/b_{j,k})E_k .
\]
We show how to pay for this term in the normalization of the original problem.

Fix the history of earlier block \emph{sizes}, leaving the labels unrevealed. Let \(W\) be the remaining list and \(m=|W|-B\) for this paragraph. Multiply the local \(E_k u_k\) by \(P_W\), the permanent factors of earlier blocks and \(1/P\), then take expectation over the history. An upper bound is
\begin{equation}\label{tr:paid}
 T_{B,k}(m)\,\frac{\binom mk}{\binom{n-B}k}\,U_{B,k}([n]).
\end{equation}
In fact use Lemma~\ref{tag:cost} without a skew correction. The permanent of the local complement of the fresh and tagged sets times all earlier permanent factors is at most the permanent on the entire complement by the block inequality. The disjoint fresh and tagged sets are marginally uniform on the full list and the tag sum is unaveraged, giving the count ratio. In particular we need no flag estimate conditional on the particular \(W\).

After canceling \((m)_k\), the factor before \(U\) in \eqref{tr:paid} is \(1/(k!)^3\) times the product over \(0\le i<k\) of
\[
 \frac{(2B-2-i)(B-i)^2}{3B-k-1-i}\cdot\frac{(m/B+i)^2}{n-B-i}.
\]
Replace \(m/B\) by \(j\), then increase \(B\) to \(p\) and decrease \(n\) to \(a\). The first quotient increases by logarithmic differentiation, since its denominator dominates each linear numerator factor. The resulting bound is \(T_{p,k}(jp)\binom{jp}k/\binom{a-p}k\).

To estimate \(U_{B,k}([n])\) use the length \(p\) computation with \(k_0=k\), unmarked scalar one, and uniform bounds for the marks and terminal factors. Insert \(p-B\) unmarked positions uniformly into a uniform word of length \(B\) with \(k\) marks. The resulting word is uniform since every output has \(\binom{p-k}{B-k}\) reverse choices. At fixed mark count each old unmarked multiplier increases weakly with its position, and each new one is at least one. Before mark \(i+1\) there are at least \(a-p+k-i\) labels left. Thus the longer calculation with these lower denominators and uniform trace bounds dominates the required average. No choice of split or merge in this argument can depend on seeing the labels.

\section{A comparison on the full list}\label{sec:flag}

We now extract a restriction on the geometry of the Gram vectors from the hypothesis \(d_\lambda>P\). The restriction will hold on the \emph{original} list. We will apply it to shorter lists only after accounting for the deleted labels.

Write \(V=(v_l)_{l=1}^n\), \(F=VV^*\), \(A=V^*V\), and \(x_l=v_l^*Fv_l=\sum_j|A_{lj}|^2\ge1\). Pad the vectors to dimension \(n\). Write \(m_i=\lambda_i\), \(w_i=m_i/n\), \(d_j=\lambda'_j\), and \(\mu=n/p\). Recall the shape restriction
\[
 \mu\le H\le\sqrt n\le p,\qquad m_H\ge H .
\]
Throughout the section, a standard complex Gaussian has density \(\pi^{-1}e^{-|z|^2}\). All logarithms are natural. Put
\[
 T(s)=\log(s!)-s\log s+s,\qquad J_\lambda=\sum_{i=1}^H T(m_i)-T(n),\qquad \phi(x)=x-\log(1+x).
\]

\subsection{The flag measure}

For a standard Gaussian \(H\times n\) matrix \(G\), with rows \(g_i^*\), form
\[
 C(G)=\sum_{\mathcal S}\prod_{j=1}^p|\det(G_{[d_j]}V_{S_j})|^2 .
\]
Here \(\mathcal S=(S_1,\ldots,S_p)\) partitions the indexed labels into ordered parts of sizes \(d_j\). Equal heights and repeated vectors give no symmetry factors.

\begin{lemma}\label{fl:identity}
We have \(\E C(G)=n!d_\lambda\).
\end{lemma}
\begin{proof}
Index slots by the boxes of the diagram. Write \(R_0,C_0\) for the row and column permutation subgroups, \(B_R=\sum_{\pi\in R_0}\pi\), \(B_C=\sum_{\pi\in C_0}\operatorname{sgn}(\pi)\pi\). For any assignment of the labels to slots, with tensor \(v\), the determinant product before squaring is the contraction of \(B_Cv\) against the tensor having \(g_i\) in each slot of row \(i\). Pairing the Gaussian factors row by row gives \(\langle v,B_CB_RB_Cv\rangle\) after taking the expectation of the square modulus. Each ordered partition of the labels occurs \(|C_0|\) times among the \(n!\) assignments.

Only type \(\lambda\) can support \(B_RB_C\). Indeed, successive horizontal strips of sizes \(m_1,m_2,\ldots\) imply that the type dominates \(\lambda\), since the first \(i\) strips lie in the first \(i\) rows. Vertical strips of sizes \(d_1,d_2,\ldots\) give the reverse dominance by transposition. These are precisely the two necessary conditions by Pieri. As the row and column groups intersect trivially, the identity coefficient of \(B_RB_C\) is one. Taking the regular trace gives \(\tr_\lambda B_RB_C=n!/f^\lambda\). By cyclicity and \(B_C^2=|C_0| B_C\), the conjugacy average of \(B_CB_RB_C\) is \(|C_0|n!/(f^\lambda)^2\) times the central \(\lambda\)-projector. The latter projector has expectation \((f^\lambda)^2d_\lambda/n!\) on \(v\) by the character formula. Multiplying by \(n!/|C_0|\) gives the result.
\end{proof}

Tilt the Gaussian law by \(C/\E C\) to obtain \(\nu\). Given \(G\), choose \(\mathcal S\) with probabilities proportional to the summands. Given \(\mathcal S\), the density relative to the original Gaussian is proportional to a squared polynomial modulus. The polynomial is homogeneous of degree \(m_i\) in row \(i\), and has degree at most \(p\) in any one ambient direction across all rows, by rank-one variation of each determinant.

We use repeatedly the following facts about tilts by sums of squared holomorphic polynomial moduli. They are preserved by unitary coordinate change, conditioning on some coordinates, and integration over some coordinates, the last by monomial orthogonality. After integration of coordinate phases, the squared radii are a mixture of independent unit-scale gamma variables with shapes one plus the monomial powers. In particular every second moment matrix dominates the identity, since one can choose any first coordinate. Define
\[
 R_i=\E_\nu g_i g_i^*-I,\quad R_*=\sum_iR_i,\quad R_w=\sum_iw_iR_i,\quad
 D_0=\sum_i\phi(R_i),\quad y_l=v_l^*R_wv_l,\quad c_l=1+y_l .
\]
Then \(R_i\succeq0,\ \tr R_i=m_i,\ R_*\preceq pI,\ R_w\preceq(p/\mu)I\). By comparison with the product of centered Gaussians of covariances \(I+R_i\), the entropy of \(\nu\) relative to the original Gaussian is at least \(\tr D_0\). Indeed, subtract the two log densities and use nonnegativity of the relative entropy to the product law.

\begin{proposition}[Flag comparison]\label{fl:flag}
Reveal the parts in an independent uniform random order. With \(s\) columns left, let \(U\) denote the remaining labels, \(N=|U|\), \(d\) the next height, and \(k_i\) the number of remaining columns meeting row \(i\). Set
\[
 C_U=\sum_{l\in U}v_lv_l^*/c_l,\qquad D=\diag_{i\le d}(w_i/k_i),\qquad
 X_s=D^{1/2}G_{[d]} C_U G_{[d]}^* D^{1/2}.
\]
Then
\begin{equation}\label{fl:F}
 \log d_\lambda\le J_\lambda+\sum_l\log c_l-\tr D_0
 -\mu\sum_{s=1}^p L_s,\qquad L_s=\frac{\E(\tr X_s-\log\det X_s-d)}{\mu}.
\end{equation}
\end{proposition}
\begin{proof}
Scale each label by \(1/\sqrt{c_l}\). Every product is divided by \(\prod c_l\). Given \(G\), the order and the past, the entropy of the next set plus the expected log of its scaled weight is at most the log of the sum of all available weights. This follows by relative entropy, allowing even choices without a completion. Cauchy--Binet gives \(\log\det X_s-\log\det D\) for the latter log. Summing the left sides by the chain rule gives \(\E_\nu\log C-\sum_l\log c_l\), whereas
\[
 \sum_{\rm steps}-\log\det D=\sum_i(\log(m_i!)-m_i\log w_i)=\log(n!)+J_\lambda .
\]
Condition on \(G,\mathcal S\). At the step with \(k\) columns meeting row \(i\) still present just before revealing one of them, a label in such a column of the original diagram remains with probability \(k/m_i\). A label in any other column remains with probability \(k/(m_i+1)\), by random insertion into the relative order. Hence \(\E_{\rm order}(w_i C_U/k)\preceq C_{[n]}/n\). Sum over the \(m_i\) steps for row \(i\) and average to obtain \(\sum_s\E\tr X_s\le\sum_l(1+y_l)/c_l=n\). Since \(\sum d=n\), the entropy bound and Lemma~\ref{fl:identity} give \eqref{fl:F}. All selected minors are nonzero almost surely. Their absolute logs are integrable under the corresponding tilt since \(u|\log u|\) is bounded near zero and of polynomial growth at infinity. The sum in Cauchy--Binet dominates the selected term, so this also justifies the log expectations for singular \(A\).
\end{proof}

\subsection{Savings in the flag comparison}

We give two choices for a saving \(s_\lambda^\circ\) that may be subtracted in units of \(n\) on the right of \eqref{fl:F} in place of its last term. For a gamma variable of positive integer shape \(a\), the log mean is \(\psi(a)=\sum_{j=1}^{a-1}1/j-\gamma\), by differentiating the gamma recurrence. The trapezoid inequality for \(1/x\) gives
\begin{equation}\label{fl:gamma}
 \log a-\psi(a)=\sum_{j=a}^\infty(1/j-\log(1+1/j))\ge\sum_{j=a}^\infty\frac1{2j(j+1)}=\frac1{2a}.
\end{equation}

\begin{lemma}[Successive determinants]\label{fl:successive}
For each \(s\), \(L_s\ge1/[2(s+p/\mu)]\). Thus one may take
\[
 s_\lambda^\circ=\zeta(n,p)=\frac1{2p}\sum_{s=1}^p\frac1{s+p^2/n}.
\]
\end{lemma}
\begin{proof}
Fix \(\mathcal S\) and the order. Restrict the first \(d\) Gaussian rows to the range of \(C_U\), of dimension \(d\le r\le N\), and denote the positive restriction by \(B\). Permute these rows and their weights \(\alpha_i=D_{ii}\) together in order of increasing weight. Factor the restricted matrix as \(MU_0\), with \(M\) lower triangular and \(U_0\) an orthonormal row frame. Randomize diagonal phases by independent uniform phases on the columns of \(M\) and compensate on the rows of \(U_0\). Under the original Gaussian, the frame is still independent of \(M\), the strictly lower entries are independent Gaussians, and the squared diagonals have independent gamma laws of shapes \(r-i+1\).

Condition on the frame. The tilt in \(M\) has degree at most \(p\) per row. By phase integration, \eqref{fl:gamma} and Jensen,
\[
 u_i=\E|M_{ii}|^2\le r-i+1+p,\qquad \E\log|M_{ii}|^2\le\log u_i-1/(2u_i).
\]
For a strictly lower entry \(z\), conditional on the others, \(\E|z+b|^2\ge1\) for any fixed \(b\). Indeed, in \(z+b\) the tilt acquires the squared modulus of an entire exponential, and angular Parseval with nonnegative summation gives the same gamma mixture.

Put \(T_0=\E M^*DM\) with \(D\) in permuted order. Orthogonalize the columns of \(D^{1/2}M\) in reverse order in the space of square integrable random vectors. The coefficients are deterministic at the fixed frame. For column \(i\), row \(i\) is untouched and each later row contributes at least \(\alpha_i\) by the translation bound. Thus \(\det T_0\ge\prod_i\alpha_i(u_i+d-i)\). Apply \(\tr Z\ge d+\log\det Z\) to \(Z=T_0^{1/2}U_0BU_0^*T_0^{1/2}\). The frame determinant cancels, leaving a loss at least
\[
 \sum_{i=1}^d\left[\log(1+(d-i)/u_i)+1/(2u_i)\right]\ge\frac{d^2}{2(r+p)} .
\]
Indeed \(\log(1+x)\ge x/(1+x/2)\) for \(x\ge0\), by differentiation. Use the harmonic mean bound on the resulting denominators with weights \(d-i\) and \(1/2\). Their weighted average is at most \(r+p\) since
\(\sum_i[(d-i)(1-i+(d-i)/2)+(1-i)/2]=0\).
Finally, \(\E d=\mu\), \(\E N=s\mu\). Apply Cauchy--Schwarz to \(\E[d^2/(N+p)]\).
\end{proof}

\begin{lemma}[Occupation and orthogonalization]\label{fl:occupation}
With \(K=\tr(FR_*)/n\le p\), a second choice is
\[
 s_\lambda^\circ=\frac1{2(H+K)}+\frac{H(H-1)(H-2)}{2p^2(n+p+H)} .
\]
\end{lemma}
\begin{proof}
Set \(S_l(G)=\sum_iw_i|g_i^*v_l|^2\). In the proof of Proposition~\ref{fl:flag} freeze \(G\) and choose \(c_l=S_l(G)\). The trace bound now holds before averaging over \(G\). Drop the nonnegative losses to obtain
\[
 C(G)\le n!e^{J_\lambda}\prod_l S_l(G).
\]
If one \(S_l\) vanishes the left side vanishes too. Under the tilt, \(S_l\) is a mixture of weighted sums of \(a\) independent exponentials with \(\E a=H+v_l^*R_*v_l\). Equalizing their coefficients increases the expected log by concavity. Apply \eqref{fl:gamma} and Jensen over the mixture and over labels to get \(\sum_l\E_\nu\log S_l(G)\le\sum_l\log c_l-n/[2(H+K)]\), now with the original \(c_l\).

Orthogonalize \(g_j=\sqrt{T_j}u_j+\sum_{s<j}\xi_{js}u_s\) and let \(\widetilde G\) keep only \(\sqrt{T_j}u_j\). This leaves \(C\) unchanged. Under the tilt the \(\xi_{js}\) remain independent standard Gaussians and the \(T_j\) are independent gamma variables of shapes \(n+m_j-j+1\), independent of the tilted frame. We apply the pointwise product bound at \(\widetilde G\), retaining entropy at \(G\).

Fix a label \(v_l\). Write \(P_s=|u_s^*v_l|^2,\ q=\sum P_s>0,\ x_j=\sqrt{w_jT_j}\,u_j^*v_l\). Then \(S_l(G)\) has conditional law \(\|x+Z\|^2\) for independent Gaussian noises of variances \(b_j=w_j\sum_{s<j}P_s\). Put \(b=\sum b_j\) and \(R_t=\epsilon+\|x+\sqrt t Z\|^2\). Gaussian integration by parts and Jensen give, for \(0\le t\le1\),
\[
 \frac{d}{dt}\E\log R_t
 =\E\left[\frac b{R_t}-\frac{\sum_j b_j|x_j+\sqrt t Z_j|^2}{R_t^2}\right]
 \ge \frac{b-\max b_j}{\epsilon+\|x\|^2+b}.
\]
Integrate and let \(\epsilon\downarrow0\). The negative log at zero time is integrable since \(\|x\|^2\ge w_H q\min T_j\) and \(q\) dominates a squared Haar coordinate under a bounded change of frame density. At time one use the gamma mixture. Average in \(T_j\) by Jensen, using \(\E\|x\|^2+b\le(w_1(n+p)+1)q\). In \(b-\max b_j\), which increases in each summand, decrease every \(w_j\) to \(w_H\). This gives a log gain at least
\[
 \frac{w_H}{w_1(n+p)+1}\sum_{j=1}^{H-2}\frac{\sum_{s\le j}P_s}{q}.
\]

Condition on the \(H\)-plane. Full-height determinant moduli are fixed there, so orthogonalizing Gaussian rows in this plane tilted by the remaining polynomial squares gives the conditional frame law. The degrees are \(m_j-m_H\). The second moment along the normalized projected label is at least one for each such row. Consequently the conditional means \(A_j\) of \(\sum_{s\le j}P_s/q\) satisfy
\[
 1\le A_{j-1}+(H+m_j-m_H-j+1)(A_j-A_{j-1}).
\]
Increasing \(m_j\) to \(p\) gives \(A_j\ge j/(H+p-m_H)\ge j/p\) by induction. Since \(w_H/(w_1(n+p)+1)\ge H/[p(n+p+H)]\), summation proves the assertion.
\end{proof}

\subsection{The permanent and the covariance correction}

For the trial covariance \(Q=I+F+D_0\) put \(a_l=1+x_l,\ \delta_l^0=v_l^*D_0v_l,\ q_l=a_l+\delta_l^0\). Let \(u_l=Q^{1/2}v_l/\sqrt{q_l}\), \(U=(u_l)\), and let \(Z\) be standard Gaussian in \(\C^n\). Pairing the Gaussian factors in \(\E\prod_l|v_l^*Z|^2\) by permutations gives \(P\). Substitute \(Q^{1/2}Z\), whose complex Jacobian in real volume is \(\det Q\). With
\[
 V_0(z)=\sum_l\log|u_l^*z|^2-z^*(Q-I)z,\qquad
 \mathcal G=\log\E e^{V_0(Z)}-\E V_0(Z)\ge0
\]
we have
\begin{equation}\label{fl:gauss}
 \log P=\log\det Q-n-\tr D_0-n\gamma+\sum_l\log q_l+\mathcal G .
\end{equation}
The entropy term \(\tr D_0\) in the flag bound has thus been canceled exactly.

Write \(J(x)=\log(1+x)/x=\int_0^1(1+ux)^{-1}\,du\), with its continuous value at zero. Then
\begin{align}
 \log\det(I+F)&=\sum_l v_l^*J(F)v_l\ge\sum_l J(x_l),\label{fl:J}\\
 \log\det Q-\log\det(I+F)&\ge n\rho,\qquad
 \rho=\frac1{4H+4(1+K)/3+p/2}.\label{fl:rho}
\end{align}
The first claim follows by scalar Jensen in the spectral measure. For the second, \(\phi\) is operator convex by integration of shifted inverses in the formula for \(-\log\). Inverse convexity follows by maximizing \(2\real(u^*w)-w^*Xw\) over \(w\) to obtain \(u^*X^{-1}u\). Hence \(D_0\succeq H\phi(R_*/H)\). Use
\[
 \phi(t)=t^2\int_0^1\frac u{1+ut}\,du\ge\frac{t^2}{2+4t/3}
\]
by Jensen with density \(2u\). In an eigenbasis of \(R_*\), write \(r\) for an eigenvalue and \(f\) for the corresponding diagonal of \(F\). Increase \(I+F\) along the diagonal correction \(r^2/(2H+4r/3)\), using that the diagonal of an inverse dominates the reciprocal diagonal. Integration of the log determinant derivative gives an increment at least
\[
 \sum\log\left(1+\frac{r^2}{(1+f)(2H+4r/3)}\right)
 \ge \frac{(\sum r)^2}{\sum[(1+f)(2H+4r/3)+r^2/2]} .
\]
This proves \eqref{fl:rho} since \(\sum f=\sum r=n,\ \sum rf=nK,\ \sum r^2\le np\).

For any \(0<B\le\mu\) we also have
\[
 D_0\succeq B\sum_iw_i\phi(R_i)\succeq B\phi(R_w),\qquad \delta_l^0\ge B\phi(y_l),
\]
since \(Bw_i\le1\). Direct differentiation gives
\[
 \min_{y\ge0}\frac{a+B\phi(y)}{1+y}=B(1-e^{-a/B}),\qquad y_{\min}=e^{a/B}-1 .
\]
Consequently at a violation we obtain the basic scalar comparison
\begin{equation}\label{fl:scalar}
 \frac1n\sum_l\left[J(x_l)+\log\big(B(1-e^{-(1+x_l)/B})\big)\right]
 <1+\gamma+\frac{J_\lambda}n-s_\lambda^\circ-\rho .
\end{equation}
One may drop either saving. We next strengthen the left side in two ways. Both use the following template. For functions \(g\ge0\), \(0<\alpha\le1\) and a cost \(\epsilon\ge0\), prove
\begin{equation}\label{fl:trial}
 \log\det(I+F)+\sum_l\log q_l+\mathcal G
 \ge \sum_l\big[J(x_l)+g(x_l)+\log(a_l+\alpha(x_l)\delta_l^0)\big]-n\epsilon .
\end{equation}
The same minimization now gives
\begin{align}
 \frac1n\sum_l\mathcal L_B(x_l)&<1+\gamma+\epsilon+J_\lambda/n-s_\lambda^\circ-\rho,\label{fl:mean}\\
 \mathcal L_B(x)&=(1+1/x)\log(1+x)+g(x)-q_0\left(\frac{B\alpha(x)}{1+x}\right),\nonumber\\
 q_0(t)&=-\log\big(t(1-e^{-1/t})\big).\nonumber
\end{align}

\subsection{Independent radial changes of measure}

\begin{lemma}\label{fl:radial}
Put \(h(q)=.0336q^2+.0609q^3\). Then \eqref{fl:trial} holds with
\[
 g(x)=h(1/x),\qquad \alpha(x)=1-h'(1/x)/x,\qquad \epsilon=.0105.
\]
\end{lemma}
\begin{proof}
Multiply each independent standard Gaussian density by \(1-s+s|z|^2\), \(0\le s\le1/2\), and then divide the variable by \(\sqrt{1+s}\) to restore unit variance. For a unit direction with squared coordinates \(w_i\), the log gain of its squared modulus before rescaling, relative to \(-\gamma\), is
\[
 G(s)=\sum_{k\ge1}(-1)^{k-1}(k-1)!s^k e_k(w),
\]
where \(e_k\) is the elementary symmetric polynomial. Indeed insertion of \(e^{-u|a^*Z|^2}\) in the untilted Gaussian integral changes covariance to \(I-u aa^*/(1+u)\), with prefactor \(1/(1+u)\). Expanding the multiplied densities and pairing factors gives that prefactor times \(\sum_k(-1)^k k! e_k(w)(su/(1+u))^k\). The rank-one contribution on a \(k\)-set has \(k!\) equal products. Integrate the difference of the original and new transforms against \(du/u\). Interchange with expectation follows by coupling the variables independently, since the integrated absolute difference of the two exponential kernels equals the absolute log difference and has finite mean.

For \(P_s(t)=\prod_i(1-stw_i)\), use \(P_{s,-i}\) to omit a factor. Expansion gives \(\int_0^\infty e^{-t}P_s(t)\,dt=1-sG'(s)\) and \(G'(s)=\sum_i w_i\int_0^\infty e^{-t}P_{s,-i}(t)\,dt\). Hence
\[
 G'(s)-\frac1{1+s}=\frac{s}{1+s}\sum_i w_i^2\int_0^\infty te^{-t}P_{s,-i}(t)\,dt.
\]
Consecutive nonzero term magnitudes in the alternating integral expansion have ratio at most \(s(j+2)/(j+1)\le1\), by \((j+1)e_{j+1}\le e_j\sum w_i\). Retain \(1-2s(1-w_i)\) and integrate to \(s=1/2\). The coefficients of \(\sum w_i^2,\sum w_i^3\) in the resulting lower bound for \(G(s)-\log(1+s)\) are \(3\phi(s)-s^2,\ s^2-2\phi(s)\). They exceed \(.0336,.0609\), respectively. The relative entropy per rescaled coordinate is, by integration by parts,
\[
 \log(3/4)+\frac e2\int_1^\infty e^{-t}\frac{dt}t < .0105 .
\]
For the last comparison expand the integral as \(-\gamma+\sum_{j\ge1}(-1)^{j+1}/(j!\,j)\), by integrating \(e^{-t}\log t\) by parts above a positive cutoff and letting the cutoff decrease to zero. Retain terms through \(17\).

Choose a unitary \(O\) from the polar decomposition, with \(O^*Q^{1/2}V=\sqrt{V^*QV}\), extending over the nullspace. Use \(O\) times the rescaled independent coordinates as the trial law in \(\log\E e^{V_0}\). Jensen after change of measure subtracts only its entropy, since the quadratic expectation is unchanged. We have \(\sqrt{V^*QV}\succeq\sqrt{A+A^2}\) by the integral of \(X(X+sI)^{-1}\) against \(ds/(\pi\sqrt s)\). Bias the spectral measure of \(A\) at \(e_l\) by its eigenvalue. This is a probability of mean \(x_l\), so convexity of \(\sqrt{1+1/t}\) gives the squared weight on coordinate \(l\) of \(O^*u_l\) at least \((1+1/x_l)/q_l\). Support \(h\) at \(q=1/x_l\). Since \(qh'(q)\le.2499\), the bound \(\log(1-u)\le-u\) gives
\[
 \log q_l+h(q a_l/q_l)\ge\log(a_l+(1-qh'(q))\delta_l^0)+h(q).
\]
Use \eqref{fl:J} to conclude.
\end{proof}

\subsection{Adapted Gaussian translations}

In the smaller orders we use a translation chosen from a partially observed Gaussian. This yields a gain without a fixed entropy cost. Define seven pairs \((t,w_t)\) by
\[
\begin{array}{c|rrrrrrr}
 10^3t&118&163&221&299&401&541&725\\
 10^5w_t&2805&3163&3847&4068&4075&3687&1678 .
\end{array}
\]

\begin{lemma}\label{fl:shift}
For \(B_0=UU^*\) and \(K_t=I+t(Q-I+2.2B_0)\),
\[
 \mathcal G\ge\sum_t w_t\sum_l(u_l^*K_t^{-1/2}u_l)^2.
\]
\end{lemma}
\begin{proof}
First take any finite grid of remaining variances from \(1\) down to \(T_*=.1\), writing \(t^+\) for the next larger value. Realize \(Z\) by independent Gaussian increments at times \(1-t\) and final time one, with variance equal to elapsed time. Write \(Z_t\) for the value at \(1-t\). The conditional Gaussian mean of \(1/\overline{z+\sqrt t\,\xi}\) with standard \(\xi\) is
\[
 p_t(z)=\frac{1-e^{-|z|^2/t}}{\bar z},
\]
extended by zero at zero. Phase averaging gives \(1/\bar z\) on radii below \(|z|\) and zero above. Thus
\[
 G_t=\sum_l u_l\big(p_t(u_l^*Z_t)-u_l^*Z_t\big)
\]
is an \(L^2\) martingale in decreasing \(t\), starting at zero. The terminal reciprocal is integrable and its conditional means on this grid are bounded. For scalar \(z\) of variance \(1-t\), \(\E p_t(z)\bar z=1-t\). Gaussian regression implies \(\E G_t Z_{T_*}^*=0\). The differences \(J_t=G_t-G_{t^+}\) have pairwise zero matrix cross moments.

Smoothing \(\log|z|^2\) by the final increment gives \(\log T_*-\gamma+f(|z|^2/T_*)\) with \(f'(x)=(1-e^{-x})/x\), by phase averaging to the log of the maximum squared radius. Half the real Hessian has tangential and radial eigenvalues
\[
 \frac{f'(x)}{T_*},\qquad \frac{(2x+1)e^{-x}-1}{xT_*}.
\]
The latter is at least \(-.22/T_*\). Indeed \((2x+1)e^{-x}-1+.22x\) is concave up to \(1.5\), convex thereafter and nonnegative above \(5\). On \([1.5,5]\) the tangent at \(16/5\) is positive at both endpoints, as follows by enclosing \(e^{16/5}\) through degree \(24\) with a geometric tail from degree \(25\). At the origin use continuity.

For fixed matrices \(A_t\) let \(h_t=A_tJ_t\). Translate each increment of variance \(s\) by \(s\sum h_t/t\) over the observations preceding that increment, using the original increments in all evaluations. This triangular change of variables has Jacobian one and translates the final value by \(\sum h_t\). Centering conditional on the past removes the Gaussian cross term with the current increment. Orthogonality of differences gives total expected likelihood cost \(\sum_t\E\|h_t\|^2/t\). The shifts are known before the last increment. The half-gradient of the smoothed \(V_0\) is \(G_{T_*}+(B_0-Q+I)Z_{T_*}\) and its half-Hessian is bounded below as a quadratic form by \(-(Q-I+2.2B_0)\). Jensen after the translation and the Taylor lower bound give
\[
 \mathcal G\ge\sum_t\E\big[2\real(h_t^*J_t)-h_t^*K_th_t/t\big]
 =\sum_t t\tr(K_t^{-1}\E J_tJ_t^*)
\]
on choosing \(A_t=tK_t^{-1}\). The shifted logarithms are integrable by the final Gaussian smoothing and square integrability of the shifts.

To compute the covariance put \(C=U^*U\). For two coordinates \(z,z'\) of \(U^*Z_t\), of variance \(a=1-t\) and covariance \(ac\), use \(p_t(z)=z\int_0^{1/t}e^{-s|z|^2}\,ds\). Inverting the two-dimensional Gaussian covariance after inserting the exponential gives
\[
 \E z\bar z'e^{-s|z|^2-r|z'|^2}
 =\frac{ac}{[(1+as)(1+ar)-a^2|c|^2sr]^2} .
\]
Continuity covers \(|c|=1\). Substitute \(as/(1+as),ar/(1+ar)\), each ranging up to \(a\), and expand. The coefficient of \(c|c|^{2j}\) is \(a^{2j+1}/(j+1)\). Subtracting the linear part removes \(j=0\). Thus \(\E J_tJ_t^*\) is the sum of \(UC_jU^*\), \((C_j)_{il}=C_{il}|C_{il}|^{2j}\), with coefficients the differences at \(t,t^+\) for \(j\ge1\).

By the Schur product theorem write \((|C_{il}|^{2j})=\sum_s z_s z_s^{\mathsf T}\) over the reals. Then \(UC_jU^*=\sum_s H_s^2\), with \(H_s=U\diag(z_s)U^*\) Hermitian. In an eigenbasis of \(K=K_t\), the arithmetic mean of \(1/k_i,1/k_l\) dominates \(1/\sqrt{k_i k_l}\). Hence
\[
 \tr K^{-1}UC_jU^*
 \ge\sum_s\tr K^{-1/2}H_s K^{-1/2}H_s
 =\sum_{il}|C_{il}|^{2j}|u_i^*K^{-1/2}u_l|^2 .
\]
Keep the diagonal. Its weight at \(t\) is \(t(V_t-V_{t^+})\) where \(V_t=\sum_{j\ge1}(1-t)^{2j+1}/(j+1)\).

Divide the intervals with endpoints \((10,14,19,26,35,47,65,100)/100\) into ten equal parts each. On each interval the sum of weights is at least the displayed \(w_t\), and their weighted mean time is at most the displayed \(t\). For an exact check retain terms through \(49\) in \(V_s\), add at most \((1-s)^{101}/[51(1-(1-s)^2)]\), and round outwards at \(10^{-12}\). Compare the lower sum of weights and upper first moment as in \code{Inputs/balanced_shift.py}. The function \((u_l^*K_s^{-1/2}u_l)^2\) is decreasing, nonnegative and convex by spectral decomposition. Jensen proves the lemma.
\end{proof}

\begin{proposition}\label{fl:balanced}
With the same seven pairs, \eqref{fl:trial} holds with \(\epsilon=0\) and
\[
 g(x)=\sum_t\frac{w_t}{1+3.2tx},\qquad
 b_0(x)=g(x)-\frac{2.2}{3.2}(x-1)g'(x),\qquad \alpha(x)=1-2b_0(x).
\]
\end{proposition}
\begin{proof}
Write \(c'_l=v_l^*(I+F)^{-1}v_l,\ z_l=\sum_i|A_{li}|^2/a_i\). For \(s>0\),
\[
 Q^{-1/2}(K_t+sI)Q^{-1/2}
 \preceq (1+s-t)(I+F)^{-1}+tI+2.2t\sum_i v_iv_i^*/a_i .
\]
Invert, take the quadratic form on \(v_l\), and use the reciprocal of the scalar quadratic form as a lower bound. Integration against \(ds/(\pi\sqrt s)\) gives
\[
 (u_l^*K_t^{-1/2}u_l)^2\ge
 [q_l^2 c'_l((1-t)c'_l+t+2.2t z_l)]^{-1}.
\]
This reciprocal of two positive affine factors is log convex. Support at \((1/a_l,x_l/a_l)\). Writing \(D_t=1+3.2tx\), the gain per label is at least \((a_l/q_l)^2C_l\) with
\begin{align*}
 C_l&=g(x_l)-h_1(x_l)(c'_l-1/a_l)-h_2(x_l)(z_l-x_l/a_l),\\
 h_1(x)&=\sum_t\frac{(1+x)w_t(D_t+1-t)}{D_t^2},\qquad
 h_2(x)=\sum_t\frac{2.2t(1+x)w_t}{D_t^2}.
\end{align*}
Since \(c'_l,z_l\ge1/a_l\), we have \(C_l\le b_0(x_l)\). The latter decreases by differentiation and \(b_0(1)<.121\). Even for negative \(C_l\),
\[
 \log q_l+(a_l/q_l)^2 C_l\ge\log(a_l+\alpha(x_l)\delta_l^0)+C_l
\]
by \(1-(a_l/q_l)^2\le2\delta_l^0/q_l\) and \(\log(1-u)\le-u\).

Each summand in \(h_2\) decreases since \(3.2t(x+2)\ge1\). Therefore
\[
 \sum_l h_2(x_l)(z_l-x_l/a_l)
 =-\tfrac12\sum_{li}|A_{li}|^2(h_2(x_l)-h_2(x_i))(1/a_l-1/a_i)\le0 .
\]
Also \(h_1\le9/20\). All fifteen coefficients of \((9/20-h_1(1+y))\prod_t D_t(1+y)^2\) are nonnegative by direct multiplication, where \(D_t(1+y)=1+3.2t(1+y)\). Finally the remainder above the tangent of \((1+u\lambda)^{-1}\) at \(x\) is
\[
 \frac{u^2(\lambda-x)^2}{(1+ux)^2(1+u\lambda)},
\]
at least \(4u^2/(1+u)^2\) times the remainder for \(u=1\) when \(x\ge1,\ 0\le u\le1,\ \lambda\ge0\). Integration in \(u\) gives the factor \(6-8\log2>9/20\). Integration in the spectral measure at \(v_l\) thus absorbs \(h_1(x_l)(c'_l-1/a_l)\) in the slack of \eqref{fl:J}.
\end{proof}

\subsection{Sharing the covariance between labels}

The minimization in \eqref{fl:mean} treats all labels separately. We now keep a common trace constraint. This also accommodates savings of the form \(s_\lambda^\circ=s_0+g_*-u\delta\), where
\[
 \delta=\frac1n\sum_l\frac{y_l}{1+y_l},\qquad 0\le u<1 .
\]
Take \(\tau\ge1/(1-u)\). Convexity in \(\log\tau\) and \(\log\tau\ge u\) give \(\log(1+y)+uy/(1+y)\le\log(1+\tau y)\). Put \(R'=\tau R_w,\ B'=B/\tau^2\). Since \(\phi(x)/x^2\) decreases, \(D_0\succeq B'\phi(R')\). The determinant increment \eqref{fl:rho} still uses the original \(D_0\).

\begin{lemma}\label{fl:shared}
Choose \(0\le\theta\le1\). In \eqref{fl:mean} use \(s_0+g_*\) for the saving, add \(\theta\tau/B\) to the right, and use \(B'\) on the left. With \(A_0=B'\alpha(x)/(1+x)\), one may replace \(q_0(A_0)\), wherever \(A_0\ge8/3\), by the smaller of itself and
\[
 q(A_0,\theta/x)=\frac{2m(\theta/x)}{(\sqrt{A_0}+\sqrt{A_0-4/3})^2},\qquad
 m(t)=
 \begin{cases}
 (1-t)^2,&0\le t\le1/3,\\
 4/(27t),&1/3\le t\le1 .
 \end{cases}
\]
\end{lemma}
\begin{proof}
Put \(z_l=(v_l^*\sqrt{R'}v_l)^2\). The Hilbert--Schmidt Gram matrix of \(v_lv_l^*\) is \((|A_{li}|^2)\preceq\diag(x_l)\), since the difference is a weighted Laplacian. Bessel's inequality for the resulting contraction gives
\[
 \sum_l z_l/x_l\le\tr R'=\tau\sum_i m_i^2/n\le\tau p\le\tau n/B.
\]
At a label write \(y=\E r,\ z=(\E\sqrt r)^2\) for the spectral probability of \(R'\). We show
\[
 \log\frac{1+y}{1+A_0\E\phi(r)}-tz\le q(A_0,t),\qquad t=\theta/x .
\]
This suffices since the penalty \(tz\) can be included also when using \(q_0\).

Assume \(y>0\). Bias the probability by \(r/y\). Under it \(v=1/\sqrt r\) has mean \(\sqrt z/y\), and \(\E\phi(r)/y\) dominates the biased expectation of \(f(v)=(2v^2+4/3)^{-1}\). The tangent at \(\sqrt{2/3}\) meets the graph at zero, with remainder proportional to \(v(v-\sqrt{2/3})^2\) after clearing denominators. This tangent up to contact followed by the graph is convex and decreasing. By Jensen, if \(\sqrt z/y\le\sqrt{2/3}\), the lower bound is at least \(3/8\), giving a nonpositive log. Otherwise set \(\beta=z/y\in(0,1]\), \(s=y/\beta\). Then \(z=\beta^2s,\ \E\phi(r)\ge\beta s^2/(2+4s/3)\). For positive log the difference of the logs is at most the difference of the arguments. Hence the left side is at most
\[
 \beta\big[(1-t\beta)s-A_0s^2/(2+4s/3)\big].
\]
With \(u'=1-t\beta\), the maximum inside brackets is \(2(u')^2/(\sqrt{A_0}+\sqrt{A_0-4u'/3})^2\), by differentiation. Use \(u'\le1\) in the denominator and maximize \(\beta(1-t\beta)^2\) on \([0,1]\). This gives \(m(t)\) as claimed.
\end{proof}

\subsection{Projection losses in the last columns}

We sharpen Lemma~\ref{fl:successive} near the end of the reveal order. Dependence between rows under the tilt makes the following projection bound useful.

\begin{lemma}\label{fl:leverage}
Let \(X\) be a \(t\times r\) standard Gaussian matrix tilted by a sum of squared polynomial moduli, \(t\le r\), and \(B_0\) positive definite. Put \(a=\tr B_0,\ T_0=\E\tr(XB_0X^*)/t\). If \(\Pi\) projects onto the range of \(\sqrt{B_0}X^*\), then
\[
 \E\tr(B_0\Pi)\ge ta^2/(rT_0).
\]
\end{lemma}
\begin{proof}
First, for one tilted row \(x\) and any positive semidefinite \(M\) of rank \(q\ge1\), we claim
\begin{equation}\label{fl:one}
 \E\frac{xM^2x^*}{xMx^*}\ge\frac{(\tr M)^2}{q\E xMx^*}.
\end{equation}
Normalize the positive eigenvalues \(b_i\) to sum to one. The phase mixture and Jensen on the reciprocal mean reduce the proof to independent gamma variables \(X_i\) of integer shapes \(s_i\ge1\). Put \(S=\sum b_iX_i,\ T_1=\E S,\ p_i=\E(b_iX_i/S)\). We need \(\sum b_ip_i\ge1/(qT_1)\). This holds for \(q=1\). For all shapes one, symmetry and monotonicity on increasing any \(b_i\) with the others held fixed give the same ordering for \(b_i,p_i\), so use rearrangement. Otherwise Cauchy--Schwarz reduces the claim to \(\sum b_i/p_i\le qT_1\). Size bias raises a gamma shape by one. For an independent exponential \(E\), \(D_i=S+b_iE\) gives
\[
 b_i/p_i=[s_i\E(1/D_i)]^{-1}\le(T_1+b_i)/s_i.
\]
This suffices when at least two shapes exceed one, since then \(\sum(1-1/s_i)\ge1\).

For a single raised shape \(s_j=m+1\) put \(y=b_j,\ \beta=\max b_i,\ V=\sum b_i^2\). The excess in the preceding upper bound is \(1/(m+1)-my\). Suppose it is positive. Write \(\mu_i=\E D_i,\ V_i=\mathrm{Var}(D_i)\). Apply Cauchy--Schwarz to \(D_i^{-1/2}\) and \(D_i^{1/2}(1-c(D_i-\mu_i))\), then minimize in \(c\). This improves the bound \(\mu_i\) for \(1/\E(1/D_i)\) by
\[
 \frac{V_i^2}{\mu_i V_i+\E(D_i-\mu_i)^3}\ge\frac{V_i}{T_1+3\beta}
\]
since the third central moment is twice the sum of cubed exponential coefficients. Directly \(\sum V_i/s_i=(q+1-m/(m+1))V+m(q-1)y^2\). It suffices that
\[
 ((m+1)q+1)V\ge(1-m(m+1)y)(1+my+3\beta).
\]
The right decreases with \(m\ge1\), so take \(m=1\). For \(q\ge3\) replace the right by \(1+3\beta\) and use \(V\ge\beta^2+(1-\beta)^2/(q-1)\). The quadratic lower bound after multiplying by \(q-1\) has positive leading coefficient and discriminant \(-8q^3+29q^2-22q+1<0\), negative at three and decreasing thereafter. For \(q=2\), \(\beta=1-y\) and the difference at \(m=1\) is \(1+6y^2\). This proves \eqref{fl:one}.

Delete a uniformly random row. Conditional on the remaining rows with projection \(\Pi_0\), take \(M=\sqrt{B_0}(I-\Pi_0)\sqrt{B_0}\) of rank \(q=r-t+1\) almost surely. The quotient in \eqref{fl:one} is exactly the gain in \(\tr(B_0\Pi)\). Its denominator has mean at most \(T_0-u\) for \(u=\E\tr(B_0\Pi_0)\), by conditional second moment domination. Thus Cauchy--Schwarz gives a total at least \(u+(a-u)^2/[q(T_0-u)]\). By induction on the marginals and Jensen over the deletion, \(u\ge(t-1)c\) with \(c=a^2/(rT_0)\). The last function of \(u\) is increasing on \([0,a)\) since its derivative is \(1-(2v-v^2)/q\) for \(v=(a-u)/(T_0-u)\). At \(u=(t-1)c\) the excess above \(tc\), multiplied by \(q(T_0-u)\), is \((t-1)c(T_0-a)^2/T_0\).
\end{proof}

\begin{lemma}[Row projections]\label{fl:rows}
Let \(1\le B\le\mu\) and set
\[
 v=1-\frac{\sqrt{p/B}-1}{4s},\qquad C_s=1+\frac{p/B-1}s+\frac1{(1+\sqrt{B/(B+p)})^2}.
\]
For \(0\le v_0\le v\) and any positive integer \(k_0\),
\[
 L_s\ge \frac1{2p(s+1)}
 +\sum_{k=1}^{k_0}\left(\frac{v_0^{2k}-2kv_0^{2k-1} C_s\delta}{k(k+1)s^k}-\frac1{2ksB}\right).
\]
\end{lemma}
\begin{proof}
Condition first on the partition and order. Put \(a=\tr C_U,\ T_i=\E (G C_U G^*)_{ii}\) for \(i\le d\), \(T_0\) their average, and \(\beta=a/T_0\le1\). Orthogonalize the rows of \(G_{[d]}\sqrt{C_U}\). After \(t\) rows indexed by \(I\) the next squared norm removed has mean at least \(ta^2/(N T_I)\) by conditional second moment domination and Lemma~\ref{fl:leverage}, where \(T_I\) averages \(T_i\) on \(I\). Condition on the other rows and on the current direction modulo phase in the range of \(C_U\). The squared radius is a gamma mixture with shapes at most \(N+p\), by the row degree. The squared residual scales linearly with it, so its expected log loses at least \(1/(2(N+p))\) below the log mean by \eqref{fl:gamma} and Jensen. Average over a uniform row order, using joint convexity of \(1/(T_iT_I)\), concavity of log and \(\log(D_{ii}T_i)\le D_{ii}T_i-1\). The conditional loss before division by \(\mu\) is at least
\[
 \frac d{2(N+p)}+\sum_{t=0}^{d-1}-\log(1-t\beta^2/N).
\]

We show \(\E[d\beta]/\mu\ge v-C_s\delta\). Maximization in \(\Delta'=T_0-a\ge0\) gives
\[
 1-\beta\le\Delta'/(s\mu)+(1-\sqrt{a/(s\mu)})_+^2 .
\]
For the square term condition on the partition and remaining columns, so the next height has mean \(N/s\). Put \(x=N/(s\mu)\) and \(z=a/N\in[q,1]\), \(q=B/(B+p)\), by the bound on \(R_w\). Then
\[
 x(1-\sqrt{xz})_+^2\le (1-x)^2/4+x(1-z)/(1+\sqrt q)^2 .
\]
For \(x\le1\) use \(x(1-\sqrt x)^2\le(1-x)^2/4\) and \(2\sqrt{x}/(1+\sqrt z)-x\le1/(1+\sqrt q)^2\). For \(x\ge1\) use \(1-\sqrt z=(1-z)/(1+\sqrt z)\). Sampling column heights without replacement gives \(\E(1-x)^2\le(H/\mu-1)/s\le4(1-v)\) by \(d_j^2\le H d_j\), and \(\E x(1-z)=\delta\).

For the first term put \(\omega_{il}=v_l^*R_i(\mathcal S)v_l/c_l\), with \(R_i(\mathcal S)\) the second moment excess given the partition. Then \(d\Delta'=\sum_{i\le d,l\in U}\omega_{il}\). For each pair the indicated event has probability at most \([(s-1)m_i+p-s]/[p(p-1)]\), separating whether the column containing \(l\) is next. Since \(\sum_{il}m_i\E\omega_{il}=n^2\delta\) and \(m_i\ge\mu\), we have
\[
 \frac{\E d\Delta'}{s\mu^2}\le\frac{p[(s-1)+(p-s)/\mu]}{s(p-1)}\delta
 \le (1+(p/B-1)/s)\delta .
\]

Retain the first \(k_0\) positive terms of the log series. Trapezoids on \(x^k\) give \(\sum_{t<d}t^k\ge d^{k+1}/(k+1)-d^k/2\). For the error use \((d\beta^2/N)^k\le d/N\), of mean at most \(1/s\). For the main term Jensen under weights \(d\) and Cauchy--Schwarz give
\[
 \frac{\E[d(d\beta^2/N)^k]}{\mu}
 \ge \left(\frac{\E[d^2\beta^2/N]}{\mu}\right)^k
 \ge s^{-k}(\E[d\beta]/\mu)^{2k}.
\]
Support the last power at \(v_0\). For the radial term use \(N\le sp\).
\end{proof}

\begin{lemma}[The last column]\label{fl:last}
Let \(e_0\) be a lower bound for \(e=n^{-2}\sum_i(i-1)m_i^2\). For \(1\le B\le\mu,\ 0\le r<1\), put \(e_r=e_0+rB(1-1/B^2)/(6p)\). When \(0\le e_r<1\),
\[
 L_1\ge \frac1{4p}-\log(1-e_r)-\frac{r^2}6-\frac{r^4}{20(1-r^2)}
 -\frac{1/2+r/6}{1-e_r}\delta .
\]
\end{lemma}
\begin{proof}
Condition again on the partition and order. Now \(N=d=\rank C_U\). In an eigenbasis on this range, orthogonalize the columns of the restricted square matrix with row weights \(w_i\), taking the columns in uniform order. The log loss from the radius is at least \(1/(4p)\) per column, since each original minor varies by a rank-one perturbation. For a column with eigenvalue \(b'\) at position \(k\), the expected squared norm removed is at least \(b'\) times the sum of the \(k-1\) smallest weights among \(w_1,\ldots,w_d\), by conditional second moment domination and the rank of the projection.

For \(0\le u<1\) let \(F_d(u)\) sum the smallest \(\lfloor du\rfloor\) such weights and \(T_r(u)=1+r(2u-1)\). We have \(F_d(u)\le u\) since the weights sum to at most one. Further, \(F_d(u)-(H/n)\lfloor du\rfloor\) is nondecreasing. By positive covariance and \(\int_0^1(2u-1)\lfloor du\rfloor\,du=(d^2-1)/(6d)\),
\[
 \eta_d+\frac{rH(d^2-1)}{6nd}\le\int_0^1T_r F_d\le\frac12+\frac r6,\qquad
 \eta_d=\frac1d\sum_{i\le d}(i-1)w_i .
\]
Weight position \(k=1+\lfloor du\rfloor\) by \(T_r(u)\). The mean weighted removal is at least \(\E[a\int T_r F_d]\) with \(a=\tr C_U\). Apply the lower bound to \(d\) and the upper bound to \(d-a\). Since \(\E d\eta_d=\mu e,\ \E(d-a)=\mu\delta,\ \E d^2\ge\mu^2\) and \(H\ge\mu\ge B\), after division by \(\mu\) the bound is at least \(e_r-(1/2+r/6)\delta\).

At this step \(\E\tr X_1\le\mu\), by extending to all rows with weights \(w_i\) and averaging last-column membership of each label. Use \(\log y\le Ay-1-\log A\) on residual means with \(A=T_r(u)/(1-e_r)\). Each position has uniform column marginal, so in the loss the trace coefficient averages to \(1-1/(1-e_r)\le0\). Its constant contribution cancels \(e_r/(1-e_r)\) from the removal. Finally
\[
 \int_0^1\log T_r=-\sum_{j\ge1}\frac{r^{2j}}{2j(2j+1)}
 \ge-r^2/6-r^4/[20(1-r^2)] .
\]
\end{proof}

Here is the lower bound \(e_0\) used in \code{Inputs/last_column.py}. With the step function of heights \(d(x)=d_{\lceil x\rceil}\), Cauchy--Schwarz after the first \(H\) full columns gives
\[
 e+\sum_i\frac{m_i^2}{2n^2}
 =\frac1{n^2}\int_0^p x d(x)^2\,dx
 \ge \tfrac12(H^2/n)^2+\frac{(1-H^2/n)^2}{\log(p/H)} .
\]
If \(p=H\) omit the second term. For \(R_0=p/B>1\) choose \(L_0\ge\log R_0\). Combining areas gives at least \(1/(2+L_0)\). Also put \(k=L_0/(1-1/R_0),\ c=1-H^2/n\in[0,1-1/R_0]\). The secant of \(-\log(1-c)\) gives \(2\log(p/H)\le L_0+kc\). Bound \(2c^2/(L_0+kc)\) below by \(4a_*c-2a_*^2(L_0+kc)\), with \(a_*=1/(3.414+1.5L_0)\). Minimize the resulting quadratic over \(c\ge0\) to obtain
\[
 e_0=\max\left(\frac1{2+L_0},\ \frac12-2a_*^2L_0-\tfrac12(1-4a_*+2ka_*^2)_+^2\right)-\frac1{2B}.
\]
For \(R_0=1\) take \(1/2-1/(2B)\).

For an order interval \([a,z]\) put \(B=a/p\). Starting with \(s_0=\zeta(a,p)\), replace the bound \(1/[2(s+p/B)]\) on \(L_s\) for the last one or six stages. At each use any one of the baseline, Lemma~\ref{fl:rows} with \(1\le k_0\le4\), and, at \(s=1\), Lemma~\ref{fl:last} with \(r=0,.6B/p\). Selection at a trial value \(2.1/B\) retains the full affine expression in \(\delta\). Sum the changes and divide by \(p\) to obtain \(g_*-u\delta\) for Lemma~\ref{fl:shared}. Round \(g_*\) down and \(\tau\) up at \(10^{-8}\), discarding the option for \(u\ge1\). Square roots are enclosed by consecutive multiples of \(10^{-9}\) using integer square root. For \(L_0\) take the smaller of \(R_0-1\) and the series for \(2\operatorname{atanh}((R_0-1)/(R_0+1))\) through degree \(19\) plus the geometric tail starting in degree \(21\), rounded up. For \(-\log(1-e_r)\) keep twenty positive terms.

\subsection{Uniform bounds for the right side}

Here are arithmetic details used throughout the comparison. The series \(2\sum_{j\ge0} t^{2j+1}/(2j+1)\), \(t=(x-1)/(x+1)\), encloses \(\log x\) for \(x\ge1\) by truncation and the geometric tail. For instance let \(L_2,U_2\) be its lower and upper bounds through degree \(23\) for \(x=2\). At \(s=512\), with \(H_s^{(1)}=\sum_{j=1}^s1/j\), one has
\[
 .577215<H_s^{(1)}-9U_2-\frac1{2s}\le\gamma
 \le H_s^{(1)}-9L_2-\frac1{2s}+\frac1{6s^3}+\frac1{12s^2}<.57722 .
\]
Indeed the trapezoid error of \(1/x\) on \([j,j+1]\) lies between zero and \(1/(6j^3)\). In the certificates, positive exponentials are bounded below by the degree-\(60\) series. For \(2\le x<2^{20}\), extract powers of two using \(.69314718<\log2<.69314719\) and truncate the remaining log through degree \(19\). Taking the lower binary constant gives a lower bound with error at most \(20\cdot10^{-8}+2/(3^{21}(1-1/9))<10^{-6}\).

Write \(t(x)=\tfrac12\log(2\pi x)+1/(12x)\). We have \(\tfrac12\log(2\pi s)\le T(s)\le t(s)\), by Stirling's limit and telescoping the differences
\[
 (s+1/2)\log(1+1/s)-1=\sum_{j\ge1}(2s+1)^{-2j}/(2j+1)\le1/[12s(s+1)] .
\]
On \(x\ge1\), \(t\) is concave and \(t(x)/x\) decreases. For \(a\le n\le z\), with any upper bound \(h\) on \(H\), Jensen gives
\begin{equation}\label{fl:stirling}
 J_\lambda/n\le t(r)/r-T_0/z,\qquad
 r=\max(\lfloor100\sqrt a\rfloor/100,\ a/h),
\end{equation}
since \(n/H\ge r\). Use \(2\pi<44/7\) in \(t\). We may take \(T_0=3.5,4,4.5,5\) for \(a\ge205,690,1357,3910\), respectively, by \(e<2.72,\ 2\pi>6.2\).

For the savings involving \(K\), a preliminary bound is useful. If \(b=30,50\) and \(b\le\mu\), respectively, put \(c=1.24,1.297\). Then
\begin{equation}\label{fl:occ}
 \log(1+x+b\phi(y))+J(x)-\log(1+y)\ge c+.95\min(1,y)
 \qquad(x\ge1,\ y\ge0).
\end{equation}
For \(x\ge12\) the minimum in \(y\) gives at least \(\log(30(1-e^{-13/30}))>\log10\). Otherwise the minimum occurs below one, so it suffices to check \(y\le1\). With \(D=b\phi(y)\), integrate the negative part of the lower derivative bound \(1/(1+x+D)-1/(4x)\) from \(1\) to \(X=\max(1,(1+D)/3)\), using \(u/(1+ux)^2\le1/(4x)\). This yields
\[
 \log(2(1+X+D))-\tfrac14\log X-\log(1+y).
\]
The first two terms are an increasing concave \(C^1\) function of \(D\) with derivative at most \(1/2\). Thus the error above \(c+.95y\) has second derivative at most \(26\) on its smooth pieces. It lies above each chord of length \(1/32\) minus \(26/(8\cdot32^2)\), even across the join. At \(y=j/32,\ 0\le j\le32\), decrease \(D\) to \(by^2/(2+4y/3)\), recompute \(X\) and take a lower log of \((2(1+X+D)/(1+y))^4/X\) divided by four. The comparisons with \(c+.95y+26/(8\cdot32^2)\) are those of \code{occupation.py}.

Since \(m_H\ge\mu\) and \(R_*\preceq pI\), \(\min(1,y_l)\ge v_l^*R_*v_l/p\). Apply \eqref{fl:gauss} and \eqref{fl:F} before scalar minimization, with no radial cost and no determinant increment. Thus \(K\le.42p\) for \(b=30\) if \(1+\gamma+J_\lambda/n-s_\lambda^\circ\le1.639\), and \(K\le.35p\) for \(b=50\) if that bound is \(1.6295\). These preliminary tests use only \(s_\lambda^\circ=0\) or \(\zeta(a,p)\). They do not presuppose any bound on \(K\).

\subsection{Clipping the spectrum}\label{fl:clip}

Let \(U_b,H_b\) denote the unweighted and weighted means of Section~\ref{sec:trace}, on a sublist \(W\) of size \(N\). Choose \(\kappa>1\) with \(K_W\preceq\kappa I\), and put
\[
 f_{b,\kappa}(x)=\frac{\min(x,\kappa)-1}{b+\min(x,\kappa)-1},\qquad
 \eta=\frac{(b+1)^3\kappa^2}{b^2(b+\kappa)(\kappa-1)^2}.
\]
We allow \(\kappa=\infty\), with \(\eta=0\).

\begin{lemma}\label{fl:clipped}
If \(b\ge4,\ \eta\le1\), then
\[
 H_b+(1-\eta)(U_b-H_b)\le\frac1N\sum_{l\in W} f_{b,\kappa}(x_l),
\]
where \(x_l\) refers to the original list.
\end{lemma}
\begin{proof}
Write \(F'=F_W\). In the spectral probability \(\nu_l\) of \(F'\) at \(v_l\), we have \(\int s^{-1}d\nu_l\le1\) since \(F'\succeq v_lv_l^*\) on its range. Set \(a_l'=\int Y_b\,d\nu_l,\ a_0=1/(b+1)\). By rank-one inversion,
\[
 G_l=v_l^*Y_b(F'-v_lv_l^*)v_l=f(a_l'),\qquad
 f(t)=\frac{(b+1)t-1}{b-1+t}.
\]
This is increasing and concave on \([a_0,1]\), with slope \(M=(b+1)^2/b^2\) at \(a_0\) and chord slope \((b+1)/b\). Subtract \(b(1-1/s)/(b+1)^2\) from \(Y_b(s)-a_0\) to obtain the nonnegative remainder \(b^2(s-1)^2/[(b+1)^2s(b+s)]\). Its integral is at most \(a_l'-a_0\). Thus
\[
 D(s)=\frac{Mb}{b+\kappa}Y_b(s)\mathbf1_{s>\kappa}
 \quad\text{satisfies}\quad
 \int D\,d\nu_l\le\eta G_l
\]
by bounding \(s/(s-1)\) on the tail and using the chord. For the clipped integral \(\widetilde a_l=\int Y_b(\min(s,\kappa))\,d\nu_l\),
\[
 M(a_l'-\widetilde a_l)=\int D(s)(1-\kappa/s)\,d\nu_l\le\eta G_l\le M(a_l'-a_0).
\]
Hence \(\widetilde a_l\ge a_0\) and \(G_l\le f(\widetilde a_l)+M(a_l'-\widetilde a_l)\). The errors sum to
\[
 \tr D(F')(F'-\kappa I)\le\tr D(F')(F'-K_W)\le\eta\sum_{l\in W}(1-r_l)G_l .
\]
Finally Jensen and \(F'\preceq F\) give \(f(\widetilde a_l)\le f_{b,\kappa}(x_l)\). For infinite clip use Jensen directly.
\end{proof}

If \(G\) bounds the right side, the deletion gain of Section~\ref{sec:trace} gives, with \(\sigma\le .16/[1+(1+1/b)^2]\),
\begin{equation}\label{fl:interp}
 H_b\le G-\frac{1-\eta}{1-\sigma\eta}\,\sigma(G-.12/b)_+ .
\end{equation}
Indeed \(U_b-H_b\ge\sigma(U_b-.12/b)_+\) for \(0\le\sigma\) in this range. We will take \(G\) equal to a full-list mean bound times \(n/N\), by nonnegativity. The right side of \eqref{fl:interp} is the minimum of two affine functions of \(n/N\), with nonnegative intercepts. For \(n/N\le a/(a-p)\), choose an active line at this right endpoint. Raise its intercept to a common upper bound \(c_0\) and its right value to \(h_b\), obtaining
\begin{equation}\label{fl:line}
 H_b(W)\le c_0+(h_b-c_0)\frac{(a-p)n}{aN}.
\end{equation}
For larger \(n/N\) scale \(h_b\) proportionally since the original intercept is nonnegative. At nonintegral \(b\) interpolate between consecutive integers, valid by convexity of \(Y_b(s)\) in \(b\) and independence of the deletion ratios from \(b\).

\subsection{The scalar envelope}\label{fl:hull}

We specify how \eqref{fl:mean} is converted into upper bounds for the mean of \(f_{b,\kappa}\). The following construction also justifies the affine comparisons at higher orders.

The function \(\mathcal L(x)=(1+1/x)\log(1+x)\) is concave, since \(x^3\mathcal L''(x)=2\log(1+x)-x-x/(1+x)\le0\) by differentiation. Use its chord on each cell \([l,r]\), and a midpoint tangent for the convex gain \(g\). Since \(\alpha\) increases, the loss has the affine majorant
\begin{equation}\label{fl:penalty}
 q_0\left(\frac{B\alpha(x)}{1+x}\right)\le
 \frac{1+x}{2B\alpha(l)}-\frac{(1+l)^2}{24B^2+(1+l)^2}.
\end{equation}
Indeed \(q_0\) decreases and, writing \(u=(1+x)/(2B\alpha(l))\), the loss at the smaller scale is \(u-\log(\sinh u/u)\). Use \(\log(\sinh u/u)\ge\log(1+u^2/6)\ge u^2/(6+u^2)\). The last term of \eqref{fl:penalty} can be dropped.

For \(211\le a\le z\le2401\), \code{Proof/large_new_prices.py} and \code{Proof/transport_cut.py} use Proposition~\ref{fl:balanced}. Take \(h=\lfloor\sqrt z\rfloor\) in \eqref{fl:stirling} and \eqref{fl:rho}, \(K=p\) as an upper bound below \(690\), and the preliminary tests above thereafter. Use \(B=a/p\), the successive determinant saving \(\zeta(a,p)\), and Lemma~\ref{fl:shared} with \(\theta=0,.60,.85\). The two additional choices from the last columns use \(\theta=.60\) and are retained only if \(g_*>0,\ B'\ge6\).

Subdivide \([1,3],[3,10],[10,20],[20,40]\) at spacings \(1/32,1/8,1/2,1\), respectively. Round the lower chord plus tangent down at both endpoints, the positive linear penalty up and the rebate down, at scale \(10^8\). For Lemma~\ref{fl:shared} use \(B'\) throughout and evaluate the alternate penalty at
\[
 A_0=B'\lfloor10^8\alpha(l)/(1+r)\rfloor/10^8,\qquad t=\theta/r .
\]
Both arguments are lower bounds and \(q\) decreases in both. Omit the option for \(A_0<8/3\), round roots down and the loss up. The choice made at the left endpoint is applied to \emph{both} endpoints to maintain a single affine minorant. For \(x\ge40\) keep only \(\log[w(1-e^{-41/w})]\), with \(w=B'\alpha(40)\), rounding down through the exponential, the argument and the log. This is valid by monotonicity in \(w\) and in \(1+x\).

Pair each lower endpoint value with the upward rounded midpoint tangent to \(f_{b,\infty}\) at that endpoint, using the plateau instead on cells starting at or beyond the clip. The tail uses the plateau or one. For each label, interpolation therefore gives a point lying to the left of its scalar value and above its trace contribution. Sort these points by increasing abscissa, highest ordinate first on ties, discard nonincreasing ordinates, and remove middle points whenever the next slope is at least the preceding one. This constructs an increasing concave majorant, extended constantly past the last vertex. Jensen at the upward rounded right side of the mean bound gives the required full-list bound. Take the smallest result over the available mean comparisons.

For \(7\le b\le18\), take the best of clips \(10,12,14,16,20,24,32,\infty\), all valid by \(\log z+2.166\le10\) and the check \(\eta<1\). Use \(\sigma=.0688\) in \eqref{fl:interp} and \(c_0=.0013\) in \eqref{fl:line}. For \(4\le b<7\) use the infinite clip and \(\sigma=.16/[1+(1+1/b)^2]\), with \(c_0=.0029\). The intercept bounds follow from \(.12\sigma/b\le c_0\). Round \(h_b\) up to millionths before interpolation.

\section{The direct comparison at orders 211 to 2401}\label{sec:middle}

We give the finite inequalities as a recursion. All inputs consist of integer ranges, rational parameters and finite witnesses. The variables fixed throughout one comparison are an order interval \([a,z]\), a width \(p\), sometimes a height \(H\), and a cost interval
\[
 0\le l\le v\le u\le .1,\qquad v=\frac{D([n])}{10n},\qquad D=D_{.60}.
\]
A disabled upper endpoint below means using only \(v\le .1\) and omitting upper-cost improvements. We first specify prices for the moments, then lower bounds on \(1-R\), and finally the coverage and comparison tests.

\subsection{Which levels and heights are needed?}
The ratio at level \(k\) is bounded by
\[
 D(p,L,k,r)=\frac{(p+L-2)_k(r+L-1)_k}
 {(p)_k(r+2p+2L-k-2)_k}
\]
when \(r\) bounds the mean height of the first \(k\) tail columns. As proved in Section~\ref{sec:exchange}, one may also take \(r=k-1\) from the equal columns. The ratio increases with \(L,r\) on the relevant domain. Start with even \(k>.72p\) up to \(p\) and use
\[
 D_k=D(p,p,k,\min\{k-1,\lfloor\sqrt z\rfloor-1,\lceil(z-p)/k\rceil\}).
\]
Keep only \(D_k>1\). For the ordinary excess at such a level a positive contribution requires that the total height be at least
\[
 h_k=1+\min\{r\in\{1,\ldots,k-1\}:D(p,p,k,r)>1\}.
\]
Use \eqref{tag:skew} with \(Z=z-p,\ h=h_k\), omitting an impossible event.

When \(H\) is fixed, maximize \(D(p,L,k,r)\) over
\[
 \max(k,H)\le L\le p,\quad H(H-1)+L-H\le z-p,\qquad
 r=\min\{H-1,(z-p-L+k)/k\}.
\]
The area bound counts the second row and \(H-2\) more rows of length at least \(H\). The mean bound leaves at least one cell in each remaining column. Cap the result by the preceding \(D_k\), then increase to at least one, using one also for an empty set. If all ratios are one we are done. Otherwise retain even the revised levels of ratio one for possible signed charges. Recompute \(\sigma_k\) at the \emph{actual} \(H\) for every price. An inferred minimum height conditioned on unfavorable coefficients would be insufficient for the signed comparison.

\subsection{Trace bounds within a band}
Use \(G_b\) such that \(NH_b(W)\le G_bD(W)\) from Section~\ref{sec:trace}, interpolating \(C_{.60,b}/b\) between integer arguments and using \(G_4\,4/b\) below four. Let \(h_b\) be the full-list flag bound from Section~\ref{sec:flag} evaluated at \(X_0=a/(a-p)\) for the ratio \(X=n/N\). At the integer arguments \(4,\ldots,18\) it bounds the minimum of affine functions of \(X\) with nonnegative slopes and intercepts between zero and \(c_b\), where
\[
 c_b=\begin{cases}.0013&b\ge7,\\ .0029\max(4,b)/b&b<7.\end{cases}
\]
Indeed the clipped correction gives the first intercept bound, and the untruncated correction gives the second. The initial candidate one in the clipped calculation is excluded by checking the rounded minimum is below one. Interpolate convexly in \(b\) and scale by \(4/b\) below four, using convexity of \(x/(b+x)\) and monotonicity of \(bx/(b+x)\). These operations preserve the asserted intercept bounds.

For \(X\le X_0\), use a minimizing line at \(X_0\), increase its intercept to \(c_b\) while fixing its value there, then increase that value to \(h_b\). For \(X>X_0\) the original line gives at most \(h_bX/X_0\). Since \(h_b\ge c_b\) is checked at the marks, the resulting bounds are
\begin{equation}\label{mid:traces}
 H_b(W)\le (h_b-c_b)\frac{(a-p)n}{aM_i}+c_b,\qquad
 NH_b(W)\le n h_b
\end{equation}
where the first formula gives an admissible mark bound and the second also covers longer histories. Here \(M_i=n-J_i\) as in Section~\ref{sec:exposure}. Alternatively at a mark use \(10G_bun/M_i\) when the upper endpoint is enabled. Choose one of these two functions \emph{for the entire band} by comparing at \(n=a\). If \(l=0\) and the upper endpoint is enabled always use the latter on the first mark. This makes its actual cost at most \(v/u\) times the computed cost. All later marks can use the endpoint bound without scaling.

\subsection{Evaluating a price}
Let \(k_0\) be the first retained degree. For mark \(i+1\), counting from zero, the destination parameter is \(\xi_0=18\) for \(i=0\), and otherwise
\[
 \xi_i=\min\{18,\lceil 10d_0(k_0-1+\alpha)/(i+\alpha)\rceil/10\}.
\]
Choose \((d_0,\alpha)=(2.6,2.3)\) for enabled \(u\le.006\), \((3.3,3)\) for the next range through \(.0105\), and \((4,4)\) otherwise. The source parameter, also used on an unmarked step at degree \(i\), is \(\xi_{\max(0,i-1)}\). These sequences are nonincreasing.

Use an upper hundredth \(\Lambda\) for \(\log z+2.166\), checked by exponentiation, with \(7\le\Lambda\le10\). At \(b\) use the terminal bound \(Q(b)\) from Lemma~\ref{sp:terminal}, minimizing the admissible entries including the refined frame at threshold \(.20\) and cap \(3.15\). In the unmarked bound take
\[
 M=\max\{Q(b),\Lambda(2+1/b)^2/4\},\qquad C\ge\Lambda+\sqrt{\Lambda M}
\]
rounding the square root up to thousandths. At each mark after the first apply \eqref{exp:mark} using the first eleven rows of \code{frame_projection.SMALL} with \(\lambda_e=\Lambda-2.166+C_e\), taking the minimum of the individual maxima and rounding up to \(10^{-7}\). Here \(e\) runs through
\[
 (.008,.014,.020,.028,.040,.055,.075,.100,.130,.165,.210).
\]
All lists for these frame estimates have size at least \(a-2p\ge120\).

At each \(n=a,z\) start \(u_{0,0}=1\), with all other entries zero. From \(u_{j,i}\) send its value unchanged to \(u_{j+1,i+1}\) and its value times \eqref{exp:unmark} with \(\bar r_W=1\) to \(u_{j+1,i}\). Drop terms with \(j-i>p-k_0\) and round up after addition at each depth to \(10^{-10}\). With mark bounds \(m_i\), the price used for \(\Omega_k b_k\) is
\begin{equation}\label{mid:price}
 F_k(n)=\sigma_k^2 T_{p,k}(n-p)
 \frac{u_{p,k}}{\binom pk}\, Q(\xi_{k-1})^k\prod_{i<k}m_i .
\end{equation}
For \eqref{tr:paid} use just the bound for \(U\) in \eqref{mid:price}, with \(k_0=k,\ n=a\), and the uniform trace \(h_b\) or its minimum with \(10G_bua/(a-p+k-i)\). Section~\ref{sec:exposure} proves the price bound, including the use of endpoints for a fixed sum.

\subsection{Deletion costs along a random partition}
For the additional cuts it is important to track the cost on the current list. Put \(d_i=D(W)-D(W-i)\). We have \(0\le d_i\le1\) and
\begin{equation}\label{mid:changes}
 \sum_{i\in W}d_i\le2D(W).
\end{equation}
Here is a proof of the second assertion, including the comparison of the integral and fractional problems. Use unordered edges of weight \(w_{ij}=1.2|a_{ij}|^2\). Minimize \(\sum x_i+\sum w_{ij}(1-x_i-x_j)_+\) for \(x_i\ge0\), taking an optimum capped at one. The linear programming dual maximizes \(\sum y_{ij}\) with \(0\le y_{ij}\le w_{ij}\) and incident sums \(s_i\le1\). Write \(A_0,A_1,C\) for the vertices with \(x_i=0,1\), or intermediate. At optimality \(s_i=1\) off \(A_0\), edges from \(A_0\) to \(A_0\cup C\) are saturated, and every vertex of \(A_1\) sends its unit to \(A_0\), by complementary slackness.

For \(J\subseteq W\setminus R_0\) compare its integral cost on \(W\setminus R_0\) to that of \(A_0\cup(C\cap J)\) on \(W\). Put \(M=A_0\setminus J,\ U=A_1\cap J\). The discarded count changes by \(|M|-|U|-|R_0|\). The edge loss is at most the dual incidences from \(M\) to \(A_0\cup C\). The added edges from \(U\) to \(A_0\setminus M\) gain at least \(|U|\) minus the dual incidences from \(M\) to \(A_1\). The new cost is therefore at least
\[
 D(W)-|R_0|+\sum_{i\in M}(1-s_i)\ge D(W)-\sum_{i\in R_0}s_i.
\]
Use singleton \(R_0\) and sum. Duality gives \(\sum s_i=2\sum y_{ij}\le2D(W)\), as the fractional optimum is bounded by the integral one.

\subsection{A backward bound for several equal blocks}
Expose \(i\) blocks of size \(r\), where \(3ir<a,\ a-ir\ge120\). The desired quantity is the expectation of the product of their permanents times the remaining permanent, divided by \(P\). With \(j\) labels exposed, \(N=n-j\) remaining in \(W\), and \(B\) the unfinished block, bound the conditional expectation backwards by
\begin{equation}\label{mid:potential}
 P_0\frac{P_W}{P}\left(\prod_{\text{completed }I}P_I\right)
 (1+t)^{-D(W)} f_B(I+xY_b(F_W)),\qquad b=18.
\end{equation}
At the end \(P_0=1,\ x=t=0\). When undoing the last step of a completed block reset only \(x\) to zero since \(f_B(I)=P_B\).

The change of the cost factor for label \(l\) is \((1+t)^{d_l}\le1+td_l\) by convexity. In \eqref{exp:border} the averaged scalar is bounded by \(w-cD(W)/N\) with either of
\[
 (w,c)=\left(1,.210-2t-(1+t)xG_b\right),\qquad
 (w,c)=\left(1+\frac{(1+t)xh_ba}{a-j},.210-2t\right).
\]
Indeed use \(\Delta(W)\ge.210D(W)\), \eqref{mid:changes}, and the cost trace or \eqref{mid:traces}. At \(x\ge0\) the entire differential direction is positive semidefinite. Multiply by \(1+t\) before expanding it. Lemma~\ref{exp:mixed} bounds the resulting term by \(y f'(x)\), where \(f(x)=f_B(I+xY_b(F_W))\) and
\[
 y=\frac{(1+t)(M+Cx+(\Lambda+1/b)x^2)}{a-j},\qquad
 C=\Lambda+\sqrt{\Lambda(\Lambda+b)}.
\]
Here increase \(\Lambda\) to at least eight, take \(M=\min\{Q(b),\Lambda+b-.279\}\) for the constant direction and use \(\Lambda+b\) in the mixed condition. The second option for \(M\) follows already from \(e=.5,\ C_e=1.33\) and \(\Lambda\le10\).

Choose \(U\ge10v\), using one for a disabled upper endpoint, and define
\[
 w_-=w-\max(0,c)\min\{1,Ua/(a-j)\},\qquad
 N_*=\begin{cases}z-j&c\ge0,\\a-j&c<0.\end{cases}
\]
Since \(D(W)\le\min(N,10nv)\), \(w_-\le w-cD(W)/N\). Check \(w_->0\). Sufficient updates for the preceding time are
\begin{equation}\label{mid:step}
 x'\ge x+y/w_-,\qquad P_0'\ge P_0w,\qquad
 0\le t'\le t+\frac{(1+t)c}{wN_*}.
\end{equation}
Indeed \(f\) is increasing and convex, so the scalar times \(f(x')\) absorbs \(y f'(x)\). For \(s=(t'-t)/(1+t)>-1\), the tangent \((1+s)^{-D}\ge1-Ds\) gives \(w(1+s)^{-D(W)}\ge w-cD(W)/N\), including \(c<0\). Discard options with negative upper bound for \(t'\).

The integer arithmetic of \code{reprice.coeff} uses units \(10^{-10}\). Round \(w\), the coefficients of \(y\), and the penalty subtracted in forming \(c\) upwards, then use that same \(w\) for \(w_-\). Round \(w_-\) downwards, \(x'\) and \(P'_0\) upwards, and the signed increment of \(t'\) downwards by floor. These comparisons hold separately at each step. No claim about monotonicity of the iterated numerical orbit is needed. The optional upper tier rounds \(U\) upwards to the next fifth with one extra unit. With \(10al=d+\theta,\ d\) integral and \(0\le\theta<1\), the final bound is
\begin{equation}\label{mid:chord}
 P_0(1+t)^{-10nv}\le P_0(1-\theta t/(1+t))/(1+t)^d .
\end{equation}
This is the chord in the exponent. Floor \(\theta\) and each multiplication for the denominator and round the quotient upwards. Subtract the result from one to obtain a lower bound on the loss. Include zero by the block inequality and the loss for fewer blocks by absorbing surplus blocks. This gives nondecreasing proved losses \(\ell_i\), with \(\ell_0=0\).

\subsection{Combining the cuts}
For \(H\ge4,\ z\le1380\) the program tries \(r\in\{3,4,5,6,7,8,10,12,14,16\}\) with \(r\le H\). Retain at most \(b_*=\min\{H-2,\lfloor(a-1)/(3r)\rfloor\}\) blocks. With \(i\) prior splits, ending in permanent blocks gives one distinguished block and \(i\) others. Absorb the surplus and apply Lemma~\ref{tr:short} to each remaining block. A lower bound on the loss is
\[
 L_i=\sum_{s=1}^{b_*}\Pr\{\operatorname{Bin}(\min(i,b_*),\rho)\ge s\}(\ell_s-\ell_{s-1}).
\]
Thus flooring the binomial tails and the resulting sum preserves the bound.

Let \(X_j(i),Y_j(i)\) be lower bounds on the full expected loss for a single and a merged leading group respectively, with \(j\) untouched rows and \(i\) prior splits. Start \(X_0(i)=Y_0(i)=L_i\). A permissible coefficient \(e\) from Section~\ref{sec:transfer} gives the candidate
\begin{equation}\label{mid:branch}
 eY_{j-1}(i)+(1-e)X_{j-1}(i+1)-\mathrm{fee}.
\end{equation}
All coefficients are computed from sizes. Therefore conditioning on a branch leaves the labels uniform, as required in \eqref{tr:paid}. In the merged state take \(w_j=\max e_k\) at \(B=2L,\ H\le L\le p\), over the positive even levels. Use \eqref{mid:branch} without fee or merge outright when \(w_j\le1\). In the single state the free option uses the maximum of \(w_j\) and the corresponding quotients at \(B=L\) restricted by \eqref{tr:area}. Use it if the rounded coefficient is below one. For \(z\le685\) one may instead take the maximum of \(w_j\) and the single quotients for all \(H\le L\le p\) at even \(k<K\). The cutoffs \(K\) descend by two from \(2\lfloor p/2\rfloor+2\) while \(K>\max(4,p-10)\). For \(k\ge K\) use the positive part of \(1-e/b_{j,k}\) times the bound for \eqref{tr:paid}, summing only when \(b_{j,k}>e\). This is the fee.

Round the coefficients and individual fees up on scale \(10^{10}\), and losses down. Take the best proved candidate. In a reachable single state a split has already occurred, so the residual order is smaller. The fallback loss \(-910000\) used by the program is then weaker than zero by minimality and the block inequality. Iteration stops if the wide coefficient is too large. For any successful depth \(j\le H-2\), merging down to that depth from the first merged diagram costs no loss. Thus \(Y_j(0)\) bounds \(1-R\) from below. This proves the recursion in \code{ordered_cut.find} including the maximization over depths.

\paragraph{Intervals meeting zero.}
In addition to Lemma~\ref{tr:transfer}, at singleton orders the program may use a loss linear in \(v/u\). In the cost-only version of \eqref{mid:potential} the prefactor stays one. The function \(1-(1+t)^{-10av}\) is concave, increasing and zero at zero, so its lower bound at \(u\) scales down by \(v/u\). The path that splits at each of \(q'\) successive steps and retains all blocks has weight at least
\[
 (1-w_{q'})\rho^{q'}\prod_{j=1}^{q'-1}(1-e_j),
\]
where \(e_j\) uses the unrestricted single-row maximum including \(w_j\). Require each factor positive. All omitted branches have nonnegative loss since the remaining wide comparisons allow continued merging, and a split leaves smaller order. The choices in \code{zero.split_credit} are \(r=4,\ 2\le q'\le\min(H-2,6)\). For orders through 685 the one-block option also tries \(3\le r\le H\). The same size constraints and the check \(z\le1380\) apply whenever this improvement is used.

\subsection{The finite comparison and its coverage}
For a fixed choice of nonnegative charges \(a_k\) abbreviate
\[
 \mathcal F(a_\bullet)=\max_{n\in\{a,z\}}\sum_k a_k F_k(n).
\]
Given a loss \(s\le1-R\), the criterion \eqref{main:criterion} becomes
\begin{equation}\label{mid:test}
 d(1-s)+\mathcal F(a_\bullet)\le1 .
\end{equation}
For an ordinary comparison take \(d=1\) or any \(D_k\), with \(a_k=(1-d/D_k)_+\). For a signed witness use its own \(d,a_k\), requiring its height limit and the presence of every charged level. Section~\ref{sec:exposure} applies to each fixed sum separately. The unconditional signed factors at widths \(17,\ldots,28\), in thousandths, are
\[
 1200,\ 1400,\ 1800,\ 2010,\ 2650,\ 3450,\ 3800,\ 3700,\ 5200,\ 5800,\ 9000,\ 9000 .
\]
These use \code{ratios/p18_1400} at width 18 and the corresponding \code{g} witnesses otherwise. Outside these widths \(\max D_k\) serves as an unconditional factor by \eqref{tag:excess}. The additional witnesses of Section~\ref{sec:signed} give the other available choices. When \(l>0\) use at least \(s=2.10\tau(a,p)l\), improving it by the cut recursion as needed. When \(l=0\) and the upper endpoint is enabled, take \(d=1\) and compare the ordinary price at \(u\) to the loss there. Both estimates scale in the required directions with \(v/u\). In particular zero cost is covered. With neither endpoint improvement the bound \(1+\mathcal F(a_\bullet)\) at \(d=1\) applies throughout.

The following are the finite tests of \code{Proof/exact.py}. Each starting range is divided into consecutive intervals of the indicated length, shortening the last one if necessary.
\[
\begin{array}{c|rrrrrrr}
 \text{start}&211&311&386&461&551&686&1106\\
 \text{end}&310&385&460&550&685&1105&2401\\
 \text{length}&10&15&15&15&15&30&48
\end{array}
\]
For each interval \([A,Z]\) take
\[
 \max(17,\lceil\sqrt A\rceil)\le p\le\lfloor\sqrt{25Z/6}\rfloor,\quad
 a=\max(A,p+\lfloor6p^2/25\rfloor+1),\qquad z=\min(Z,p^2).
\]
Skip empty intervals or \(\lceil a/p\rceil>\lfloor\sqrt z\rfloor\). These restrictions are necessary by the shape inequalities. If levels remain, first try the ordinary comparison at \(d=1\) without fixing the height, on \([0,.01]\) and \([.01,.1]\) using only the transfer loss. For the latter interval disable the upper improvement. If either fails, enumerate
\[
 \lceil a/p\rceil\le H\le\lfloor\sqrt z\rfloor,\qquad
 \max(a,p+H(H-1))\le n\le\min(z,pH).
\]
Use these narrowed endpoints and the actual height, clearing the cached height-dependent prices each time.

At fixed height first try the entire cost range. Otherwise the cut points in units \(10^{-4}\) are
\[
 0,\ 32,\ 55,\ 80,\ 105,\ 130,\ 155,\ 185,\ 225,\ 1000.
\]
At right endpoint \(1000\) disable the upper improvement. An inconclusive piece can be subdivided to depth seven, stopping at unit length. Split at 30 if the left endpoint is zero and length at least 40, at 310 if the right endpoint is 1000 and the left below 310, and otherwise at the lower integer midpoint. Keep the smaller of the parent bound and the maximum of the two child bounds. A running maximum may be passed to the next piece, since an estimate already below it need not be improved. If one child already reaches the parent bound the parent alone suffices. The reduced depth two after the running maximum exceeds one merely limits further attempts. A remaining upper bound above one requires bisection of the \emph{order} interval, with both children required to pass. Failure at a singleton aborts the certificate.

The exact replay gives 76 consecutive intervals, 2233 initial width tests, 1644 with retained levels, 450 entering the height loop, and 1739 initial height intervals before bisection. Every branch passes. By \eqref{mid:test} and the preceding coverage argument this excludes a least failure at every order from 211 through 2401. In particular no previously computed list of difficult diagrams is needed for this implication.

\section{Orders 2402 through 13456}\label{sec:bands}

At these orders the ordinary level comparison suffices. We give the certificate as eight consecutive ranges. All program names in this section refer to \code{Verification/Paper_I/Extension}. We use only the relative comparisons, whose thresholds are given below.

\begin{center}
\begin{tabular}{rll}
\toprule
Orders & Right endpoints of successive intervals & Program\\
\midrule
\(2402\)--\(2704\)&\(2500,2601,2704\)&\code{clipped.py}\\
\(2705\)--\(3025\)&\(2725,2749,2809,3025\)&\code{volume.py}\\
\(3026\)--\(3969\)&\(3136,3364,3969\)&\code{transport.py}\\
\(3970\)--\(4356\)&\(4096,4225,4356\)&\code{firstmoment.py}\\
\(4357\)--\(4644\)&\(4500,4644\)&\code{occupation.py}\\
\(4645\)--\(4761\)&\(4761\)&\code{removal.py}\\
\(4762\)--\(5929\)&\(4900,5041,5184,5476,5929\)&\code{radial_bands.py}\\
\(5930\)--\(13456\)&\(6400,6800,8100,13456\)&\code{verify.py}\\
\bottomrule
\end{tabular}
\end{center}

For an interval \([A,Z]\) take all integer widths from \(\lceil\sqrt A\rceil\) through \(\lfloor\sqrt{25Z/6}\rfloor\) and intersect the order interval with \(p+\lfloor6p^2/25\rfloor+1\le n\le p^2\), writing \([a,z]\) for the result. Ignore empty intersections and optionally those with \(\lceil a/p\rceil>\lfloor\sqrt z\rfloor\). These restrictions follow from the necessary shape conditions. In this section set
\[
 v=\frac{D_{1.25}([n])}{10n},\qquad \frac1{10z}\le v\le .1 ,
\]
using singularity at the lower end. With \(j\) labels exposed, \(N=n-j\) and \(W\) remaining, Sections~\ref{sec:deletion} and~\ref{sec:trace} give
\begin{equation}\label{fl:small}
 \bar r_W\le 1-\frac{nv-j/10}{N},\qquad bH_b(W)\le 43.09\,\frac{nv}N\qquad (0<b\le18).
\end{equation}
In particular the bound on the marked scalar vanishes linearly with \(v\).

Let \(F_k\) be an upper bound on the charge \(\Omega_k b_k\) at an adverse even level, with the height correction when applicable. Write
\[
 S_d=\sum_k (1-d/D_k)_+ F_k,\qquad d\ge1 .
\]
Then \(S\le dR+S_d\). For any lower bound \(s\) on \(1-R\), the sufficient test is
\begin{equation}\label{fl:relative}
 d-1+S_d\le ds .
\end{equation}
All estimates of \(F_k\) use exact dominance at order \(n-p-k\) by minimality. Positive multipliers at least one on the prices may be retained in the programs. Their only effect is to increase the left side in \eqref{fl:relative}. No inequality at a smaller order other than the induction hypothesis is needed. When there are no adverse levels, \(S\le R\) already contradicts the choice of extremum.

\subsection{Two bounds for a cut}

Use the transfer of Section~\ref{sec:transfer} with coefficient
\[
 c(a,p)=(1-1.3(p/a)^3)(1-1.3(p+.5)^3/(3a^2)).
\]
Alternatively use \(p<2.042\sqrt n\) directly in the transfer at the actual order. For any \(x\le\sqrt n\), the resulting coefficient may be decreased to
\[
 c_*(x)=(1-1.3(2.042/x)^3)(1-1.3(2.042+.5/x)^3/(3x))
\]
when both factors are positive. We have \(p/n<.175\) throughout these orders. In particular \(c_*(63)>.94\) suffices from order \(3970\) onwards.

Take \(q_j=\E_{|B|=j}P_BP_{B^c}/P\) as before and \(\Lambda\ge\log z+2.166\). At degree zero, the unmarked bound from Section~\ref{sec:exposure} and \eqref{fl:small} give \(q_{j+1}\le(1-[nv-(\Lambda+.1)j]/(n-j))q_j\). Hence for some \(1\le j\le4\) we have
\begin{equation}\label{fl:bracket}
 1-q_j\ge\Psi(v)=1-\prod_{i=0}^3(1-[v-i(\Lambda+.1)/a]_+).
\end{equation}
Indeed stop after the last positive bracket. In particular \(1-q_1\ge v\).

For a second bound, retain degree one in a single fixed metric \(Y\) dominating \(K_W\), and denote its mean coefficient at step \(j\) by \(s_j\), with normalization as in Section~\ref{sec:exposure}. Let \(u\) bound the mean weighted deleted trace for this metric, and let \(C\) be its mixed derivative bound. Given \(v\ge v_0\), put \(w_j=1-v_0+j/[10(a-j)]\). Starting at \((q_0,s_0)=(1,0)\), upper bounds propagate by
\begin{equation}\label{fl:degree}
 \begin{aligned}
 q_{j+1}&\le\min(1,w_j q_j+s_j/(a-j)),\\
 s_{j+1}&\le (w_j+[\Lambda(j-1)+C]/(a-j))s_j+u q_j .
 \end{aligned}
\end{equation}
For the first line the differential in \(K_W\) at zero is at most that in \(Y\), hence contributes at most \(s_j/(n-j)\). The second line counts the \(j-1\) identity factors and the single marked one. Coefficients in these upper recursions are nonnegative. Taking the smallest positive-index bound through \(\min(22,\lfloor a/p\rfloor)\) steps is valid since the transfer applies to every such length.

\subsection{A common bound for unmarked positions}

Suppose the unmarked scalar is at most \(1-w\), with \(0\le w<1\). Take a common upper bound \(C\) for the mixed coefficients. In a word of length \(p\) with \(k\) marks, the unmarked steps encounter each earlier unmarked count \(j-i=0,\ldots,p-k-1\) once. At such a step,
\[
 1-w+\frac{\Lambda(j-i)+Ci}{n-j}
 \le (1+Cj/m)\left(1-\frac{(C-\Lambda)(j-i)+w(a-p)}{z-p+C(p-1)}\right).
\]
To see this, first replace \(n-j\) by \(m=n-p\), then divide by \(1+Cj/m\). The second factors have product
\[
 B_k(w)=\prod_{r=0}^{p-k-1}\left(1-\frac{(C-\Lambda)r+w(a-p)}{z-p+C(p-1)}\right).
\]
The mean product of the first factors is an elementary symmetric mean, at most \((1+C(p-1)/(2m))^{p-k}\). Indeed averaging any two inputs at fixed sum increases the elementary symmetric polynomial, and iteration gives the equal inputs. Thus the mean product of unmarked multipliers is at most
\begin{equation}\label{fl:unmark}
 B_k(w)(1+C(p-1)/(2m))^{p-k}.
\end{equation}
One may drop \(B_k(w)\le1\). Products below using \(1/m\) with constant trace bounds are log convex in \(\log m\), since after cancellation in \(T_{p,k}\) they use positive monomials, their sums and inverse falling factors. For variable metrics use the supremum at fixed spectral mean before optimizing the numerical bound, as in Section~\ref{sec:exposure}. Hence check each fixed nonnegative sum at \(m=a-p,z-p\) and use the larger result.

\subsection{Fixed metrics from order 3970 onwards}

Take \(\theta=.40\) for \code{verify.py}, \(.48\) otherwise. With \(M=\Lambda/(1-\theta)\) and \(b=M\theta\), use the metric
\[
 g_\Lambda(x)=M Y_b(x)=\frac{x}{\theta+x/M}.
\]
It dominates \(K_W\) on \(F_W\) since \(M=\Lambda+b\). Consequently the terminal factor per mark is one. As \(7\le b\le18\), the mixed estimate applies with any \(C\ge\Lambda+\sqrt{\Lambda M}\) provided \(\Lambda(2+1/b)^2\le4M\). Scaling the quadratic bound for \(Y_b\) gives \(R_0=\Lambda M+1/\theta\) or any larger value. Use the triples \((\Lambda,C,R_0)\) below in order of increasing interval endpoints, combining intervals where indicated.
\[
\begin{array}{c|l}
 \text{Last order} &(\Lambda,C,R_0)\\ \hline
 4096,4225,4356 &(10.49,25.1,214),\ (10.52,25.2,215),\ (10.55,25.2,217)\\
 4500,4644 &(10.58,25.3,218),\ (10.61,25.4,219)\\
 4761 &(10.64,25.4,220)\\
 5184,5929 &(10.72,26,224),\ (10.86,26,229)\\
 6800,8100,13456 &(11,26,205),\ (11.2,26,212),\ (11.7,27,231)
\end{array}
\]
The exponential and squared inequalities for the three bounds are direct rational comparisons.

Write \(u\) for an upper bound on \(MH_b(W)\) for \(N\ge n-p\). Omitting the skew correction, the price at level \(k\) is at most \(B_k(w)W_k\) with
\begin{equation}\label{fl:W}
 W_k=T_{p,k}(m)(1+C(p-1)/(2m))^{p-k}\prod_{i=0}^{k-1}(u+R_0i/m).
\end{equation}
Here the code \code{verify.cost} takes \(100u\) as its fourth argument. For \(k<p\) the ratio \(W_{k+1}/W_k\) is
\[
 \frac{(2p-2-k)(3p-k-1)}{(3p-2k-1)(3p-2k-2)}
 \frac{(p-k)^2}{(k+1)^3}
 \frac{(m/p+k)^2}{m-k}
 \frac{u+R_0k/m}{1+C(p-1)/(2m)} .
\]
The first factor is at most two, by pairing the smaller numerator with the smaller denominator. The next is at most \(.211/p\) since \(k>.72p\). For the third take the maximum of \((1+s)^2/(s-1/p_{\min})\) at \(s=.24,1\), by convexity with \(s=m/p^2\). The fourth is at most \(u+R_0p/m\). The following bounds give a product less than \(1/2\) in each row, as checked by \code{verify.check_tail}.
\[
\begin{array}{c|rrrrr}
 \text{Orders}&p_{\min}&m/p\text{ at least}&u\text{ at most}&\text{third}&\text{fourth}\\ \hline
 3970\text{--}4356,\ p<75&60&40&2.70&6.9&10\\
 3970\text{--}4356,\ p\ge75&75&28&2.70&6.9&10.5\\
 4357\text{--}4644&63&30&2.60&6.9&10\\
 4645\text{--}4761&65&31&2.34&6.85&9.5\\
 4762\text{--}5929&66&31&2.43&6.85&9.9\\
 5930\text{--}13456&75&35&2.55&6.8&9.16
\end{array}
\]
Start at the first even \(k_0>.72p\) with \(D_{p,k_0}(k_0-1)>1\), or stop if there is none. For the first level keep \(D_k=D_{p,k}(k-1)\) in \(S_1\). Through \(4356\) keep the first three even levels explicitly. Include \(B_k(0)\) on these explicit levels through order \(4761\). Beginning at the next even level take \(4/3\) of its uncorrected cost to cover the entire remaining even tail, without any discount. A missing tail contributes zero. Denote the resulting bound on \(S_1\), maximized over area endpoints, by \(P_1(u)\). It is increasing and convex in \(u\), and \(P_1(u)/u\) increases for \(u>0\), by nonnegative polynomial coefficients and zero constant term before the maximum.

\subsection{The fixed trace bounds and tests}

Let \(E\) denote an upper bound on the right side of \eqref{fl:mean}. Use the following gross bounds, before subtracting any savings. Through \(5929\) take the radial comparison of Lemma~\ref{fl:radial} and thereafter the basic Gaussian comparison \eqref{fl:scalar}.
\[
\begin{array}{c|l}
 \text{Last order}&\text{Gross bound}\\ \hline
 4096,4225,4356&1.6342,\ 1.6336,\ 1.6330\\
 4500,4644&1.6323,\ 1.6318\\
 4761&1.6314\\
 5929&1.634\\
 13456&1.620
\end{array}
\]
These follow from \eqref{fl:stirling}, decreasing \(r\) respectively to \(63,64,65,66,67,68,65,74\), and using \(T_0=4.5\) for the first three, \(5\) for the next three, \(1\) for \(5929\) and zero thereafter. Through \(4644\) subtract \(1/[2(h+K)]+\rho\), with \(h=\lfloor\sqrt z\rfloor\) also in place of \(H\) in \(\rho\). Here \(a\ge30p\) and the preliminary test \eqref{fl:occ} gives the upper bound \(.42p\) for \(K\), or \(.35p\) for \(a\ge50p\), since the preliminary gross bound excludes \(.0105\).

Use any certified line
\begin{equation}\label{fl:fixedline}
 \mathcal L_B(x)\ge t+K_0 g_{\Lambda_0}(x-1),\qquad Bp\le a,\quad \Lambda_0\ge\Lambda .
\end{equation}
By concavity on each deleted frame and monotonicity in \(\Lambda_0\), the unweighted deleted trace on \(W\) in metric \(g_\Lambda\) is at most \(G=(E-t)B/[(B-1)K_0]\), using \(n/N\le B/(B-1)\). Hence we can take \(u=G\), or an upward rounded bound for it. In fact \eqref{fl:interp} without clipping, scaled by \(M\), gives
\[
 u=.9312G+.0688\cdot .12/\theta
\]
as another admissible choice. For \(\theta=.48\) this justifies the weaker replacements \(.955G+.01875\) in \code{removal.py} and \(.9551G+.01875\) in \code{occupation.py} and \code{firstmoment.py}. Denote by \(U_0\) the resulting uniform bound. Take the smallest eligible value, rounding up to thousandths when these replacements are used.

For reproducibility, the Gaussian lines are the four rows \((B,K_0,100U_0,\mathrm{tail},10\Lambda_0)\) of \code{verify.scalar}, with \(t=1.3862-1/B\). Through \(80\) the checks use the chord of \(\mathcal L\), the linear term in \eqref{fl:penalty} alone, and the left tangent majorizing \(g_{\Lambda_0}\). Beyond \(80\) the first logarithm alone is at least the log of the indicated tail constant \(32\) or \(40\), by the exponential check. Use the rows of \code{radial.CASES} for \(4762\) through \(5929\), \code{removal.LINES} for the preceding range, adding \code{occupation.EXTRA} through \(4644\) and \code{firstmoment.NEW} through \(4356\). These lists specify \(B,\Lambda_0,K_0,t\). Any extra trace column is used only when its gross bound applies. The radial line test \code{radial.check_line} uses midpoint tangents for the gain and the metric and omits the rebate in \eqref{fl:penalty}. For the three tail cells with endpoints \(80,140,300,\infty\), use the first logarithm at the left endpoint against the metric value on the right, with its limit in the last cell. The auxiliary budgets in the line tests do not enter the calculation of \(G\).

It remains to compare \(P_1(u)\) with the cut. In addition to \(U_0\), \eqref{fl:small} gives
\begin{equation}\label{fl:vanish}
 u=\frac{43.09}{\theta}\frac{a}{a-p}v .
\end{equation}
The following are sufficient rational tests. Each is required for every retained width.

\begin{enumerate}
\item
For \(5930\) through \(13456\), check \(112P_1(U_0)\le.94\). When \(v\ge.009\) this suffices by the one-label cut. For \(v\le.009\), \eqref{fl:vanish} is at most \(U_0v/.009\), since \(U_0\ge2.24\) and \(a/(a-p)\le36/35\). Scale the price by \(v/.009\), using \(112\cdot.009\ge1\).

\item
For \(4762\) through \(5929\), check \(112P_1(1.825)\le.94\) and \(46P_1(U_0)\le.94\). For \(v\le.009\) the linear bound \eqref{fl:vanish} is at most \(1.825v/.009\), using \(a/(a-p)\le32/31\). For \(v\ge.009\), \eqref{fl:bracket} gives \(\Psi(v)\ge1/46\) by setting \(a=4762,\ \Lambda+.1=10.96\) and \(v=.009\).

\item
For \(4645\) through \(4761\) put \(V=.0084,\ r=32/31,\ u_*=1.771\). For \(4357\) through \(4644\) put \(V=.00765,\ r=31/30,\ u_*=1.706\). On \(0\le v\le V\) we may increase \eqref{fl:vanish} to
\[
 u(v)=\frac{.58}{.48}(.85+71rv)
\]
by checking the endpoints and using \(a/(a-p)\le r\). At \(v=1/(10z)\) use \(1.03\), at the three points \(v=j(\Lambda+.1)/a\), \(j=1,2,3\), use \(u(v)\), and at \(V\) use \(\max(U_0,u_*)\), which covers both \(u(V)\) and the upper range. Check \(P_1\) at each of these substitutions against \(.94\Psi(v)\). Between consecutive points the price with the affine substitution is convex, and \(\Psi\) is concave since the product of active positive decreasing affine factors has nonnegative second derivative. Above \(V\) use monotonicity of \(\Psi\).

\item
For \(3970\) through \(4356\) let \(A_*=120\cdot30/29,\ v_*=U_0/A_*,\ y=\min(v,v_*)\). Then \(u=A_*y\) suffices by \eqref{fl:vanish}. In the second line of \eqref{fl:degree} relax the actual \(\bar r_W\) to \(1\), and \(q_j\) to \(1\), so that \(s_j\le u t_j\) where
\[
 t_0=0,\qquad t_{j+1}=1+(1+(\Lambda(j-1)+C)/(a-j))t_j .
\]
When \(v\ge v_*/2\), the first line of \eqref{fl:degree} with \(v_0=y\) gives
\[
 1-q_{19}\ge 1-(1-y)^{19}-y\sum_{j=0}^{18}\frac{A_* t_j+2j/(10v_*)}{a-j}\ge(y/v_*)\mathcal M ,
\]
where \(\mathcal M\) is the middle expression at \(v_*\). Indeed in the error \(jq_j/[10(a-j)]\) use \(q_j\le1\le2y/v_*\), discard powers of \(1-y\) multiplying the errors, and use concavity from zero. The shortest row permits a cut at \(19\). For \(v\le v_*/2\) use the one-label cut. Since \(P_1(u)/u\) is nondecreasing the two tests are
\[
 \mathcal M>0,\qquad \max\{2P_1(U_0/2)/v_*,P_1(U_0)/\mathcal M\}\le.94 .
\]
\end{enumerate}
Together with the transfer coefficient \(.94\), these tests give \eqref{fl:relative} with \(d=1\).

\subsection{Variable metrics below order 3970}

We use the level test with
\[
 D_k=D_{p,k}\left(\min\{k-1,\lfloor\sqrt z\rfloor-1,\lceil(z-p)/k\rceil\}\right)
\]
for each even level from \(k_0\) onwards, retaining only \(D_k>1\). For the skew correction \(\sigma_k^2\) take the minimum height forced by an ordinary excess, namely \(1+\min\{r\in[1,k-1]\cap\mathbb Z:D_{p,k}(r)>1\}\). This is valid since \eqref{fl:relative} charges only levels with a positive excess. Use \(\Lambda=\max(10,\lceil100(\log z+2.166)\rceil/100)\), allowing upward log rounding and checking by exponentiation. We have \(\Lambda\le11\). At \(7\le b\le18\), take
\[
 M_b=\Lambda+b,\qquad C_b\ge\Lambda+\sqrt{\Lambda M_b}.
\]
Round the root to the next tenth in \(C_b\). The condition \(\Lambda(2+1/b)^2\le4M_b\) follows already at \(\Lambda=11,\ b=7\).

\paragraph{The mean bound.}
For \code{transport.py} use the radial comparison, \eqref{fl:stirling} with \(T_0=4.5\), and the sum of the occupation and orthogonalization saving of Lemma~\ref{fl:occupation} and the determinant increment \(\rho\). First apply the preliminary test for \(K\) with \(h=\lfloor\sqrt z\rfloor\) and no savings, subtracting the radial cost before this test. Then maximize the net bound over \(\lceil a/p\rceil\le h\le\lfloor\sqrt z\rfloor\), using \(h\) as the actual height and \(z\) for \(n\) in the denominator of the orthogonalization saving. This is \code{orthogonal.budget}. For \code{volume.py} and \code{clipped.py}, use \(\zeta(a,p)\) in place of both projection savings and keep \(\rho\). Now \(h=\lfloor\sqrt z\rfloor\) suffices throughout, and the preliminary test for \(K\) can include \(\zeta(a,p)\). In these programs the thresholds \(1.6495,1.64\) include the \(.0105\) radial cost. Write \(E\) for the resulting net bound.

\paragraph{Affine comparisons.}
For integers \(7\le b\le15\) the tables \code{transport.LINES} and its extension \code{volume.LINES} certify
\[
 1000\mathcal L_B(x)\ge t+K_0 f_{b,\infty}(x).
\]
Choose the largest available \(B\le a/p\) in the applicable table. The line check through \(80\) uses \eqref{fl:penalty} with the rebate, chord and midpoint tangents. From \(80\) onwards use the first logarithm alone on each subsequent cell against the metric value on the right, with its limit on the last cell. The upper bound for the unweighted mean on \(W\) is \((1000E-t)n/(K_0N)\). At \(n/N=a/(a-p)\) call this \(G\). Use
\[
 h_b=.957G+.0086/b
\]
rounded up to millionths, by \eqref{fl:interp} with \(\sigma=.043\) and \(.043\cdot.12\le.0086\). Interpolate linearly in \(b\). This gives a uniform upper bound for \(H_b(W)\) whenever \(N\ge n-p\).

\paragraph{Prices and the cut.}
Let \(k_*\) be the smallest retained level for \(p\le69\), and set \(k_*=1\) for \(p>69\). For mark \(i+1\), \(i\) starting at zero, put
\[
 t_i=(k_*-i-1)_+,\qquad b_i=\min(15,7+.09t_i+.002t_i^2).
\]
Use \(C=C_{b_0}\) throughout \eqref{fl:unmark}. Use the marked bound of Section~\ref{sec:exposure} with denominator \(m\), destination \(b_i\), and previous parameter \(b_{i-1}\) when \(i>0\). Use the four Young parameters \(.024,.04,.06,.09\) with frame bound \(\Lambda\), rounding the minimum of the upper bounds up to \(10^{-5}\). At equal parameters one may use the scalar trace plus \((\Lambda+1/b_i)i/m\). The first transition reaching \(7\) must still compare with its predecessor. Every retained terminal parameter is \(7\), so use \((\Lambda+7)^k\) as terminal multiplier. Multiply the mark product by this factor, \eqref{fl:unmark}, and \(\sigma_k^2 T_{p,k}(m)\). Use \(d=1\) and maximize the sum over the two area endpoints.

Set \(v_0=.012\) through \(2809\) and \(v_0=.0115\) thereafter. The two comparisons in \code{transport.prices} are as follows.
\begin{enumerate}
\item
For \(v\ge v_0\), use \(h_{b_i}\) and \(w=v_0-(p-1)/[10(a-p)]\) in \eqref{fl:unmark}, by \eqref{fl:small}. Apply \eqref{fl:degree} at \(v_0\) with metric \((\Lambda+9)Y_9,\ u=(\Lambda+9)h_9,\ C=C_9\). Round both coordinates up at \(10^{-8}\) after each step. For the smallest positive-index bound \(q_*\), use \(s=c_*(\lfloor\sqrt a\rfloor)(1-q_*)\) in \eqref{fl:relative}.
\item
For \(v\le v_0\), use \(w=0\) and the additional trace bound at \(v_0\)
\[
 \frac{114v_0 a}{a-p}\max(.48/b_i,.52/11),
\]
rounded up to millionths. This follows from \eqref{fl:small} since \(114\cdot.48>43.09\). Require this choice on the first mark, and take the minimum with \(h_{b_i}\) thereafter. Compare at \(s=c_*(\lfloor\sqrt a\rfloor)v_0\). The actual charge is at most \(v/v_0\) times the computed one by the first mark, and the one-label cut gives the corresponding scaled loss.
\end{enumerate}
The routine \code{transport.cut} returns the two losses in the order one-label, repeated exposure. The prices use the reverse order. Both ratios in \eqref{fl:relative} are checked to be less than one.

\subsection{Clipped comparisons at selected widths}

The preceding procedure covers the orders \(2402\) through \(2704\) except for the following designated widths, where we use the whole stated interval.
\[
 \begin{array}{c|l}
 {[2402,2500]}&50,51,52,54,55,57,58\\
 {[2501,2601]}&51,52,55\\
 {[2602,2704]}&52,55
 \end{array}
\]
Here \(p^2\ge z,\ a\ge22p\). Put \(B=\lfloor a/p\rfloor\) and \(\kappa=10\) through \(2500\), \(11\) thereafter, so that \(\kappa\ge\log z+2.166\).

For each integer \(b=7,\ldots,18\) use the additional lines \(\mathcal L_B(x)\ge t+K_0f_{b,\kappa}(x)\) of \code{clipped.line}. The intercept in thousandths is entry \(b-7\), indexing from zero, of
\[
 (1433,1439,1444,1449,1454,1458,1461,1464,1466,1467,1468,1469)
\]
minus \(\lfloor1400/B\rfloor\). For the slope divide the endpoint lower values minus \(t\) by the tangent upper values, which are strictly positive even at \(1\) since the tangent point is interior. Take the least ratio, rounding down to millionths. On \(x\ge\kappa\) drop the radial gain and use \(w=.999 B\le B\alpha(x)\). Until \(u=(1+x)/w=2\), the derivative of \(\log[w(1-e^{-u})]+J(x)\), multiplied by \(1+x\), is positive since
\[
 u/(e^u-1)\ge2/(e^2-1)>.3>(1+x)\log(1+x)/x^2\qquad (x\ge10).
\]
Beyond that point \(w(1-e^{-2})\ge.999\cdot21\cdot3/4>12^{12/11}\), enough at either clip. Thus the same lower formula at the clip, using \eqref{fl:penalty} at scale \(.999B\) and its weaker rebate with \(B\), is valid on the plateau.

With \(G=(E-t)a/[(a-p)K_0]\), use
\[
 h_b=G-(1-\eta)(.043G-.0086/b)_+
\]
rounded up to millionths, weakening \eqref{fl:interp}. Take the smaller of this and the preceding untruncated value when available. The upper intercept \(.0013\) in \eqref{fl:line} suffices since \(.0086/7<.0013\). Interpolate as before.

Use \(k_*\) equal to the first retained level, \(b_i=\min(18,7.2+.10t_i+.006t_i^2)\), and a terminal factor \((\Lambda+7.2)^k\). Here \(\Lambda\) is the upper hundredth for \(\log z+2.166\) without the lower cutoff of ten. Sum the actual unmarked factors over words as in Section~\ref{sec:exposure}, using \(C_{b_{\max(0,i-1)}}\) at degree \(i\), scalar \(1-w\), and rounding up at \(10^{-10}\) after each depth. Discard paths with \(j-i>p-k_*\) and divide the final sum by \(\binom pk\). For mark \(i+1\) use \(M_i=n-\min(p-1,p-k_*+i)\). Take \eqref{fl:line} with \(M_i\) for \(N\), valid since \(h_b>.0013\), or, for a finite upper deficit endpoint \(u\), take \(55.3un/(b_i M_i)\) by \eqref{fl:small}. Select one formula for the entire order interval by comparison at \(n=a\). Both have the interpolation property of Section~\ref{sec:exposure}. Use the eleven Young parameters
\[
 (.008,.014,.020,.028,.040,.055,.075,.100,.130,.165,.210)
\]
with frame bound \(\Lambda\), rounding the mark up to \(10^{-7}\).

Subdivide the deficit range at \(.010,.015\), except at width \(52\) in the first interval where the breaks are \(.012,.015,.016,.0164,.0166,.0168\). The last interval omits the upper deficit substitution. At lower endpoint zero take \(d=1,\ w=0\), require the linear choice on the first mark and compare with \(s=c(a,p)u\), by the same scaling argument. At a positive lower endpoint \(l\) use \(w=l-(p-1)/[10(a-p)]\) and the degree-one cut at \(l\), using \(c(a,p)\) in place of \(c_*(\lfloor\sqrt a\rfloor)\). Use \(d=1\), allowing also the first five available \(D_k\) at width \(50\) for positive \(l\). The certificate takes the larger of the two order endpoint ratios \((d-1+S_d)/(ds)\) for each fixed \(d\), then the least of these bounds. Its comparison with one completes \eqref{fl:relative} on every designated interval.

\section{All orders from 13457 onwards}\label{sec:tail}

Put \(N_0=13457\). The dependence on order in the exposure bound is now mild enough to eliminate the width analytically. For \(n\ge N_0\) the shape constraints give
\[
 p\ge117,\qquad .24<x=m/p^2\le1,\qquad n/p>\sqrt{.24n}>56 .
\]
The singular maximizer satisfies \(D_{.60}([n])\ge.60\). In Lemma~\ref{tr:transfer} take \(a=n\). Since \(p<2.042\sqrt n\) and \(\sqrt n>116\), both factors of \(\tau(n,p)\) exceed \(.95\), giving
\begin{equation}\label{tail:loss}
 1-R\ge .95^2(.210)(.60)/n>1/(30n).
\end{equation}
We will use \eqref{tag:excess} with \(d=1\), dropping the discount at every unfavorable level.

\subsection{A single metric}
In \eqref{fl:scalar} take \(B=56\) and drop both savings. We have \(J_\lambda/n\le t(116)/116<.029\) by \(n/H\ge\sqrt n\) and the Stirling bound of Section~\ref{sec:flag}. Thus the mean of
\[
 L(X)=\log(56(1-e^{-(1+X)/56}))+\frac{\log(1+X)}{X}
\]
over \(X=x_l\) is below \(1.607\).

Take \(\theta=.4,\ \Lambda_0=12.2\) and \(g_\Lambda(u)=u/(\theta+(1-\theta)u/\Lambda)\). The scalar inequality required is
\[
 L(X)\ge1.3862-1/56+.104 g_{\Lambda_0}(X-1),\qquad X\ge1.
\]
Use \(2\sinh(u/2)\ge u\) with \(u=(1+X)/56\), giving the lower function \((1+1/X)\log(1+X)-(1+X)/112\). Its nonlinear term has derivative \(\int_0^1 t/(1+tX)\,dt\), decreasing. A chord bounds it from below, and a left tangent bounds the concave right side from above. The routine \code{scalar} in \code{geometry/upper.py} checks both endpoints on the \(1/16\) grid through 10 and unit grid to 80. For \(X\ge80\) the first logarithm alone is at least \(\log42\) and \(g_{\Lambda_0}\le\Lambda_0/(1-\theta)\). The logarithmic lower bounds use binary range reduction and the positive series for \(\operatorname{arctanh}\). The 214 intervals use sixteen positive log terms and the exponential Taylor sum through degree 48.

Set
\[
 t=1+\log(n/N_0)/12.2,\quad\Lambda=12.2t,\quad H_*=2.36t,\quad C=28t,\quad R_*=251t^2.
\]
For \(W\) of size at least \(m\), scalar Jensen in the spectral measure gives
\[
 v_l^*g_\Lambda(F_{W-l})v_l\le g_\Lambda(x_l-1)\le t g_{\Lambda_0}(x_l-1).
\]
Using \(r_l\le1\), nonnegativity and \(n/m<56/55\), the mean weighted trace is bounded by
\[
 t\,\frac{56}{55}\frac{1.607-1.3862+1/56}{.104}\le H_* .
\]
The frame bound \(K_W\preceq\Lambda I\) follows from \(\Lambda\ge\log n+2.166\) by the test at \(N_0\).

Write \(M=\Lambda/(1-\theta)\) and \(b'=\theta M\). In Section~\ref{sec:exposure} use the fixed scaled metric \(g_\Lambda(F)=M Y_{b'}(F)\). Lemma~\ref{sp:terminal} gives \(K\preceq(\Lambda+b')Y_{b'}=g_\Lambda(F)\). The mixed condition is \((1-\theta)(2+1/b')^2\le4\), \(C\ge\Lambda+\sqrt{\Lambda M}\), and \(R_*\ge M(\Lambda+1/b')\), all implied by the three tests at \(t=1\). On paths ending with \(k\) marks each mark costs at most \(H_*+R_*i/m\). Unmarked steps at positions \(j\) cost at most \(1+Cj/m\). Their uniform average product is an elementary symmetric mean of these \(p\) numbers of degree \(p-k\). Pairwise averaging increases any elementary symmetric sum since the only changed term is a nonnegative multiple of the pair product. Repeated averaging, or maximizing at minimal variance among maximizers, bounds the mean by the arithmetic mean to that degree. Therefore
\[
 U_{p,k}\le (1+C(p-1)/(2m))^{p-k}\prod_{i<k}(H_*+R_*i/m).
\]
The terminal chain has multiplier one in this scaled metric even for shorter lists in the chain, by the spectral cap and monotonicity of the metric. The scalar trace bound was required only before completing the fresh set.

\subsection{Eliminating the width}
Put \(c=k/p>.72,\ \epsilon=1/116\). Denote a geometric mean at \(u=1/6,1/2,5/6\) by square brackets with subscript 3. Since \(m>55p\), \(k\le p\),
\[
 \log\frac{m^k}{(m)_k}\le\frac{k(k-1)}{2(m-k)}\le k/108 .
\]
Use \(k!\ge\sqrt{6k}(k/e)^k\) in \(T_{p,k}\), and \(1/p=\sqrt{x+1/p}/\sqrt n\). In the remaining product, for \(i=\lfloor ku\rfloor\) bound
\[
 (1-i/p)^2\frac{2p-2-i}{3p-k-1-i}(x+i/p)^2
 \le A(u)=(1-cu+\epsilon)^2\frac{2-cu+\epsilon}{3-c-cu+\epsilon}(x+cu)^2 .
\]
Indeed \(0\le cu-i/p<1/p\) and after division by \(p\) the fraction's numerator increases by more than its denominator, with initial ratio at most one. The logarithm of \(A\) is concave in \(u\) by the ordering of its two linear terms in the fraction. Integrate over the \(k\) equal intervals on the left and apply Jensen on three equal intervals on the right. With \(e^{3+1/108}<20.28\) this gives
\[
 T_{p,k}\le(6k)^{-3/2}(B/\sqrt n)^k,\qquad
 B=\frac{20.28\sqrt{x+\epsilon}}{c^3x}[A]_3.
\]
The exponential upper bound uses the degree-20 sum plus the first omitted term divided by \(1-(3+1/108)/22\). The function \(t/\sqrt n\) is decreasing. Thus \(tp/m\le q=\sqrt{x+\epsilon}/(116x)\). The arithmetic-geometric mean inequality on the marked factors, then the tangent at one for the power \(1/c-1\in[0,1]\), gives
\[
 T_{p,k}U_{p,k}\le(6k)^{-3/2}\rho^k,\quad
 \rho=(B/116)(2.36+251cq/2)(1+(1/c-1)28q/2).
\]
At fixed \(x\), the logarithmic derivative in \(c\) of the ratio in \(A\) is at most \(1/(3-c-cu+\epsilon)\le1\). The first squared factor contributes at most \(-1/(1+\epsilon)\) on averaging. The remaining squared factor combined with \(c^{-3}\) contributes \(-1/c-2x/[c(x+cu)]\le-1/c-2x/(x+1)\). The marked multiplier adds at most \(1/c\) and the last factor is nonincreasing. The total is negative by \(x\ge.24\). 

At \(c=.72\) all factors are log convex in \(\log x\) by products and sums of positive multiples of powers, with real exponents allowed. At \(x=.24,1\), respectively, substitute upper bounds .499 and 1.005 for \(\sqrt{x+\epsilon}\) in \(q\). The sixth powers in \code{upper.tail} imply the bounds .444 and .913 for \(\rho\). Hence we can use .92 throughout. Since \(p^2(.92)^{.72p}\) decreases for \(p\ge117\), extending the even sum backwards to 84 and using \(n\le p^2,\ \sqrt{6\cdot84}>22\) gives
\[
 30n\sum_{\substack{.72p<k\le p\\k\ {\rm even}}} T_{p,k}U_{p,k}\le
 \frac{30\cdot117^2(.92)^{84}}{(1-.92^2)6\cdot84\cdot22}<.219<1.
\]
Together with \eqref{tail:loss} this contradicts \(S>1\).

\begin{proof}[Proof of Theorem~\ref{thm:main}]
Nonnegativity follows from \eqref{ex:central}. At the least failing order take the extremum of Section~\ref{sec:intro}. By Propositions~\ref{ex:bottom}, \ref{ex:shape} and \ref{ex:small}, \(n\ge211\) and \(p+.24p^2<n\le pH\le p^2\). Thus \(p\ge15\). At widths 15 and 16 we proved \(S\le M\le R\). For \(p\ge17\), Sections~\ref{sec:middle}--\ref{sec:tail} give \(S\le1\) or \(S\le R\) at every remaining order. Both contradict \(S>\max(1,R)\).
\end{proof}

\begin{aiusage}
The author used OpenAI's GPT models and Codex extensively throughout this project. The author directed the investigation, suggested mathematical approaches, challenged proposed arguments, and selected which lines of work to pursue. The models proposed and developed substantial parts of the mathematical argument, identified obstructions and errors, wrote the programs used to search for and check certificates, and drafted and revised much of the exposition. Google's Gemini (Neon) was also used to help clean up the writing.

Historically, the author obtained several partial results using GPT-5.6 and later GPT-6, including permanental dominance for matrices of rank at most \(0.31n\), for matrices of rank at most \(8\), and for several regimes at sufficiently large \(n\). Further improvements with GPT-6.2 lowered the values of \(n\) for which permanental dominance holds and produced the initial breakthrough establishing permanental dominance up to a universal constant for all \(n\). Finally, GPT-6.3 (Astra-Pro) helped close all remaining gaps as we worked to bring that constant down to \(1\).

Two requests by the author were particularly important in the later stages. The first was to optimize row and column information jointly and to revisit bounds that had been optimized too early. The second was to group the remaining diagrams so that a single comparison could treat many of them at once. The resulting calculations retain the height of the diagram and the area available to the rows still to be processed. The models developed the detailed inequalities and their computational implementation.

The accompanying programs replay the finite comparisons using exact arithmetic. Separate implementations check the four final exchange certificates. These checks do not verify the analytic reductions or their correspondence with the programs. The author takes responsibility for the claims made in this manuscript.
\end{aiusage}
\aiacknowledgements

\appendix
\section{Replaying the finite certificates}\label{sec:certificates}

The accompanying directory \code{PD_certificates}\footnote{The certificate archive and verification scripts are available in the supporting files at \url{https://github.com/suvrit/preprints/tree/main/preprints/lieb}.} contains the witnesses, exact checkers and a record of the computation. A reader can regenerate the finite part of the proof from the distribution directory with Python 3.10 or later using only the standard library.
\begin{verbatim}
python3 -B -S PD_certificates/verify.py
\end{verbatim}
The driver checks the distribution and the manifest, makes a temporary copy of the listed files, runs the checks with assertions enabled, and writes a timestamped JSON report and a shorter digest under \code{PD_certificates/reports}. A nonzero exit status or incomplete report does not certify the calculation. The switch \code{--check-only} validates the supplied record, the order-236 example and small scalar checks without replaying the long calculations.

\subsection{Certificate map}
Paths beginning with \code{Proof}, \code{Inputs} or \code{Verification} are relative to the \code{PD_closure} directory inside \code{PD_closure_sources.zip}. The directories \code{geometry}, \code{preflight}, \code{math_audit} and \code{pd_closure} are relative to \code{PD_certificates/checks}. The archive SHA-256, with the two lines concatenated, is
\begin{center}
\ttfamily
e6cabf0bea7d9c3d627db40eb427cb5d\\
0a9778c8319512f5ad71357b0b9eb281
\end{center}
The inner manifest covers 511 files. Only the finite inequalities specified in this paper are premises. Historical manuscripts and search logs are included in the original archive for provenance.

\begin{enumerate}[label=\arabic*.,leftmargin=2em]
\item
The driver \code{preflight/archive_preflight.py} enumerates 60 checks in four groups. The five scalar checks cover flag estimates. The fourteen base checks include \code{shape}, \code{reverse139} and the spectral bounds. The 27 lower checks include the order screens of Section~\ref{sec:small}. The fourteen upper checks include the eight relative comparisons of Section~\ref{sec:bands} and their supporting tables.
\item
The signed and paired trees are verified by the routines in \code{Proof} described in Section~\ref{sec:signed}. In particular the equality of degree and profile length in the signed solve holds at both calls in \code{ratio.child}, with arguments \(p,U\) or \(p-j,(U_1,\ldots,U_{p-j})\) and \(|U|=p\). No correctness for unequal lengths is needed. A second checker, \code{pd_closure/witnesses.py}, checks all 8617 leaves of seven trees, including all 4667 leaves of the four height-restricted final comparisons.
\item
The analytic constants of Sections~\ref{sec:deletion}--\ref{sec:trace} use \code{cproof}, \code{frame_strong}, \code{frame_projection}, \code{score_rows}, \code{trace_fix} and the indicated spectral and scalar checks. In particular the six score rows have the same metric parameters as the rational trace inequalities. The proof uses \(4.740D_{.60}\) and \(4.309D_{1.25}\) as uniform bounds for \(bNH_b\), with the sharper individual entries when specified. It uses no estimate with coefficient \(4.09\). The two endpoint polynomial checks are repeated by \code{math_audit/audit_report.py} using rational interpolation.
\item
Inside the archive \code{replay.py all} sets the import path for \code{Inputs} and executes the current witnesses and all seven calls of \code{Proof/exact.py} in Section~\ref{sec:middle}. Each call checks all its intervals and must reproduce the corresponding counts in \code{Logs/bands.log}. The direct comparison applies the order and cost recursions without taking a list of exceptional triples as input. The auxiliary calculation of four groups and the historical replay selected by \code{--full} are redundant for this proof.
\item
The stand-alone file \code{geometry/upper.py} checks the constants, chords, endpoint powers and geometric bound of Section~\ref{sec:tail}. Thus the final infinite range requires no enumeration of orders.
\end{enumerate}

The supplied run passed all thirteen stages, including the optional historical replay. The direct run has twelve stages. The digest checks the archive and checker identities, the assertions and completion status, the interval coverage and tree counts. The programs certify the finite inequalities. The mathematical arguments relating them to immanants are given in the preceding sections and have not been formalized in a proof assistant.

\begin{thebibliography}{5}
\bibitem[James and Liebeck(1987)]{JamesLiebeck}
G.~D. James and M.~W. Liebeck.
\newblock Permanents and immanants of Hermitian matrices.
\newblock \emph{Proc. London Math. Soc.} (3) \textbf{55} (1987), 243--265.
\bibitem[Lieb(1966)]{lieb1966}
E.~H. Lieb.
\newblock Proofs of some conjectures on permanents.
\newblock \emph{J. Math. Mech.} \textbf{16} (1966), 127--134.
\bibitem[Pate(1992)]{Pate1992}
T.~H. Pate.
\newblock Immanant inequalities and partition node diagrams.
\newblock \emph{J. London Math. Soc.} (2) \textbf{46} (1992), 65--80.
\bibitem[Schur(1918)]{schur1918}
I.~Schur.
\newblock \"Uber endliche Gruppen und Hermitesche Formen.
\newblock \emph{Math. Z.} \textbf{1} (1918), 184--207.
\bibitem[Wanless(2022)]{Wanless}
I.~M. Wanless.
\newblock Lieb's permanental dominance conjecture.
\newblock In \emph{The Physics and Mathematics of Elliott Lieb}, vol.~II, EMS Press, 2022, 501--516.
\end{thebibliography}
\end{document}